\documentclass[12pt]{amsart}
\usepackage{amsmath,amssymb,amsfonts,graphicx,booktabs,amsthm}
\usepackage{pgfplots,placeins}
\usepackage{pict2e}
\usepackage{mathtools,mathrsfs}
\IfFileExists{bbm.sty}{\usepackage{bbm}}{%
  \DeclareFontFamily{U}{ncmbbr}{}
  \DeclareFontShape{U}{ncmbbr}{m}{n}{<-> mathalpha-ncmbb-regular}{}
  \DeclareMathAlphabet{\mathbbm}{U}{ncmbbr}{m}{n}
  \ifdefined\pdfmapfile\pdfmapfile{+mathalpha.map}\fi
}
\usepackage{chngcntr}
\counterwithin*{equation}{section}

\usetikzlibrary{arrows.meta}
\pgfplotsset{compat=1.17}
\definecolor{slateBlue}{HTML}{234B62}
\definecolor{burntRed}{HTML}{A64A29}
\definecolor{deepGreen}{HTML}{286357}
\definecolor{plum}{HTML}{734568}
\pgfplotsset{zeroplane/.style={
 scale only axis,axis lines*=left,axis line style={line width=.45pt},
 tick align=outside,major tick length=2pt,scaled ticks=false,
 title style={font=\small},label style={font=\small},
 tick label style={font=\scriptsize},
every axis plot/.append style={line width=.85pt},
 /pgf/number format/fixed,/pgf/number format/1000 sep={}
}}

\usepackage[
  hyperindex=true,
  pagebackref=true,
  bookmarks=true,
  colorlinks=true,
  linkcolor=blue,
  citecolor=blue,
  urlcolor=black
]{hyperref}

\hypersetup{pdftitle={DAHA superpolynomials for pretzel knots and beyond},
pdfsubject={DAHA superpolynomials}}
\numberwithin{equation}{section}
\newcommand{\comment}[1]{}
\newcommand{\Hh}{\mathfrak{H}}
\newcommand{\coin}[1]{\bigl\{#1\bigr\}}
\newcommand{\e}{\mathcal E}
\newcommand{\gbinom}[2]{\genfrac{[}{]}{0pt}{}{#1}{#2}}

\title[DAHA superpolynomials for pretzels and beyond]
{DAHA superpolynomials for pretzels, \\signed Coxeter knots and beyond}
\author[I. Cherednik]{Ivan Cherednik}
\date{December 28, 2026}
\begin{document}

\renewcommand{\tilde}{\widetilde}
\renewcommand{\hat}{\widehat}

\newcommand{\BR}{{\mathbb R}}
\newcommand{\BQ}{{\mathbb Q}}
\newcommand{\BC}{{\mathbb C}}
\newcommand{\BP}{{\mathbb P}}
\newcommand{\BZ}{{\mathbb Z}}
\newcommand{\BN}{{\mathbb N}}
\newcommand{\BS}{{\mathbb S}}

\newcommand{\cH}{{\mathcal H}}
\newcommand{\cA}{{\mathcal A}}
\newcommand{\cB}{{\mathcal B}}
\newcommand{\ccF}{{\mathfrak F}}
\newcommand{\cD}{{\mathcal D}}
\newcommand{\cL}{{\mathcal L}}
\newcommand{\cF}{{\mathcal F}}
\newcommand{\cP}{{\mathcal P}}
\newcommand{\cX}{{\mathcal X}}
\newcommand{\cY}{{\mathcal Y}}
\newcommand{\cS}{{\mathcal S}}
\newcommand{\cSol}{\hbox{$\mathcal Sol$}}
\newcommand{\cT}{\hbox{$\mathcal T$}}

\newcommand{\Z}{{\mathbb Z}}
\newcommand{\Q}{{\mathbb Q}}
\newcommand{\N}{{\mathbb N}}
\newcommand{\C}{{\mathbb C}}
\newcommand{\R}{{\mathbb R}}
\newcommand{\X}{{\mathbb X}}
\newcommand{\Y}{{\mathbb Y}}

\newcommand{\CH}{{\mathcal H}}
\newcommand{\CA}{{\mathcal A}}

\def\HH{\mbox{${\mathcal H}$\kern-5.2pt${\mathcal H}$}}

\newcommand{\binomial}[2]{\genfrac{(}{)}{0pt}{}{ #1 }{ #2 }}
\newcommand{\qbinomial}[2]{\genfrac{[}{]}{0pt}{}{ #1 }{ #2 }_q }
\newcommand{\qbinom}[3]{\genfrac{[}{]}{0pt}{}{ #1 }{ #2 }_{ #3 } }


\def\der{\partial}
\def\tensor{\otimes}
\def\gam{\gamma} \def\Gam{\Gamma}
\def\del{\delta} \def\Del{\Delta}
\def\kap{\kappa}
\def\lam{\lambda} \def\Lam{\Lambda}
\def\Comp{{\mathbb C}}
\def\sM{{\mathcal M}}

\newtheorem{theorem}{Theorem}[section]
\newtheorem{maintheorem}[theorem]{Main Theorem}
\newtheorem{proposition}[theorem]{Proposition}
\newtheorem{definition}[theorem]{Definition}
\newtheorem{lemma}[theorem]{Lemma}
\newtheorem{corollary}[theorem]{Corollary}
\newtheorem{notation}[theorem]{Notation}
\newtheorem{remark}[theorem]{Remark}
\newtheorem{example}[theorem]{Example}

\newtheorem{theorem }{Theorem}[section]
\newtheorem{maintheorem }[theorem]{Main Theorem}
\newtheorem{proposition }[theorem]{Proposition}
\newtheorem{definition }[theorem]{Definition}
\newtheorem{lemma }[theorem]{Lemma}
\newtheorem{corollary }[theorem]{Corollary}
\newtheorem{notation }[theorem]{Notation}
\newtheorem{remark }[theorem]{Remark}
\newtheorem{example }[theorem]{Example}

\newtheorem{ maintheorem }[theorem]{Main Theorem}
\newtheorem{ theorem}{Theorem}[section]
\newtheorem{ proposition}[theorem]{Proposition}
\newtheorem{ definition}[theorem]{Definition}
\newtheorem{ lemma}[theorem]{Lemma}
\newtheorem{ corollary}[theorem]{Corollary}
\newtheorem{ notation}[theorem]{Notation}
\newtheorem{ remark}[theorem]{Remark}
\newtheorem{ example}[theorem]{Example}

\newtheorem{thm}{Theorem}[section]
\newtheorem{prop}[thm]{Proposition}
\newtheorem{lem}[thm]{Lemma}
\newtheorem{cor}[thm]{Corollary}
\newtheorem{conj}[thm]{Conjecture}
\newtheorem{con}[thm]{Conjecture}
\newtheorem{dfn}[thm]{Definition}
\newtheorem{df}[thm]{Definition}
 \newcommand{\rem}{{\bf Comment.\ }}
 \newcommand{\rmk}{{\bf Comment.\ }}
 \newcommand{\exmp}{{\bf Example.\ }}
 \newcommand{\ex}{{\bf Example.\ }}
 \newcommand{\prob}{{\bf Problem.\ }}

\newtheorem{note}{Note} 
\renewcommand{\thenote}{}
\newtheorem*{acka}{Acknowledgments}
\newtheorem{ack}{Acknowledgments}
\renewcommand{\theack}{}
\renewcommand{\appendixname}{\bf Appendix}
\renewcommand{\proof}{{\em Proof.\ }}

\hyphenation{
ap-pen-dix as-ymp-tot-ic at-trib-uted at-trib-ut-able
Bry-li-n-sky com-mu-ta-tion de-ge-ne-rate
de-riv-a-tive dis-trib-ute equi-vari-ant ex-tra-or-di-nary  
geo-met-ric griev-ance griev-ous grad-ed ho-lo-no-my ho-mo-thetic
in-fin-ite-ly in-fin-i-tes-i-mal Ha-rish Cha-n-dra mul-ti-plic-able 
non-euclid-ean non-iso-mor-phic non-smooth par-a-digm 
par-a-bol-ic pa-rab-o-loid pa-ram-e-trize phe-nom-e-non 
post-script pseu-do-dif-fer-en-tial pseu-do-fi-nite 
qua-drat-ics quad-ra-ture Han-kel rec-tan-gle semi-def-i-nite 
set-up wide-spread Euler-ian Feb-ru-ary Gauss-ian Grothen-dieck 
Hamil-ton-ian Her-mi-t-ian her-mi-t-ian Jan-u-ary 
Japan-ese Ka-shi-wa-ra Kor-te-weg Le-gendre No-vem-ber Rie-mann-ian 
Sep-tem-ber Za-mo-lo-d-chi-kov Kni-zh-nik quan-tum Op-dam
Mac-do-nald Ca-lo-ge-ro Su-ther-land Mo-ser 
Ol-sha-net-sky  Pe-re-lo-mov in-de-pen-dent ope-ra-tors 
cy-clo-to-mic ra-tio-nal de-gen-er-a-tion 
in-ter-est-ing de-for-ma-tions de-for-ma-tion pro-ce-dure 
fol-lows ope-ra-tors  pre-serve suf-fices ap-proach 
for-mu-las con-sider its com-ple-tion cor-re-spond-ing 
au-to-mor-phism be-cause pro-por-tional fi-nal-ly let-ting 
equi-v-a-lence ge-n-er-al-ized Mac-do-nald iden-ti-ties 
cor-re-s-pond sub-dia-grams par-ti-tion na-t-u-ral-ly 
or-dered stan-dard de-for-ma-tion ar-gu-ment com-bined 
sphe-r-i-cal rep-re-sen-ta-tions tri-go-no-me-t-ric
ge-n-er-al-ly speak-ing pri-m-it-ive ir-re-du-cible 
sum-ma-tion  rep-re-sen-ta-tives pro-por-ti-o-na-li-ty
ultra-sphe-ri-cal Ro-gers}

\def\ffor{\quad\hbox{ for }\quad}
\def\wwhen{\quad\hbox{ when }\quad}
\def\wwhere{\quad\hbox{ where }\quad}
\def\aand{\quad\hbox{ and }\quad}
\def\for{\  \hbox{ for } \ }
\def\iif{ \ \hbox{ if } \ }
\def\when{ \ \hbox{ when } \ }
\def\where{\  \hbox{ where } \ }
\def\and{\  \hbox{ and } \ }
\def\and{\  \hbox{ and } \ }
\def\oor{\  \hbox{ or } \ }
\def\proof{{\em Proof. \  }}

\def\equal{\stackrel{\,\mathbf{def}}{= \kern-3pt =}}

\def\la{\lambda}
\def\La{\Lambda}
\def\om{\omega}
\def\Om{\Omega}
\def\Th{\Theta}
\def\th{\theta}
\def\al{\alpha}
\def\be{\beta}
\def\ga{\gamma}
\def\ep{\epsilon}
\def\up{\upsilon}
\def\Up{\Upsilon}
\def\de{\delta}
\def\De{\Delta}
\def\ka{\kappa}
\def\kapp{\hbox{\bf \ae}}
\def\si{\sigma}
\def\Si{\Sigma}
\def\Ga{\Gamma}
\def\ze{\zeta}
\def\io{\iota}
\def\bio{b^\iota}
\def\aio{a^\iota}
\def\twio{\tilde{w}^\iota}
\def\hwio{\hat{w}^\iota}
\def\gio{\g^\iota}
\def\Bio{B^\iota}

\def\del{\delta}
\def\pa{\partial}
\def\vp{\varphi}
\def\ve{\varepsilon}
\def\inf{\infty}

\def\vph{\varphi}
\def\vps{\varpsi}
\def\vPh{\varPhi}
\def\vep{\varepsilon}
\def\vpi{{\varpi}}
\def\vth{{\vartheta}}
\def\vsi{{\varsigma}}
\def\vrh{{\varrho}}

\def\bph{\bar{\phi}}
\def\bsi{\bar{\si}}
\def\bvp{\bar{\varphi}}

\newcommand{\bS}{{\mathbf S}}
\newcommand{\bH}{{\mathbf H}}
\newcommand{\bF}{{\mathbf F}}
\newcommand{\bE}{{\mathbf E}}

\def\tal{\tilde{\alpha}}
\def\tbe{\tilde{\beta}}
\def\tde{\tilde{\delta}}
\def\tpi{\tilde{\pi}}
\def\txi{\tilde{\xi}}
\def\tPi{\tilde{\Pi}}
\def\tPhi{\tilde{\Phi}}
\def\tV{\tilde{V}}
\def\tJ{\tilde{J}}
\def\tla{\tilde{\lambda}}
\def\tga{\tilde{\gamma}}
\def\tGa{\tilde{\Gamma}}
\def\tvs{\tilde{{\varsigma}}}
\def\tu{\tilde{u}}
\def\tU{\tilde{U}}
\def\tw{\widetilde w}
\def\tW{\widetilde W}
\def\tB{\tilde B}
\def\tv{\tilde v}
\def\tV{\tilde V}
\def\tz{\tilde z}
\def\tb{\tilde b}
\def\ta{\tilde a}
\def\tih{\tilde h}
\def\trh{\tilde {\rho}}
\def\tx{\tilde x}
\def\tf{\tilde f}
\def\tg{\tilde g}
\def\tG{\tilde G}
\def\tk{\tilde k}
\def\tl{\tilde l}
\def\tL{\tilde L}
\def\tD{\tilde D}
\def\tR{\tilde R}
\def\tP{\tilde P}
\def\tH{\tilde H}
\def\tp{\tilde p}

\def\hH{\hat{H}}
\def\hh{\hat{h}}
\def\hR{\hat{R}}
\def\hY{\hat{Y}}
\def\hX{\hat{X}}
\def\hP{\hat{P}}
\def\hT{\hat{T}}
\def\hV{\hat{V}}
\def\hG{\hat{G}}
\def\hF{\hat{F}}
\def\hw{\widehat{w}}
\def\hW{\widehat{W}}
\def\hu{\hat{u}}
\def\hs{\hat{s}}
\def\hv{\hat{v}}
\def\hb{\hat{b}}
\def\hB{\widehat{B}}
\def\hze{\hat{\zeta}}
\def\hsi{\hat{\sigma}}
\def\hrh{\hat{\rho}}
\def\hth{\hat{\theta}}
\def\hy{\hat{y}}
\def\hx{\hat{x}}
\def\hz{\hat{z}}
\def\hg{\hat{g}}
\def\he{\hat{e}}
\def\hE{\widehat{E}}

\def\B{\mathbf{B}}
\def\I{\mathbf{I}}
\def\P{\mathbf{P}}
\def\G{\mathbf{G}}
\def\S{\mathbf{S}}
\def\F{\mathbf{F}}
\def\one{\mathbf{1}}
\def\Sn{\mathbf{S}_n}
\def\0{\mathbf{0}}
\def\H{\mathbf{H}}
\def\V{\mathbf{V}}

\def\f{\mathcal{F}}
\def\çF{\mathcal{F}}
\def\o{\mathcal{O}}
\def\t{\mathcal{T}}
\def\r{\mathcal{R}}
\def\l{\mathcal{L}}
\def\m{\mathcal{M}}
\def\k{\mathcal{K}}
\def\n{\mathcal{N}}
\def\d{\mathcal{D}}
\def\p{\mathcal{P}}
\def\cP{\mathcal{P}}
\def\a{\mathcal{A}}
\def\h{\mathcal{H}}
\def\c{\mathcal{C}}
\def\y{\mathcal{Y}}
\def\e{\mathcal{E}}
\def\v{\mathcal{V}}
\def\z{\mathcal{Z}}
\def\x{\mathcal{X}}
\def\s{\mathcal{S}}
\def\g{\mathcal{G}}
\def\u{\mathcal{U}}
\def\w{\mathcal{W}}
\def\i{\mathcal{I}}
\def\j{\mathcal{J}}
\def\b{\mathcal{B}}

\def\lan{\langle}
\def\llb{(\!(}
\def\ran{\rangle}
\def\rrb{)\!)}
 \def\dim{{\hbox{\rm dim}}_{\mathbb C}\,}
\def\lng{\hbox{\rm{\tiny lng}}}
\def\sht{\hbox{\rm{\tiny sht}}}
\def\sph{\hbox{\rm{\tiny sph}}}
\def\inv{\hbox{\rm{\tiny inv}}}

\def\br#1{\langle #1 \rangle}

\def\rank{\hbox{rank}}
\def\gl{\mathfrak{gl}_N}

\newcommand{\Aut}{\operatorname{Aut}}
\newcommand{\Hom}{\operatorname{Hom}}
\newcommand{\End}{\operatorname{End}}
\newcommand{\Ind}{\operatorname{Ind}}
\newcommand{\ad}{\operatorname{ad}}
\newcommand{\pr}{\operatorname{pr}}
\newcommand{\aweyl}{\tilde{\mathbb S}_n}
\newcommand{\hec}{{\mathcal H}^t_n}
\newcommand{\Func}{{\mathcal F}({\mathbb C}^n,{\mathcal H}^t_n)}
\newcommand{\tr}{\operatorname{tr}}
\newcommand{\Out}{\operatorname{Out}}
\newcommand{\Rad}{\operatorname{Rad}}
\newcommand{\Spec}{\operatorname{Spec}}
\newcommand{\id}{\operatorname{id}}
\newcommand{\Int}{\operatorname{Int}}
\newcommand{\ct} {\operatorname{ct}}

\newcommand{\rat}{{\mathbb Q}}
\newcommand{\real}{{\mathbb R}}
\newcommand{\cplx}{{\mathbb C}}
\newcommand{\zint}{{\mathbb Z}}

\newcommand{\sq}{\phantom{1}\hfill$\qed$}
\newcommand{\Rea}{\Re}
\newcommand{\Ima}{\Im}

\newcommand{\st}{\bowtie}
\newcommand{\modd}{\mbox{\,mod\,}}
\newcommand{\lr}{\langle}
\newcommand{\rr}{\rangle}
\newcommand{\eps}{\varepsilon}
\newcommand{\phk}{\phi^{(k)}}
\newcommand{\psk}{\psi^{(k)}}
\newcommand{\Res}{\mbox{Res}\;}
\newcommand{\sgn}{\mbox{sgn}}
\newcommand{\mn} {\left\{ \begin{array}{c}m\\
n\end{array}\right\}}

\def\sX{\mathscr{X}}
\def\sH{\mathscr{H}}
\def\sY{\mathscr{Y}}
\def\TT{\mathfrak{T}}
\def\JJ{\mathfrak{J}}
\def\HH{\mathfrak{H}}
\def\FF{\mathfrak{F}}
\def\GG{\mathfrak{G}}
\def\CC{\mathfrak{C}}
\def\LL{\mathfrak{L}}

\def\BB{\mathfrak{B}}
\def\AA{\mathfrak{A}}
\def\ZZ{\mathfrak{Z}}
\def\HH{\hbox{${\mathcal H}$\kern-5.2pt${\mathcal H}$}}
\def\HHH{\hbox{${\mathbb H}$\kern-4.2pt${\mathbb H}$}}
\def\tHH{\widetilde{\HH\ }}

\font\smm=msbm10 at 12pt 
\def\symbol#1{\hbox{\smm #1}}
\def\lsmash{{\symbol n}}
\def\rsmash{{\symbol o}}
\def\#{\sharp}

\font\tenbf=cmbx10
\font\tenrm=cmr10
\font\tenit=cmti10
\font\ninebf=cmbx9
\font\ninerm=cmr9
\font\nineit=cmti9
\font\eightbf=cmbx8
\font\eightrm=cmr8
\font\eightit=cmti8
\font\sevenrm=cmr7
\font\sevenbf=cmbx7


\begin{abstract}
We significantly extend our prior construction of DAHA superpolynomials
for positive Coxeter knots, which now includes $4_1,5_2,6_1,6_2$,
pretzel knots  $P(2i+1,2j,2k+1)$ for arbitrary integers $i,j,k$,
and well beyond.
The main theorems are the $a$-stabilization for all columns $(1^m)$
and rows $(m)$, the superduality in the uncolored case, and the
specialization of our superpolynomials to the corresponding
HOMFLY-PT polynomials. The
latter uses the general passage from elliptic paths to knots, which
extends the construction of Galashin--Lam, and the relative skein
of the annulus. The signed Coxeter knots are a particular case.
For pretzels, our superpolynomials
generalize the refined Jones polynomials due to
Arthamonov--Shakirov, and the passage to 
HOMFLY-PT polynomials is more explicit for them.
Importantly, our DAHA superpolynomials
are generally non-positive, which makes them different from
the corresponding reduced
Khovanov--Rozansky polynomials (when the latter are known);
examples are provided.
Also, different DAHA superpolynomials can
correspond to the same isotopic knot.
 Examples of this phenomenon 
suggest a connection with Legendrian isotopy.
\end{abstract}

\maketitle


{\footnotesize
\centerline{{\bf MSC} (2020):   17B22, 
20C08, 33D52, 57K10, 57K14,  57K18, 57K31}}

\vskip -0.5cm
\renewcommand{\baselinestretch}{1.05}
{\vbadness=10000\textmd
{\tableofcontents}}
\renewcommand{\baselinestretch}{1.2}
\vfill\eject

\section{Introduction}\label{sec:intro}
\subsection{Overview}
We extend the construction of DAHA superpolynomials for Coxeter
knots from \cite{Ch} to a much larger class of knots, including
the hyperbolic knots $4_1$, $5_2$, $6_1$, $6_2$.
Instead of the boundary of a Young diagram as in \cite{GL,Ch},
we allow any {\sf\em signed $X,Y$-words},  consider the corresponding
elliptic paths, and, finally, associate with them knots in $S^3$.
This is different from the construction
in \cite{AS}; no Heegaard-surface presentation is needed here.
Only refined Jones polynomials are considered there.
The pretzels $P(2i+1,2j,2k+1)$ for arbitrary integers $i,j,k$
provide a natural intersection of our approaches.
Their polynomials are either specializations at $a=-t^2$
of our DAHA superpolynomials, or specified linear combinations
of three such polynomials.

Theorem~\ref{thm:homfly} proves that the specialization $q=t$ of
our superpolynomials results in the corresponding
uncolored HOMFLY-PT polynomials for arbitrary signed words.
We use the relative HOMFLY-PT skein of the annulus.
Explicit formulas are obtained for the pretzel knots above
(Theorem~\ref{thm:pretzel-homfly}). The special
case is for signed words in which
either all powers of $X$ or all powers of $Y$ are positive,
which correspond to {\sf\em signed Coxeter knot};
see Theorems~\ref{thm:jm-homfly}, \ref{thm:one-sign}.

The main algebraic results for signed words are the stabilization
and superduality in Theorem~\ref{thm:general-duality}, the superduality
is  in
the uncolored case. We define our superpolynomials for 
columns $(1^m)$ and rows $(m)$, corresponding to the weights
$\omega_m$ and $m\omega_1$. No topology is used here.
Together with the transposition Theorem~3.6 in \cite{Ch},
proved there for any signed words, we have now a reasonably 
complete algebraic theory. 
The usage of {\sf\em nonsymmetric Pieri formulas} from \cite{Ch4},
outlined in \cite{Ch}, is our main tool.
The connection with the EHA
superpolynomials from \cite{GL} (for uncolored positive Coxeter
knots), discussed in \cite{Ch}, still remains open beyond torus
knots and some cables.
\smallskip

\noindent{\bf Main results.}\ 
Let $X,Y$ be two abstract variables; they are be identified later
with the two basic loops on the torus and the corresponding generators
in DAHA of type $A_1$. The {\sf\em signed word}, treated later as 
an elliptic path, is 
\begin{align*}
& \tW_\pi=\!Y^{b_1}X^{c_1}\cdots Y^{b_s}X^{c_s},\ 
 \pi\!=\!(b_1,c_1,\ldots,b_s,c_s),\ 
 b_r,c_r\in\mathbb Z\setminus\{0\}\, (1\le r\le s).
\end{align*}
The sequence may be empty ($s=0$):\
$\widetilde{W}_{\emptyset}=1$.
In formulas with integer parameters, zero powers are omitted;
see Section~\ref{sec:path-to-knot}.

Let $\HH_N=\Q[X_m^{\pm1},Y_m^{\pm1}, T_i; 
q^{\pm 1}, t^{\pm 1/2}]$ be DAHA of
type $gl_N$, double affine Hecke algebra, where
$1\le m\le N, 1\le i\le N-1$. 
See \cite{Book, Ch} and  Sections~\ref{sec:signed-stabilization},
\ref{sec:polynomial-representation}. Note that $X_m, Y_m$ are those
for the fundamental weights, not for the basic elements in $\R^n$.
We need in this paper only the action of the generators in the
{\sf\em polynomial representation} 
$\mathscr{X}=\Q[X_m^{\pm 1}, 1\le m\le N; q^{\pm 1}, t^{\pm 1/2}]$.
In the case of $gl_2$, we will sometimes switch to
$A_1$, setting $\om=\al/2=\rho$, and to the corresponding
$\HH_{A_1}=
\Q[X^{\pm1},Y^{\pm1}, T; q^{\pm 1/2}, t^{\pm 1/2}]$, subject to the
relations 

$TXTX=1=TY^{-1}TY^{-1},\, Y^{-1}X^{-1}YXT^2=q^{-1/2},\,
(T-t^{1/2})(T+t^{-1/2})=0.$

Theorem~\ref{thm:general-duality} claims the
{\sf\em $a$-stabilization},
the existence and uniqueness of the polynomial (see there)
$\widetilde{\mathfrak{H}}_\pi(q,t,a)[m]$ such that 
\begin{align*}
&\widetilde{\mathfrak{H}}_\pi(q,t,a=-t^N)[m]=
\widetilde{\mathfrak{J}}_\pi^{(N)},\ \ 
\widetilde{\mathfrak{J}}_\pi^{(N)}=
\bigl\{ \widetilde{W}_\pi
(\widetilde{X}_m, \widetilde{Y}_m ) \bigr\}_{gl_N}.
\end{align*}
Here $\{ H\}$ is the DAHA {\sf\em coinvariant}, the value of $H(1)$ at
$t^{-\rho}$ for $H\in \HH_N$ acting in $\mathscr{X}$, and 
$\widetilde{X}_m, \widetilde{Y}_m$ are some special normalizations 
(up to some
$q^\bullet t^\bullet$).

The {\sf\em superduality} for $m=1$ is the second claim there, 
the symmetry under the transformation
$(q,t,a)\mapsto(t^{-1},q^{-1},a)$  up to the monomial
in \eqref{eq:normalized-superduality}. It was conjectured in
\cite{Ch} for (positive) Coxeter knots. Now we proved it, and
in much greater generality. As it was suggested there, 
Pieri rules are the key.

In \cite[Sec.~3.4]{Ch}, $k_1,\ldots,k_{2s}$ count the consecutive
horizontal or vertical moves along the boundary of a Young
diagram read from top to bottom. The word there  was\,
$W=Y^{k_{2s}}X^{k_{2s-1}}\cdots Y^{k_2}X^{k_1}$, but the coinvariant
was for $\widetilde{W}=WX=\tW_\pi$ as in this paper. Accordingly,
\[
 b_r=k_{2s-2r+2}\ (1\le r\le s),\ \
 c_r=k_{2s-2r+1}\ (1\le r<s),\ \ c_s=k_1+1.
\]
See \cite[Sec.~3.4]{Ch} for the discussion of the connections
and differences versus the construction from \cite[Sec.~7.3]{GL}.

It was conjectured in \cite[Sec.~3.5]{Ch} for positive
Coxeter knots, which are for positive $\pi$ with $c_{s}\ge 2$,
that {\sf\em positive}
$\HH_\pi(q,t,a)$ coincide (upon some adjustments)
with the corresponding reduced Khovanov--Rozansky (KhR)
polynomials \cite{KR,DGR}.
The positivity of $\mathfrak H$  means that all
coefficients in $q,t,a$ are non-negative, which  
is a non-trivial condition for the corresponding diagrams.

We now conjecture the same for any $\pi$, but 
the positivity
of $\mathfrak{H}_\pi$  {\sf\em mostly} holds only 
for exceptional  non-positive $\pi$, unless they are
{\sf\em mirrors} of (positive admissible) Coxeter knots. It terms of
$W$,  mirroring is simply changing
the signs of all $X$-exponents. The simplest exception is 
$\tW=YXY^{-1}X$, which gives the same superpolynomial
as $YX^2$, which is $1+qt+qa$ (the one of trefoil).


A much more interesting example is $10_{125}=P(5,2,-3)$ and its
mirror $P(-5,-2,3)$, corresponding to $(i,j,k)=(2,1,-2)$
and $(-3,-1,1)$, respectively. The words are $\tW=YX^3YX^{-1}$
and $YX^{-3}YX^2$. Notice, $X^{-1}\mapsto X^2$, which is due to the
passage from $W$ to $\tW$. We arrive at:
{
\begin{align*}
 &\mathfrak{H}= 1+qt+q^2t^2
 +a(q^3t^2+2q^2t+q^2+2q+t^{-1})
 +a^2(q^3t+q^2+q/t).
\end{align*}
}
For the mirror, replace 
$aq^2$ by $aqt$.
These two polynomials are positive and coincide, upon
standard transformation, with the
corresponding reduced KhR polynomials.
See \cite{NS}, Appendix~A and Proposition~5.2.

No coincidence of negative
 $\mathfrak{H}_\pi(q,t,a)$ with the corresponding 
reduced KhR-polynomials 
is expected, but we see some regularity in the 
deviations. See the examples of  $4_1$, $6_1$,
$6_2$ in Section~\ref{sec:comparison-khr}.
Both theories give correct HOMFLY-PT polynomials and satisfy the 
superduality, but they result in different (full) superpolynomials
unless under the $\mathfrak{H}$-positivity condition (conjecturally). 
See \cite[Theorem~1.2]{GHM} and \cite{OR} for KhR.

Even more importantly,
different signed words can give different DAHA
superpolynomials {\em for isotopic knots in $S^3$}.
We discuss this phenomenon and its possible connection with
Legendrian knots. See 
examples in Section~\ref{sec:isotopic-invariance}
of the pairs of knots, isotopic but different
under the Legendrian isotopy.

\smallskip\noindent{\bf Knots for signed words.}\
See above and \cite[Eq.~(7.5),
Proposition~7.5]{GL} for the construction from Young diagrams.  
It is relatively straightforward to extend it
to the case when $c_r>0$ (all $r$) and for 
{\sf\em arbitrary} nonzero integers $b_r$.
In \eqref{eq:general-signed-JM}, we allow negative powers
of the {\sf\em multiplicative Jucys--Murphy} (JM) elements, and
call the resulting knots
{\sf\em signed Coxeter knots}.
Theorem~\ref{thm:jm-homfly} proves that the specialization
$q=t$ of $\widetilde{\mathfrak{H}}_\pi$
gives the reduced HOMFLY-PT polynomial of 
the corresponding signed Coxeter knot; 
see also
Theorem~\ref{thm:homfly}. 

There are $2$ important symmetries here based
on the DAHA anti-involution $\vph$ and involution $\eta$. We will follow  
the proof of Theorem 3.6 from \cite{Ch}. For any $\pi=\{b_r,c_r\}$,
$\{ \widetilde{W}_\pi\}=\{ \widetilde{W}_{\pi_\vph}\}$ for
$\pi_{\vph}=\{-c_s,-b_s,\cdots,-c_1,-b_1\}$. This gives the passage
from $c_r>0$ (any $b$) to $b_r<0$ (any $c$). The case $b_r>0$
also uses mirroring. Using $\eta$, $\vph$ and
$\ast: q,t,a\to q^{-1},t^{-1},a^{-1}$:\, 
 $\bigl\{\widetilde{W}_\pi\bigr\}^\star$ is 
$q^\bullet t^\bullet$-proportional to  
$\bigl\{\widetilde{W}_{\pi^\ast}\bigr\}$ for 
$\pi^\ast=\{b_1,-c_1,\cdots, b_s,1-c_s\}$. Applying $\ast$ to
superpolynomials is generally {\sf\em mirroring} of the corresponding
knots.  Thus, the switch to $\{c_r<0\}$  is  
the passage from  a given signed Coxeter knot to its mirror; 
If $c_s=1$, the terminal $Y$-block may be deleted in 
the resulting superpolynomial (see Section~\ref{sec:one-sign}).

The general {\sf\em path-to-knot} construction in
Section~\ref{sec:path-to-knot} is much more general;
it does not impose a sign condition
on either sequence. We must systematically interpret the
path in a torus as a braid in $S^3$ and then make it a knot
by adding the {\sf\em Coxeter braid} at the end. This is parallel
to \cite{GL}, though the calculation are getting more
involved than for the monotone paths there. 

Theorem~\ref{thm:homfly} establishes in full generality
the coincidence of the 
HOMFLY-PT polynomials with the specializations
\eqref{eq:general-signed-HOMFLY} for suitable admissible
data. The key is
the identification of the DAHA action at $q=t$ with operations
in the relative skein (Appendix~\ref{sec:homfly-proof}). See also
five examples following Conjecture~3.9 in
\cite{Ch} and Section~\ref{sec:path-examples} here.  {\it We note that
the isotopy of the path-to-knot construction and that 
in terms of JM-braids remains open in general.}

\smallskip\noindent{\bf Pretzels.}\
There are various reasons to focus on
pretzels for us, 
including establishing connections to  \cite{AS} 
(when both theories intersect).
 They consider knots
presented on a Heegaard surface of genus two in $S^3$
(\cite[Sec.~6]{AS}). The pretzels for which
we give single-word formulas belong to this class.
The pretzels with odd-even-odd parameters are
constructed there in Eq.~(52) and the tables.
Their theory is for refined Jones amplitudes, the 
case $a=-t^2$ for us. Our construction is
for arbitrary signed words $\tW_\pi$; it goes well beyond the
particular pretzel families (below), and does not require the
genus-two Heegaard-surface construction.
See 
Theorems~\ref{thm:general-duality}, \ref{thm:homfly}.

We consider the pretzels $P(2i+1,2j,2k+1)$,
$i,j,k\in\mathbb Z$. Generally, $P(n_1,n_2,n_3)$ has three bands
with $n_1,n_2,n_3$ signed half-twists:\, the chirality of
\cite{AS}; see Section~\ref{sec:pretzel-skein-correction}.
The twists may be permuted. The explicit braid decomposition
in Section~\ref{sec:signed-recipe} in terms of 
$\sigma_1$ and $\sigma_2$, is the basis for us.
The following two subfamilies are the key:
\[
\begin{array}{ll}
 P(2i+1,2j,1): & \pi=(1,i+1,-1,-j),\\
 P(2i+1,2,2k+1): & \pi=(1,i+1,-k-1,-1).
\end{array}
\]
Here $k=0$
or $j=1$; the general case is managed using the corresponding
linear combinations of $\mathfrak{H}$ for the {\sf\em triples}
 of this kind.
 
The {\sf\em twist knots} $P(1,2r,1)$ are for $i=0,j=r$ in the
first subfamily, where the two odd bands have
one half-twist each. They can be also treated using
$\pi=(r,1,-1,-1)$. In DAHA theory, $\vph$ is used here; namely its 
action results in \(
(1,1,-1,-r)\mapsto(r,1,-1,-1)
\);  see above.
For $r=1$, this pretzel is $4_1$.

Generally, these words have mixed signs for $i,k\ge0$ and $j,r\ge1$;
the signed Coxeter formula or its
transforms via $\vph,\eta$ do not apply. 
Though some {\sf\em Coxeter pretzels} are with positive $\pi$.
For instance  $P(3,-2,2r+1)$,  correspond to 
$\pi=(1,r,1,2)$ for $r\ge1$ (Section~\ref{sec:AS}). Thus, we have
two different braids for it, the corresponding 
knots are isotopic. Generally, we will focus below
on the coincidence of $\mathfrak H_\pi$-polynomials
 rather than on knot isotopy.

For arbitrary $i,j,k\in\mathbb Z$,
Theorem~\ref{thm:words} expresses the uncolored refined
Jones amplitudes of \cite{AS}, after normalization, as a
sum of {\sf\em three} DAHA coinvariants for $A_1$ with the
coefficients
$1,1,-1$. Theorem~\ref{thm:pretzel-lift} then provides their
$a$-stabilizations; see \eqref{eq:three-lift}. 
We do not have a single-word formula for such pretzels.
Theorem~\ref{thm:pretzel-homfly} gives the HOMFLY-PT
specialization of the stabilized formula by comparing
the DAHA action with the skein relation. This proof is
independent of  Theorem~\ref{thm:homfly} (all signed
words), and is more transparent.

Section~\ref{sec:all-odd-pretzels} gives some
single-word examples with three odd pretzel parameters,
i.e. beyond the 2 subfamilies above. 
Their knot identifications use Reidemeister moves, so
Theorem~\ref{thm:homfly} applies. The explicit pretzel
formulas of \cite[Eqs.~(52), (59)]{AS} assume one even
parameter. Our all-odd examples are two-bridge knots, which
admit presentations on a Heegaard surface of genus two
and are, therefore, within the general construction of \cite{AS}.

We provide many examples beyond uncolored pretzels.
In Section~\ref{sec:signed-tunnel-two}, we give explicit
polynomials for two such words and verify that their
HOMFLY-PT specializations are those of $10_{103}$ and
$10_{62}$, knots of tunnel number two in
\cite[Theorem~2.6]{MSY} and not in the tables of \cite{AS}.
Theorem~\ref{thm:exttw} gives formulas for DAHA polynomials
of twist knots for all columns. In
Section~\ref{sec:color-as}, we compare the polynomial for
the row $(2)$ with the refined amplitudes of \cite{AS}.

Finally, different signed words can give different DAHA
superpolynomials even when their knots in $S^3$ are isotopic.
We discuss this phenomenon and a possible connection with
{\sf\em Legendrian knots} in Section~\ref{sec:isotopic-invariance}.

\subsection{The main theorem}\label{sec:signed-stabilization}
We first define the superpolynomials for signed words (and any $m\ge 1$).
This is via the polynomial representation of DAHA
of type $gl_N$, for $N\ge1$,  generic $q,t$
and $v=t^{1/2}$. See \cite{Book} and \cite[Sec.~2]{Ch}.
 Let $e_1,\ldots,e_N$ be the standard
orthonormal basis of $\mathbb R^N$ and 
\(
 \omega_m=e_1+\cdots+e_m\ \ (1\le m\le N)
\)
be the {\sf\em fundamental weights} of $gl_N$; they are all minuscule,
with $\omega_N$ the determinant weight.
Write $X_m=X_{\omega_m}$, $Y_m=Y_{\omega_m}$ for the
corresponding DAHA generators. For $b=\sum_{m=1}^{N}\ell_m\omega_m$
($\ell_m\in\mathbb Z$) set $X_b=\prod_m X_m^{\ell_m}$ and
$Y_b=\prod_m Y_m^{\ell_m}$. Thus $X_bX_c=X_{b+c}$ and $Y_bY_c=Y_{b+c}$.
Let $\rho$ be the half sum of the positive roots and $(\ ,\ )$
the Euclidean inner product. In the polynomial representation,
$X_b$ acts by multiplication by the corresponding Laurent monomial,
and $Y_b(1)=t^{(b,\rho)}$. The evaluation at $t^{-\rho}$
sends $X_b$ to $t^{-(b,\rho)}$. For a DAHA element $H$, define
its {\sf\em coinvariant} by
$\coin{H}=H(1)(t^{-\rho})$, and  $\coin{f}=f(t^{-\rho})$
for a Laurent polynomial $f(X)$.

The formulas for $X_m,Y_m$ in the
{\sf\em polynomial representation} are given in
\eqref{eq:gl-variables} and \eqref{eq:gl-Y}.
For $\omega_m$ ($1\le m\le N$), set
$\tW_\pi[m]=\tW_\pi(X_m,Y_m)$ and take its coinvariant
$\coin{\tW_\pi[m]}$. We use $X,Y$ without subscripts
only for the abstract letters of such words; the notation
$[m]$ means this substitution as above in ``abstract" $W$.
In the uncolored case, $\coin{\tW_\pi}$ will be sometimes used for
$\coin{\tW_\pi[1]}$. The braces refer to $gl_N$ unless
for $A_1$ reductions below.

We will denote by $\Hh_\pi(q,t,a)[m]\in \Z[q,t^{\pm 1},a]$, the DAHA 
superpolynomial
associated with $\pi$ and the weight $\omega_m$. It must
be $q^\bullet t^\bullet$-proportional to $\coin{\tW_\pi[m]}$,
have $gcd=1$ for all its coefficients, and with positive
 coefficient
of the smallest pure power of $t$ after the specialization
$a=-t^N$ for sufficiently large $N$.

The column $(1^m)$ and the
row $(m)$, with weights $\omega_m$ and $m\omega_1$,
correspond to the wedge and symmetric powers of the fundamental
representation, respectively. We use $[m]$ for the column
and omit $[1]$ for $\omega_1$
(the {\sf\em uncolored} case in topology). If rows considered, 
$[m\omega_1]$ will be used.  We may simply put $\Hh$ instead of 
$\Hh(q,t,a)[m]$ if it is clear what is considered.

Let $\mathbb X_j=X_{e_j}$, $\mathbb
Y_j=Y_{e_j}$ for the standard basis $\{e_j\}\subset \mathbb R^N$, 
and let
\[
 X_m=X_{\omega_m}=\mathbb X_1\cdots\mathbb X_m,\ \
 Y_m=Y_{\omega_m}=\mathbb Y_1\cdots\mathbb Y_m.
\]
The $\mathbb X_j, X_m$ are from $\HH_{N}$ and are 
generators of the {\sf\em polynomial
representation} described in 
Section~\ref{sec:polynomial-representation}.
In particular $X_1=\mathbb X_1$. 
To express the coinvariants of signed words in terms of $a$,
the following generators are important:
\begin{equation}\label{eq:tilde-XY}
 \widetilde{X}_m=t^{m(N-m)/2}X_m,\ \
 \widetilde{Y}_m=t^{m(N-m)/2}Y_m.
\end{equation}
In particular $\bigl\{\widetilde{X}_m\bigr\}\!=\!1$. The
the dependence on $N$ of the corresponding coinvariants 
becomes via  $a=-t^N$ (below).
For a signed word $\tW_\pi$, put
\[
 \nu(\pi)=\sum_{r=1}^s b_r,\ \
 \deg_X(\pi)=\sum_{r=1}^s c_r,\ \
 \mu(\pi)=\sum_{r=1}^s b_r\sum_{h=r}^s c_h .
\]
The sums $\nu(\pi)$ and $\deg_X(\pi)$ are the signed
degrees in $Y$ and $X$. Using \eqref{eq:tilde-XY}:
\begin{equation}\label{eq:rank-normalization}
 \coin{\tW_\pi(\widetilde{X}_m,\widetilde{Y}_m)}_{gl_N}
 =t^{m(N-m)(\nu(\pi)+\deg_X(\pi))/2}\coin{\tW_\pi[m]}_{gl_N}.
\end{equation}
Theorem~\ref{thm:general-duality}(i) states
that the left-hand side
of \eqref{eq:rank-normalization} stabilizes to a Laurent
polynomial $\widetilde{\mathfrak{H}}_\pi(q,t,a)[m]$.
Negative powers of $q,a$ may occur. By contrast,
$\Hh_\pi(q,t,a)[m]$ is in terms of  $q,t^{\pm1},a$ (with integral
coefficients).

The normalization of the coinvariants (DAHA-Jones polynomials)
in \cite[Sec.~3.2]{Ch} removes the common $q,t$-factor (possibly
with fractional exponents). The result is a polynomial in
$q,t$, not divisible by either, with integral coefficients
of gcd~$1$, and with a positive coefficient of the lowest pure
power of $t$. For signed words, we extend this normalization
as follows.

For 
\(
 \widetilde{G}=\sum_{d,e,f}g_{d,e,f}\,q^dt^e(-a)^f,
\)
let $gcd$ be $gcd$ of its nonzero coefficients, and
\[
 \alpha=-\min_{g_{d,e,f}\ne0}d,\ \
 \gamma=-\min_{g_{d,e,f}\ne0}f,\ \
 \beta=-\min_{g_{d,e,-\gamma}\ne0}e,
\]
where \(-\gamma\) is the smallest exponent 
of \(a\) in \(\widetilde{G}\); zero if there is no $a$. 
We set 
$G=\pm (gcd)^{-1}q^\alpha t^\beta(-a)^\gamma \widetilde{G}$.
The sign makes the coefficient of the first nonzero
term positive: order the degrees lexicographically first 
$q$, then $-a$ and $t$. The smallest degrees in $q$
and $a$ in $G$ are zero, and the smallest $t$-degree in the
coefficient of $a^0$ is zero. Negative $t$-degrees at positive
$a$-degrees are allowed. This is the passage from 
$\widetilde{\mathfrak{H}}$ to ${\mathfrak{H}}$ in the following
 theorem.

\begin{theorem}
\label{thm:general-duality}
(i) {\sf\em Stabilization.} Fix  $\pi$ and $m\ge 1$ as above. 
There exists 
a unique \(
 \widetilde{\mathfrak{H}}_\pi(q,t,a)[m]\in
       \mathbb Z[q^{\pm1},t^{\pm1},a^{\pm1}]
\)
such that for every $N\ge m$,
\begin{equation}\label{eq:all-rank-stabilization}
 \widetilde{\mathfrak{H}}_\pi(q,t,-t^N)[m]
 =\coin{\tW_\pi(\widetilde{X}_m,\widetilde{Y}_m)}_{gl_N}.
\end{equation}
It is unique such, even if we impose the latter condition
for one sufficiently large $N$. The nonsymmetric Pieri
formulas of Section~\ref{sec:rankfree-pieri} give it explicitly.

(ii) Accordingly, the superpolynomial
  $\Hh_\pi(q,t,a)[m]\in \Z[q,t^{\pm 1},a]$ 
is such that (\ref{eq:all-rank-stabilization}) hold up to 
$q^\bullet t^\bullet$,
$gcd=1$ for all its coefficients, and the coefficient must be positive
of the smallest pure power of $t$ after the specialization
at $a=-t^N$ for sufficiently large $N$. More explicitly,
\(
 \Hh_\pi(q,t,a)[m]
 =\pm q^\alpha t^\beta(-a)^\gamma
      \widetilde{\mathfrak{H}}_\pi(q,t,a)[m]
 \in\mathbb Z[q,t^{\pm1},a],
\) and one has:
\begin{equation}\label{eq:normalized-stabilization}
 \Hh_\pi(q,t,-t^N)[m]
 =\pm q^{-d_0}t^{-e_0}\coin{\tW_\pi[m]}
\text{ for sufficiently large } N,
\end{equation}
where $d_0,e_0$ are the respective smallest $q,t$-degrees; see also 
\cite[Sec.~3.2]{Ch}. 

(iii) {\sf\em Superduality}. Let $m=1$. As above,
 $\Hh_\pi=\pm q^\alpha t^\beta(-a)^\gamma
\widetilde{\mathfrak{H}}_\pi$. Then
\begin{align}\label{eq:coinvariant-superduality}
 &\widetilde{\mathfrak{H}}_\pi(q,t,a)
 =(qt)^{-\nu(\pi)}\widetilde{\mathfrak{H}}_\pi(t^{-1},q^{-1},a),\\
&\Hh_\pi(q,t,a)
  =(qt)^{\alpha+\beta-\nu(\pi)}
      \Hh_\pi(t^{-1},q^{-1},a),\label{eq:normalized-superduality}
\end{align}
where the exponent in the latter is the maximal $t$-degree of $\Hh_\pi$.
\sq
\end{theorem}

The proof of (i) by the Pieri formulas is in
Section~\ref{sec:rankfree-pieri}; (ii) follows by examining
the exponents after $a=-t^N$. Part (iii) is proved in
Section~\ref{sec:laurent-duality}.

\smallskip
\noindent{\bf More on normalization matters.}\ 
We will call the normalization in Theorem~\ref{thm:general-duality}(i)
{\sf\em Pieri normalization}. It comes naturally from our usage
of Pieri formulas.
The following simple  words illustrate its importance.

For $\pi=(1,1)$ the word is $YX$ and
$\widetilde{\mathfrak{H}}_\pi(q,t,a)[m]=q^{-m}$.
For $\pi=(-1,0)$ the word is $Y^{-1}$ and
$\widetilde{\mathfrak{H}}_\pi(q,t,a)[m]=(-a)^{-m}t^{m^2}$.
These follow from \eqref{eq:tilde-XY}, \eqref{eq:gl-Y},
and the evaluations of $Y_m(X_m)$ and $Y_m(1)$ in
Section~\ref{sec:polynomial-representation}.
In many examples the constant term of
$\Hh_\pi(q,t,0)[m]$ is $1$, but it can be not  $1$
or even vanish.

It need not be $1$ 
even in the uncolored case. For $\pi=(1,1,-1,1,-1,-1)$ and
$\widetilde{W}_\pi=YXY^{-1}XY^{-1}X^{-1}$, the Pieri formulas
of Section~\ref{sec:rankfree-pieri} give
{\small
\[
\mathfrak{H}_\pi={}2+(2t-1)q
 +a\bigl(t^{-1}+(3-t^{-1})q+(t-1)q^2\bigr)
 +a^2\bigl(q/t+(1-t^{-1})q^2\bigr).
\]
}

\noindent
Here $\mathfrak{H}_\pi(0,t,a)=2+a/t$, so the leading
coefficient is $2$, whereas the $gcd$ of the coefficients is $1$.
The corresponding knot is $8_{21}$: the planar diagram
of Section~\ref{sec:path-to-knot} reduces 
 to the diagram in \cite{KA} by Reidemeister
moves.

For the minimal possible $N=m$, we have $Y_m=\varpi^m$,
$Y_m(X_m^d)=q^{-md}X_m^d$ and $\{X_m^d\}=1$.
This includes $gl_1$, where $Y_1=\varpi$.
Accordingly,
\[
 \widetilde{\mathfrak{H}}_\pi(q,t,-t^m)[m]=q^{-m\mu(\pi)}, \ \
\Hh_\pi(q,t,-t^m)[m]
 =\pm q^{\alpha-m\mu(\pi)}t^{\beta+m\gamma}.
\]
In particular, $\Hh_\pi(q,t,-t)$ is not always $1$ for $m=1$.

\subsection{Refined Jones polynomials of pretzels}
\label{sec:pretzel-amplitudes}
The relation between the DAHA superpolynomials and the
refined Jones amplitudes of \cite[Eq.~(59)]{AS} is given
by coinvariants in type $A_1$.
For $i,j,k\in\mathbb Z$, let $R(i,j,k)$ be the ratio of the
uncolored amplitude of $P(2i+1,2j,2k+1)$ to the unknot
amplitude, given by \eqref{eq:AS}. 
Our formula~\eqref{eq:AS} also applies to negative twists,
since the diagonal twist operators of
\cite[Eqs.~(54)--(59)]{AS} are invertible for generic parameters.
Here the parameters are generic. We put
$F(i,j,k)=(qt)^{i+j+k}R(i,j,k)$.

\begin{theorem}\label{thm:words}
For integers $i,j,k$, $u=qt$ and the 
$A_1$-coinvariant $\{\cdots\}$, let
\begin{align}
 U_{i,j}&=q^{(i+2j+1)/2}t^{(i+j+3)/2}
       \coin{Y_1X_1^{i+1}Y_1^{-1}X_1^{-j}},\label{eq:U}\\
 V_{i,k}&=q^{(i+k+3)/2}t^{(i+k+4)/2}
       \coin{Y_1X_1^{i+1}Y_1^{-(k+1)}X_1^{-1}}.\label{eq:V}
\end{align}
For all integers $i,j,k$, one has:\, 
\(
 F(i,j,0)=U_{i,j},\ \  F(i,1,k)=V_{i,k},
\)
and
\begin{equation}\label{eq:all}
 F(i,j,k)=U_{i+k,j}+V_{i,k}-U_{i+k,1}.
\end{equation}
Also, \(
 F(i,j,k)-F(i+k,j,0)=u(1-t)(1-tu)[i]_u[k]_u\), where we set
$[r]_u=(1-u^r)/(1-u)$. In particular, this difference
does not depend on $j$. \sq
\end{theorem}
This theorem identifies the amplitudes, not the mapping
class group representation of \cite{AS} with DAHA of type
$A_1$. The proof is in Section~\ref{sec:pretzel-proof}.

The three coinvariants in \eqref{eq:all} can be extended to $a$ 
due to
Theorem~\ref{thm:general-duality}. Let us now use the corresponding
 Pieri
normalization $\widetilde{\mathfrak{H}}_{i,j,k}$.

\begin{theorem}[Pretzel polynomials]\label{thm:pretzel-lift}
For integers $i,j,k$, put $I=i+k$ and take the sequences
\[
\begin{aligned}
 \pi_0&=(1,I+1,-1,-j),& \tW_{\pi_0}&=YX^{I+1}Y^{-1}X^{-j},\\
 \pi_1&=(1,i+1,-k-1,-1),& \tW_{\pi_1}&=YX^{i+1}Y^{-(k+1)}X^{-1},\\
 \pi_2&=(1,I+1,-1,-1),& \tW_{\pi_2}&=YX^{I+1}Y^{-1}X^{-1}.
\end{aligned}
\]
Using Theorem~\ref{thm:general-duality} for these three words, let
 \begin{align}\label{eq:three-lift}
& \widetilde{\mathfrak{H}}_{i,j,k}(q,t,a)={}
 q^{I+j+1}t^{3-j}(-a)^{j-1}\widetilde{\mathfrak{H}}_{\pi_0}(q,t,a)\\
& +q^{I+2}t^{2-k}(-a)^k\widetilde{\mathfrak{H}}_{\pi_1}(q,t,a)
 -q^{I+2}t^2\widetilde{\mathfrak{H}}_{\pi_2}(q,t,a).\notag
 \end{align}
Then
\(
 \widetilde{\mathfrak{H}}_{i,j,k}(q,t,-t^2)=F(i,j,k)
 =(qt)^{i+j+k}R(i,j,k),
\)
and the superduality holds:
\(
 \widetilde{\mathfrak{H}}_{i,j,k}(q,t,a)
 =(qt)^{I+4}\widetilde{\mathfrak{H}}_{i,j,k}(t^{-1},q^{-1},a).
\)
For $k=0$ or $j=1$, the second or, respectively, the first summand
cancels with the third (any $a$). \sq
\end{theorem}

For the proof see Section~\ref{sec:pretzel-proof};
formulas \eqref{eq:rank-one-normalization}
and \eqref{eq:coinvariant-superduality} are used.
Note that the total degrees in $q,t$
of the three monomial factors in \eqref{eq:three-lift} are
$I+4,I+4-k,I+4$, respectively, while
$\nu(\pi_0)=\nu(\pi_2)=0$ and $\nu(\pi_1)=-k$.
Importantly,
 \eqref{eq:coinvariant-superduality} gives {\sf\em the same}
superduality factor $(qt)^{I+4}$ for each summand. 
\smallskip

\noindent{\bf Comments.}\ 
Recall that $\mathfrak{H}_\pi(q,t=q,a)$ is essentially the
 corresponding HOMFLY-PT polynomial due to
Theorem~\ref{thm:pretzel-homfly}. 
For general $q,t,a$, the answer can depend on the
pretzel presentation. Indeed, $P(1,2,1)$ and
$P(-1,-2,-1)$ both give $4_1$, whereas
\(
 \frac{a^2}{t^4}\widetilde{\mathfrak H}_{0,1,0}
 -\frac{qa^2}{t^3}\widetilde{\mathfrak H}_{-1,-1,-1}
 =a(1-q/t).
\)
See Section~\ref{sec:pretzel-homfly-proof}.

To illustrate Theorems~\ref{thm:words},
\ref{thm:pretzel-lift}, consider the uncolored tables of
\cite[pp.~17--19]{AS} (twenty distinct examples, counting
the trefoil once); see Section~\ref{sec:AS}.
For seventeen of them the normalized amplitude is a
normalized coinvariant of a single word. For the remaining
three, $10_{61}$, the granny knot and the square knot,
we have linear combinations with coefficients $1,1,-1$.
For the specific presentation $10_{61}=P(3,4,3)$, write
$\Hh_{10_{61}}$ for the monomial normalization of
\eqref{eq:three-lift}. With the words $YX^3Y^{-1}X^{-2}$,
$YX^2Y^{-2}X^{-1}$ and $YX^3Y^{-1}X^{-1}$ for $10_8$, $8_5$
and $8_2$, respectively, and with $YX^2$, $YX^3$ for $3_1$,
$5_1$, we obtain
\[
 \Hh_{10_{61}}
   =\Hh_{10_8}+\Hh_{8_5}-\Hh_{8_2}
   =\Hh_{10_8}+\Hh_{3_1}^2-\Hh_{5_1}.
\]
Its HOMFLY-PT specialization with the variables just defined is
\[
 \Hh_{10_{61}}(q=Q^2,t=Q^2,a=-\mathbbm{a}^2)
 =Q^4P_{10_{61}}(\mathbbm{a},Q-Q^{-1}).
\]
For the framing factors and the skein relation see
Section~\ref{sec:pretzel-skein-correction}: the connected
sum occurs after the middle twist is reduced to zero, not
for the original $10_{61}$. The mirror presentation of $4_1$
in \cite[Sec.~5]{AS} is also realized by a single signed word;
see Section~\ref{sec:AS}.

\subsection{Matching other theories}
\label{sec:homfly-conjecture}
Continuing, the match of our superpolynomials  with 
the HOMFLY-PT polynomials was established for any 
signed words
and the corresponding knots in $S^3$. Let us provide some details.
\smallskip

\noindent
{\bf Skein relations.}\ 
Write $P_K(\mathbbm{a},\mathbbm{z})$ for the reduced uncolored HOMFLY-PT
polynomial of a knot or link $K$. We use the standard skein variables
$\mathbbm{a},\mathbbm{z}$ and the convention
\[
 \mathbbm{a}P_+-\mathbbm{a}^{-1}P_-=\mathbbm{z}P_0,\ \  P_{\bigcirc}=1,
\]
where $P_+,P_-,P_0$ are for the oriented link
diagrams agreeing outside a disk and having respectively a positive
crossing, a negative crossing and the oriented smoothing inside it;
see \cite[Sec.~3.3]{Ch} and \cite{Jo}. 
The passage to DAHA is:
\[
 q=t=Q^2,\ \ a=-\mathbbm{a}^2,\ \ \mathbbm{z}=Q-Q^{-1},
\]
where we use $Q$ instead of usual $q$ in topological invariants.
Also our $[m]=[\omega_m]$ and $[m\omega_1]$
correspond to the colors $(1^m)$ and $(m)$ (columns and rows).
The standard {\sf\em reduced normalization} is imposed:
the division by the unknot value for  the same color.
The skein relation above is in the uncolored case.

Let $K(\pi)$ be the oriented knot obtained
from the elliptic path associated with $\widetilde{W}_\pi$ as 
in Section~\ref{sec:path-to-knot}.
Its isotopy class is independent of the admissible
perturbation and cuts
(Proposition~\ref{prop:path-independence}).
For $c_r>0$ for all $r$,
$K_{\rm JM}(\pi)$ will be the
{\sf\em signed Coxeter knot} for $\pi$,  i.e.,
the closure of the braid \eqref{eq:general-signed-JM} formed
the corresponding
multiplicative JM elements followed by the Coxeter element.
Theorem~\ref{thm:jm-homfly} proves
\eqref{eq:general-signed-HOMFLY} for $K_{\rm JM}(\pi)$.
Also, Theorem~\ref{thm:one-sign} provides the passage to the
cases when $b_r$ are all positive or all negative, or
all $c_r$ are negative.
For any $\pi$ and the corresponding
elliptic paths we prove the following general
theorem in the Appendix~\ref{sec:homfly-proof}.
Recall the integers $\nu(\pi)$ and $\mu(\pi)$ from
Section~\ref{sec:signed-stabilization}.

\begin{theorem}\label{thm:homfly}
For each nonempty signed word with sequence $\pi$ as above,
take the corresponding elliptic path as
in Section~\ref{sec:path-to-knot}. Let $m=1$ (the uncolored case). 
Then
\begin{equation}\label{eq:general-signed-HOMFLY}
 P_{K(\pi)}(\mathbbm{a},Q-Q^{-1})=
 Q^{2\nu(\pi)}\mathbbm{a}^{2(\mu(\pi)-\nu(\pi))}
 \widetilde{\mathfrak{H}}_\pi(q=Q^2,t=Q^2,a=-\mathbbm{a}^2).
\end{equation}
All admissible choices give the same $P_{K(\pi)}$
(Proposition~\ref{prop:path-independence}). 
\sq
\end{theorem}

The calculations verifying \eqref{eq:general-signed-HOMFLY},
including the five examples following Conjecture~3.9 in
\cite{Ch}, are in Section~\ref{sec:path-examples}.

\smallskip
\noindent
{\bf Adding colors.}\ 
Column colors $1^m$, those for the weights $\om_m$, are 
organic part of our construction, as well as in \cite{Ch}.
They can be actually for any minuscule weights, but the
stabilization is only conjectured. However we need 
the rows $(m)$, weights $m\omega_1$. They are the only
possible colors in the $A_1$-theory, and have other 
applications, including the Volume Conjecture.
(see \cite{IMMM,Ch}). The link to \cite{AS} is an immediate
motivation.

The nonsymmetric Pieri formulas from \cite{Ch4} work well
for any minuscule weights; see
Theorem~\ref{thm:general-duality}. We will  obtain
the formulas for the rows via the superduality,
where the corresponding Young diagrams are transposed.
In the DAHA approach, this is a theorem for iterated torus
links \cite{ChD2}.  

Generalizing \cite[Sec.~3.5]{Ch}, we define
$\Hh_\pi(q,t,a)[m\omega_1]$ by applying the normalization
of Theorem~\ref{thm:general-duality}(ii) to
$\Hh_\pi(t^{-1},q^{-1},a)[m]$.
For $m=1$ this gives $\Hh_\pi(q,t,a)$ by
Theorem~\ref{thm:general-duality}(iii).
For $m>1$ this is a new definition, which can now
be checked versus \cite{AS}.

The column and row formulas can be readily obtained
for many $\pi$, including very large $m\omega_1$; see
\cite{Ch} for positive Coxeter knots. 
The figure-eight is a good example of negative ones, and with 
a clear perspective to
reach the $a,q,t$-generalization of the Volume Conjecture.
Put $\pi_{4_1}=(1,1,-1,-1)$, so that
$\tW_{\pi_{4_1}}=YXY^{-1}X^{-1}$.
The subscript $4_1$ on $\Hh$ refers to this knot.

\begin{theorem}\label{thm:comm}
(i) Let $\pi=\pi_{4_1}=(1,1,-1,-1),\ m\ge 1$. Using the superduality,
\(\Hh_\pi(q,t,a)[m\omega_1]=\Hh_\pi(t^{-1},q^{-1},a)[m]\), which is
actually the definition. In the case of $A_1$,
\ $\Hh_\pi(q,t,a=-t^2)[m\omega_1]=
\Hh_\pi(t^{-1},q^{-1},a=-t^{-2})[m].$

(ii) Then 
$
 \Hh_\pi(q,t,-t^2)[1]=q^{3/2}t^2\{\tW_\pi[1]\}_{A_1}
 =1-t+qt-qt^2+qt^3,
$
and
\begin{align*}
 &\Hh_\pi(q,t,-t^2)[2\omega_1]={}1-t+(t^2-t)q
 +(t^3-2t^2+t)q^2+\\
&(-t^4+2t^3-2t^2+t)q^3
 +t^2q^4+(-t^5+2t^4-t^3)q^5+(t^6-t^5)q^6,
\end{align*}
which is our refined Jones polynomial for $2\om_1$. \sq
\end{theorem}

Here \(
 q^4t^{4N-8}\coin{\tW_\pi[2]}=\Hh_\pi(q,t,-t^N)[2]
\)
 \,for\, $N\ge 2$. Setting  $h=-a/t^2$, 
\begin{equation}\label{eq:omega2}
\begin{aligned}
\Hh_\pi(q,t,a)[2]=&{}(1-h)(1-h/t)
 +q(1+t)h(1-h)(t^{-1}-t+h)\\
 &+q^2h^2\bigl((1-t)(1-t^2)+t(1-t^2)h+t^2h^2\bigr).
\end{aligned}
\end{equation}
The superpolynomial for the row $(2)=2\om_1$ is then
{\small
\label{eq:symmetric-two}
\begin{align}
 &\Hh_\pi(q,t,a)[2\omega_1]
   ={}\Hh_\pi(t^{-1},q^{-1},a)[2]
   ={}1+a^4\,\frac{q^6}{t^2}+a\frac{(1+q)(1-q^2+tq^2)}t\\
    +\frac{a^2}{t^2}&\bigl(q^5t^2-q^5t+q^4+2q^3t
    -q^3+q^2t-q^2+q\bigr)
    +a^3\,\frac{q^3(1+q)(tq^2-q+1)}{t^2}.\notag
\end{align}
}
Theorem~\ref{thm:exttw} gives the formula for
$Y^rXY^{-1}X^{-1}$ for all columns $(1^m)$ and all
$r\ge0$. In particular, this proves Theorem~\ref{thm:comm}
and \eqref{eq:omega2}, and shows that no additional factor
is needed in \eqref{eq:symmetric-two}.
Section~\ref{sec:classical-degenerations} identifies the
$q=t$ specializations of these three figure-eight polynomials
with the corresponding reduced HOMFLY-PT polynomials.
See Section~\ref{sec:color-as} 
for details and connections.

\comment{
For the row $(2)$, Section~\ref{sec:color-as} 
establishes the coincidences of
the refined Jones amplitudes of \cite{AS} and our ones in various
cases, exactly and numerically.
This coincidence remains an open problem
for arbitrary rows $(m)$.
}

\smallskip
\noindent
{\bf Acknowledgements.}\ \, The author thanks Ian Philipp for
his great help with this work. Many thanks to Mikhail Khovanov   
for his kind interest and help.  This work was supported in part by 
a grant of access to OpenAI models through the ChatGPT 
for Academic Researchers program by the Simons Collaboration 
on New Structures in Low-dimensional Topology. Needless to say
that ChatGPT was very material, and that the author 
assumes full responsibility for the corresponding statements.

\section{Stabilization and superduality}
\label{sec:universal-duality}
We prove Theorem~\ref{thm:general-duality}. For a fixed signed
word $\tW_\pi$ and column $(1^m)$ we calculate the coinvariant
for all $N\ge m$ at once. The Pieri formulas give a rational
function of $q,t,a$ with $a=-t^N$. We prove that it is an
integral Laurent polynomial. For $m=1$ a second calculation
in terms of power sums gives superduality.

\subsection{DAHA and its
polynomial representation}
\label{sec:polynomial-representation}
We recall the action of the DAHA generators used to calculate
the coinvariants. For the defining relations see \cite{Book}
and \cite[Sec.~2]{Ch}. Let $N\ge1$ and let $e_1,\ldots,e_N$
be the standard orthonormal basis of $\mathbb R^N$. The
fundamental weights and the weight lattice of $gl_N$ are
\[
 \omega_m=e_1+\cdots+e_m\ (1\le m\le N),\ \
 P=\bigoplus_{j=1}^N\mathbb Ze_j=\bigoplus_{m=1}^N\mathbb Z\omega_m.
\]
The Weyl group $\mathfrak S_N$ permutes the $e_j$. The half sum
of the positive roots $e_j-e_k$ ($j<k$) is
\[
 \rho=\sum_{j=1}^N\bigl((N+1)/2-j\bigr)e_j
\]
as in \cite[Eq.~(2.2)]{Ch}. In particular
$(\rho,\omega_m)=m(N-m)/2$, which vanishes for the
determinant weight $\omega_N$.

The commuting DAHA generators corresponding to $e_j$ and $\omega_m$ are
\begin{equation}\label{eq:gl-variables}
 \mathbb X_j=X_{e_j},\ \
 X_m=X_{\omega_m}=\mathbb X_1\cdots\mathbb X_m
 \ \ (1\le j,m\le N).
\end{equation}
In particular, $X_1=\mathbb X_1$. For
$b=\sum_j b_je_j=\sum_m\ell_m\omega_m\in P$ we have
\[
 X_b=\prod_{j=1}^N\mathbb X_j^{b_j}=\prod_{m=1}^N X_m^{\ell_m},
 \ \  \ell_m=b_m-b_{m+1},\  b_{N+1}=0.
\]
Here $b_j$ is the coefficient of $e_j$ in the weight $b$.
In the polynomial representation $X_b$ acts by multiplication
by the monomial $X_b$. Either set of generators gives the same ring
\[
 \mathscr X=\mathbb Q[q^{\pm1},v^{\pm1},X_m^{\pm1}:1\le m\le N]
 =\mathbb Q[q^{\pm1},v^{\pm1},\mathbb X_j^{\pm1}:1\le j\le N],
 \ \ v=t^{1/2}.
\]
We extend scalars to $\mathbb Q(q,v)$ for the nonsymmetric
Macdonald polynomials. A permutation $w\in\mathfrak S_N$ and
a translation by $c\in P$ act by
\[
 w(X_b)=X_{w(b)},\ \  c(X_b)=q^{-(c,b)}X_b.
\]
Evaluation at $t^{-\rho}$ is defined by
\begin{equation}\label{eq:gl-evaluation}
 \coin{X_b}=t^{-(\rho,b)},\ \
 \coin{\mathbb X_j}=t^{j-(N+1)/2}.
\end{equation}
For a DAHA element $H$ acting in the polynomial representation,
$\coin{H}_{gl_N}=\coin{H(1)}$. We omit the subscript $gl_N$
throughout this section when the rank is clear.

Here and below products of operators act from right to left.
For $1\le j<N$, let $s_j$ exchange the $j$th and $(j+1)$st
entries of a weight, or the variables $\mathbb X_j$ and $\mathbb X_{j+1}$
when acting on $f\in\mathscr X$.
The Hecke generators act by
\begin{equation}\label{eq:gl-hecke}
 \begin{aligned}
 T_j(f)&=v s_j(f)+(v-v^{-1})
 \frac{s_j(f)-f}{\mathbb X_j\mathbb X_{j+1}^{-1}-1},\\
 T_j^{-1}(f)&=v^{-1}s_j(f)+(v^{-1}-v)
 \frac{s_j(f)-f}{\mathbb X_{j+1}\mathbb X_j^{-1}-1}.
 \end{aligned}
\end{equation}
They satisfy the braid relations and $(T_j-v)(T_j+v^{-1})=0$.
The cyclic operator $\varpi$ and its inverse act by substitution
\[
 \begin{aligned}
 \varpi(\mathbb X_j)&=\mathbb X_{j+1}\ (j<N),&
 \varpi(\mathbb X_N)&=q^{-1}\mathbb X_1,\\
 \varpi^{-1}(\mathbb X_j)&=\mathbb X_{j-1}\ (j>1),&
 \varpi^{-1}(\mathbb X_1)&=q\mathbb X_N.
 \end{aligned}
\]
The commuting generators $Y_{e_j}$ are given by
\[
 \mathbb Y_j=Y_{e_j}
   =T_{j-1}^{-1}\cdots T_1^{-1}\varpi T_{N-1}\cdots T_j
 \ \ (1\le j\le N).
\]
An empty product is $1$. For the fundamental weights set
\[
 Y_m=Y_{\omega_m}=\mathbb Y_1\cdots\mathbb Y_m
 \ \ (1\le m\le N).
\]
Using the braid relations and $\varpi^{-1}T_j\varpi=T_{j-1}$
for $2\le j<N$, we obtain
\begin{equation}\label{eq:gl-Y}
 \begin{aligned}
 Y_m&=\varpi^m (T_{N-m}\cdots T_1)(T_{N-m+1}\cdots T_2)
                   \cdots(T_{N-1}\cdots T_m),\\
 Y_m^{-1}&=(T_m^{-1}\cdots T_{N-1}^{-1})
                   \cdots(T_1^{-1}\cdots T_{N-m}^{-1})\varpi^{-m}.
 \end{aligned}
\end{equation}
In each formula there are $m$ parenthesized factors, each with
$N-m$ Hecke operators. In particular $Y_N=\varpi^N$ and
$Y_N(X_N^d)=q^{-Nd}X_N^d$ for $d\in\mathbb Z$. For $gl_1$
there are no $T_j$ and $Y_1(f(X_1))=f(q^{-1}X_1)$.
For comparison, applying \eqref{eq:gl-Y} to
$X_m=\mathbb X_1\cdots\mathbb X_m$ gives
\[
 Y_m(X_m)=q^{-m}v^{-m(N-m)}X_m,\ \
 Y_1(X_m)=q^{-1}v^{2m-N-1}X_m.
\]
Indeed, $T_j$ acts on $\mathbb X_j$ by
$T_j(\mathbb X_j)=v^{-1}\mathbb X_{j+1}$ and on a polynomial
symmetric in $\mathbb X_j,\mathbb X_{j+1}$ by multiplication by
$v$. Thus $Y_1^m(X_m)=t^{m(m-1)/2}Y_m(X_m)$ and
$Y_m\ne Y_1^m$ for $m>1$.
For $b=\sum_m \ell_m\omega_m$ put $Y_b=\prod_m Y_m^{\ell_m}$.
Multiplication by $X_m^{\pm1}$ and the formulas for $T_j$ and
$Y_m^{\pm1}$ give the {\sf\em polynomial representation}
of $\HH_N$ on $\mathscr X$. Equivalently,
one may use $X_m^{\pm1},T_j,\varpi^{\pm1}$.
Recall from \eqref{eq:tilde-XY} that
$\widetilde{X}_m=t^{m(N-m)/2}X_m$,
$\widetilde{Y}_m=t^{m(N-m)/2}Y_m$.
By \eqref{eq:gl-hecke}, \eqref{eq:gl-evaluation} and
\eqref{eq:gl-Y}, we obtain
$T_j(1)=v$, $\coin{T_j(f)}=v\coin{f}$, and
$Y_b(1)=t^{(\rho,b)}$.
The operators $T_j^{\pm1}$ commute with multiplication by
any Laurent polynomial symmetric in the $\mathbb X_s$.
For $j\ge2$, $T_j$ commutes with both $X_1$ and $Y_1$.


\smallskip\noindent{\bf The anti-involution \mathversion{bold}{$\vph$}.}\
For the comparison of words with identical coinvariants we need
the anti-involution $\vph$ of \cite[Secs.~2.3--2.4]{Ch}.
It reverses products, fixes $q,t$ and satisfies
\[
 \vph(X_b)=Y_b^{-1},\ \
 \vph(Y_b)=X_b^{-1},\ \
 \vph(T_j)=T_j.
\]
For the coinvariant we have
\begin{equation}\label{eq:phi-coinvariant}
 \coin{\vph(H)}=\coin{H}\ \ (H\in\HH_N).
\end{equation}
Indeed, by the Poincar\'e--Birkhoff--Witt theorem for DAHA
\cite{Book}, $\HH_N$ is spanned by $X_bT_wY_c$, where $b,c\in P$,
$w\in\mathfrak S_N$, and $T_w$ is a product of the $T_j$
along a reduced expression of $w$ (one of minimal length).
By the evaluation formulas above,
\[
 \coin{X_bT_wY_c}=t^{-(\rho,b)+(\rho,c)}v^{\ell(w)},
\]
where $\ell(w)$ is the length of that expression.
The image under $\vph$ is $X_{-c}T_{w^{-1}}Y_{-b}$. The two
values coincide since $\ell(w^{-1})=\ell(w)$. We use $\vph$
below and the involution $\eta$ of \cite[Sec.~2]{Ch} in
Section~\ref{sec:one-sign}.

\subsection{Pieri formulas and stabilization}
\label{sec:rankfree-pieri}
To extend the stabilization argument of \cite[Sec.~3.4]{Ch}
to signed words, we need the Pieri formulas for multiplication
by both $X_m$ and $X_m^{-1}$. We work in the basis of
{\sf\em nonsymmetric Macdonald polynomials} $E_b$, $b\in P$,
in which the $Y_m$ are diagonal.

For $b=\sum_j b_je_j$ let $r_j(b)$ be the position of $b_j$
when the entries of $b$ are arranged in increasing order,
keeping equal entries in their original order. Then
\begin{equation}\label{eq:pieri-full-eigenvalues}
 \begin{gathered}
 r_j(b)=1+\#\{k:b_k<b_j\}+\#\{k<j:b_k=b_j\},\\
 \mathbb Y_j(E_b)=q^{-b_j}t^{(N+1)/2-r_j(b)}E_b
 \ \ (1\le j\le N).
 \end{gathered}
\end{equation}
These eigenvalues and the leading term $X_b$ determine $E_b$.
For the order of the monomials and the evaluation formula see
\cite[Secs.~4--5]{Ch4}. In particular, $E_{\omega_m}=X_m$
and $\coin{E_b}\ne0$ for generic $q,t$. Put
\[
 \e_b=E_b/\coin{E_b},\ \  \coin{\e_b}=1.
\]
We use the generators $\widetilde{X}_m,\widetilde{Y}_m$ of
\eqref{eq:tilde-XY}.
For every $1\le m\le N$, define the {\sf\em Pieri coefficients} of
$\widetilde{X}_m^{\pm1}$ by
\begin{equation}\label{eq:pieri-coefficients}
 \widetilde{X}_m^{\pm1}(\e_b)=\sum_{c\in P} C_{bc}^{[m],\pm}\e_c.
\end{equation}
The coefficients for $X_m^{\pm1}$ itself are obtained by
multiplication by $t^{\mp m(N-m)/2}$. Since
$Y_m=\mathbb Y_1\cdots\mathbb Y_m$,
\begin{equation}\label{eq:pieri-Y-eigenvalue}
 \widetilde{Y}_m^{\pm1}(\e_b)=
 \left((-a)^m q^{-\sum_{j=1}^m b_j}
       t^{-\binom m2-\sum_{j=1}^m r_j(b)}\right)^{\pm1}\e_b
 \ (a=-t^N).
\end{equation}

For a word with integer parameters, an exponent can vanish.
In computing the coinvariant we omit zero powers and combine
adjacent powers of the same generator. A power of
$\widetilde{X}_m$ at the left end contributes the factor $1$,
by evaluation. A power $\widetilde{Y}_m^d$ at the right end
contributes the factor $t^{dm(N-m)}=(-a)^{dm}t^{-dm^2}$,
by \eqref{eq:pieri-Y-eigenvalue} at $b=0$. We include it in
$\widetilde{\mathfrak{H}}_\pi(q,t,a)[m]$ in the Pieri normalization.

\smallskip\noindent{\bf Multiplication by
\mathversion{bold}{$\widetilde{X}_1^{\pm1}$}.}\
We give the Pieri rules of \cite[Sec.~5]{Ch4} in our
$gl_N$ notation, following \cite[Sec.~3.4]{Ch}. The first
step involves only two adjacent entries of the weight.
For $1\le j<N$ let $\zeta_j$ be the eigenvalue of
$\mathbb Y_{j+1}\mathbb Y_j^{-1}$ on $\e_b$. Thus
\[
 \zeta_j=q^{b_j-b_{j+1}}t^{r_j(b)-r_{j+1}(b)}.
\]
For $b_j\ne b_{j+1}$ we have
\begin{align}
 vT_j^{-1}(\e_b)
 &=\frac{t\zeta_j-1}{\zeta_j-1}\e_{s_j(b)}
 +\frac{(1-t)\zeta_j}{\zeta_j-1}\e_b,
 \label{eq:pieri-local}\\
 v^{-1}T_j(\e_b)
 &=\frac{\zeta_j-t^{-1}}{\zeta_j-1}\e_{s_j(b)}
 +\frac{t^{-1}-1}{\zeta_j-1}\e_b.
 \label{eq:pieri-local-inv}
\end{align}
If $b_j=b_{j+1}$, both operators on the left fix $\e_b$.

For clarity, let us derive the coefficients from
\eqref{eq:pieri-full-eigenvalues}. Denote the eigenvalue of
$\mathbb Y_j$ on $\e_b$ by $y_j$. The relation
$\mathbb Y_j T_j^{-1}=T_j\mathbb Y_{j+1}$ gives
\[
 (\mathbb Y_j-y_{j+1})\bigl(vT_j^{-1}(\e_b)\bigr)
   =(t-1)y_{j+1}\e_b .
\]
As $T_j$ commutes with $\mathbb Y_j+\mathbb Y_{j+1}$ and all
$\mathbb Y_k$ for $k\ne j,j+1$, the only possible other term
has the two eigenvalues interchanged. For unequal entries
its label is $s_j(b)$. For equal entries the interchanged
eigenvalues do not occur, by the order of the ties.
The coefficient of $\e_b$ is
$(t-1)y_{j+1}/(y_j-y_{j+1})$.
The sum of the coefficients is $1$, by evaluation.
This gives \eqref{eq:pieri-local}, and $T_j=T_j^{-1}+v-v^{-1}$
gives \eqref{eq:pieri-local-inv}.

The second step is the affine transformation
\begin{equation}\label{eq:pieri-affine}
 (X_1T_1\cdots T_{N-1})(\e_b)
   =\e_{(b_N+1,b_1,\ldots,b_{N-1})}.
\end{equation}
Indeed, $\vph(X_1T_1\cdots T_{N-1})=\varpi^{-1}$ by
\eqref{eq:gl-Y}. Applying $\vph$ to the commutation relations
between $\varpi^{-1}$ and $\mathbb X_j^{-1}$ shows that the
new $\mathbb Y_j$-eigenvalues, in order, are
$q^{-1}y_N,y_1,\ldots,y_{N-1}$. They give the indicated label
by \eqref{eq:pieri-full-eigenvalues}. The coefficient is $1$
since $\coin{X_1}=v^{1-N}$ and each $T_j$ multiplies
the evaluation by $v$.

It follows from
\[
 \widetilde{X}_1=(X_1T_1\cdots T_{N-1})(vT_{N-1}^{-1})\cdots(vT_1^{-1})
\]
that $\widetilde{X}_1$ acts by \eqref{eq:pieri-local} for
$j=1,\ldots,N-1$, followed by \eqref{eq:pieri-affine}.
For $\widetilde{X}_1^{-1}$ first apply the inverse of
\eqref{eq:pieri-affine}, sending $b$ to $(b_2,\ldots,b_N,b_1-1)$,
then \eqref{eq:pieri-local-inv} for $j=N-1,\ldots,1$.

\smallskip\noindent{\bf Multiplication by
\mathversion{bold}{$\widetilde{X}_m^{\pm1}$}.}\
For all columns it suffices to use the preceding formulas
together with $T_j\mathbb X_jT_j=\mathbb X_{j+1}$. This relation
gives
\begin{equation}\label{eq:pieri-all-colors}
 \begin{aligned}
 \widetilde{X}_m
 &=\prod_{j=1}^m
 \bigl((v^{-1}T_{j-1})\cdots(v^{-1}T_1)\,
 \widetilde{X}_1\,(v^{-1}T_1)\cdots(v^{-1}T_{j-1})\bigr),\\
 \widetilde{X}_m^{-1}
 &=\prod_{j=1}^m
 \bigl((vT_{j-1}^{-1})\cdots(vT_1^{-1})\,
 \widetilde{X}_1^{-1}\,(vT_1^{-1})\cdots(vT_{j-1}^{-1})\bigr).
 \end{aligned}
\end{equation}
Indeed, the $j$th factor in the first formula is multiplication
by $t^{(N-1)/2-(j-1)}\mathbb X_j$. The factors commute, their
product is $\widetilde{X}_m=t^{m(N-m)/2}X_m$, and the second formula
uses their inverses. Equations
\eqref{eq:pieri-local}--\eqref{eq:pieri-all-colors}
specify every $C_{bc}^{[m],\pm}$.

\smallskip\noindent{\bf Proof of Theorem~\ref{thm:general-duality}(i),
 (ii).}\
Fix $m$ and $\pi$. Starting with $\e_0=1$, apply the factors
of the word from right to left using \eqref{eq:pieri-coefficients}
and \eqref{eq:pieri-Y-eigenvalue}. Let $f_b$ be the coefficients
in the resulting expansion. Since $\coin{\e_b}=1$, we have
\[
 \tW_\pi(\widetilde{X}_m,\widetilde{Y}_m)(1)=\sum_b f_b\e_b,\ \
 \coin{\tW_\pi(\widetilde{X}_m,\widetilde{Y}_m)}=\sum_b f_b .
\]
The difficulty is that a label $b$ has
$N$ entries and a single multiplication by $\widetilde{X}_1$
already uses $N-1$ Hecke operators. We show that only the
first $m$ entries and the multiplicities of the other entries
are needed. We will then replace $t^N$ by $-a$.

Identify the basis vectors whose weights agree in the first
$m$ entries and differ by permutations of the remaining entries.
In the vector space spanned by the $\e_b$, take the quotient by the
subspace generated by all such differences. By
\eqref{eq:pieri-local}, this is precisely the sum of the images
of $vT_j^{-1}-1$ for $j>m$ (the interchange coefficient is
nonzero for unequal entries, and equal entries contribute zero).
Evaluation annihilates this subspace. The factors of each
product in \eqref{eq:pieri-all-colors}, including each
$\widetilde{X}_1^{\pm1}$, commute with these $T_j$ by the
polynomial representation formulas, and hence preserve
the subspace. The eigenvalues \eqref{eq:pieri-Y-eigenvalue}
are also constant on the corresponding classes of labels.
Thus we can calculate the coinvariant in this quotient.

Write a label in the quotient as $(b_1,\ldots,b_m;\tau)$,
where $\tau$ is the multiset of nonzero entries after the
first $m$. Write $|\tau|$ for their number, with multiplicities.
The remaining $N-m-|\tau|$ entries are zero.
We arrange the last $N-m$ entries in increasing order
after each application of $\widetilde{X}_1^{\pm1}$ or of
$vT_j^{-1},v^{-1}T_j$ for $j<m$. For the latter operators,
use \eqref{eq:pieri-local}, \eqref{eq:pieri-local-inv}.
For $\widetilde{X}_1$ apply \eqref{eq:pieri-local} in order
from left to right, first to positions $1,2$, then $2,3$,
and so on. Finally \eqref{eq:pieri-affine} moves the last
entry to the first position and increases it by one.
For $\widetilde{X}_1^{-1}$ first move the first entry to the
last position and decrease it by one, then apply
\eqref{eq:pieri-local-inv} from right to left.
To obtain a calculation of bounded length as $N$ increases,
we perform all the steps across a block of equal entries
among the last $N-m$ in a single calculation.

Consider one summand. Denote by $c$ the entry moving through
the block. At the start of the multiplication this is $b_1$
for $\widetilde{X}_1$ and $b_1-1$ for $\widetilde{X}_1^{-1}$.
Suppose the next block consists of $K$ copies of $d\ne c$.
For each integer $h$ write $M_h$ for its multiplicity in the
current weight and put $L_h=\sum_{g<h}M_g$. At the start of
the block let $J_h$ count the entries $h$ strictly to the left
of $c$ when moving to the right and strictly to its right when
moving to the left. The initial value of $\zeta_j$ is
\[
 \zeta=
 \begin{cases}
 q^{c-d}t^{L_c-L_d+J_c-J_d} &(\widetilde{X}_1),\\
 q^{d-c}t^{L_d+M_d-J_d-L_c-M_c+J_c} &(\widetilde{X}_1^{-1}).
 \end{cases}
\]
Indeed, writing $r(c),r(d)$ for the ranks of the two adjacent
entries, they are $L_c+J_c+1,L_d+J_d+1$ when moving to the right,
and $L_c+M_c-J_c,L_d+M_d-J_d$ when moving to the left.
In the summand in which an interchange is made, the entry
$c$ passes one entry $d$ and the power of $t$ in $\zeta$
decreases by one for the next interchange. Thus the coefficient
of the summand in which $c$ passes the entire block is
\begin{equation}\label{eq:pieri-forward-compressed}
 \prod_{j=0}^{K-1}\frac{t^{1-j}\zeta-1}{t^{-j}\zeta-1}
   =\frac{t\zeta-1}{t^{1-K}\zeta-1}
   \ \ (\widetilde{X}_1),
\end{equation}
and for the inverse multiplication the coefficient is
\begin{equation}\label{eq:pieri-inverse-compressed}
 t^{-K}\frac{t\zeta-1}{t^{1-K}\zeta-1}
   \ \ (\widetilde{X}_1^{-1}).
\end{equation}
If at one step the two entries are left in place, the moving
entry at the next step is $d$. The subsequent interchanges
within this block involve equal entries and contribute $1$.
The place where $c$ was left does not affect the result in the
quotient. Indeed, for $\widetilde{X}_1$ the entries left
behind in this block occupy positions $\ge m$ until the
final cyclic shift moves them to positions $>m$. For
$\widetilde{X}_1^{-1}$ they are already in positions $>m$.
In all these summands the block left behind contains
one $c$ and $K-1$ copies of $d$, and the next moving entry is
$d$. Their total coefficient is one minus the coefficient in
\eqref{eq:pieri-forward-compressed} or
\eqref{eq:pieri-inverse-compressed}, respectively, since each
step preserves the sum of coefficients. In both cases add the
multiplicities in the block left behind to the $J_h$.
If $c=d$, there is a single summand with coefficient $1$.

Only the block of zeros can have unbounded length. It has
$K=N-m-|\tau|$ entries at the start of the multiplication.
For instance, when $m=1$, $\widetilde{X}_1(\e_0)$ has just
the label $(1;\varnothing)$ with coefficient $1$.
For $\widetilde{X}_1^{-1}(\e_0)$ the entry $-1$ moves to the
left across $N-1$ zeros, with initial $\zeta=qt^{N-1}$.
Formula~\eqref{eq:pieri-inverse-compressed} gives the two
labels and coefficients
\[
 (-1;\varnothing):\ \frac{t(aq+1)}{a(qt-1)},\ \
 (0;\{-1\}):\ -\frac{t+a}{a(qt-1)}.
\]

For the whole word $\tW_\pi$ we apply $\widetilde{X}_1^{\pm1}$
exactly $m\sum_{r=1}^s|c_r|$ times in \eqref{eq:pieri-all-colors}
before combining adjacent powers. Each application changes
one entry by $1$ or $-1$ up to permutation. All other operators
either permute entries or act diagonally. Thus
$m\sum_{r=1}^s|c_r|$ bounds the sum of the absolute values of
all entries, independently of $N$. Only finitely many labels
$(b_1,\ldots,b_m;\tau)$ and blocks of nonzero entries can occur.

For each such label the multiplicity of zero is $N$ minus a
fixed integer. The ranks in \eqref{eq:pieri-full-eigenvalues}
and the exponents of $t$ in the block formulas are therefore
affine functions of $N$. Replacing $t^{kN+j}$ by $(-a)^kt^j$
gives a finite recurrence with rational coefficients in $q,t,a$.
Summing the final coefficients gives a rational function
satisfying \eqref{eq:all-rank-stabilization} for all sufficiently
large $N$. This determines it uniquely. Indeed, after clearing
denominators it suffices to show that a Laurent polynomial
vanishing at $a=-t^N$ for infinitely many $N$ is zero.
For large $N$ the terms with distinct $a$-degrees have disjoint
sets of $t$-degrees after this substitution.

One specialization suffices if we know in advance that all
$t$-degrees of the Laurent polynomial lie in a fixed interval
$[e_1,e_2]$ and $N>e_2-e_1$. Indeed, the $t$-degrees coming from
$(-a)^f$ lie in $[e_1+Nf,e_2+Nf]$, and these intervals are
disjoint for distinct $f$.
Without such a bound the uniqueness argument uses infinitely
many $N$.

\smallskip\noindent{\bf Specialization for  
\mathversion{bold}{$N\ge m$}.}\
The denominators arising in the recurrence are products of powers
of $q,t,a$ and factors
\[
 1-q^d t^j(-a)^k,\ \ d\ne0,
\]
since equal entries require no division. They remain nonzero
for generic $q,t$ at $a=-t^N$ for every $N$.

A label $(b_1,\ldots,b_m;\tau)$ occurs in the quotient for
$gl_N$ only if $|\tau|\le N-m$. Starting with $\e_0$, we show
by induction that all other labels have zero coefficient at
$a=-t^N$. Indeed, the number $|\tau|$ can increase only when
a nonzero moving entry takes the place of a zero in the last
$N-m$ positions. If $|\tau|=N-m$, the zero block is empty.
At $K=0$ both \eqref{eq:pieri-forward-compressed} and
\eqref{eq:pieri-inverse-compressed} give $1$ for passing this
block and hence $0$ for replacing a zero. An entry equal to
zero also passes the empty block unchanged. Thus the recurrence
agrees at each step with that for $gl_N$. No pole can cancel a
vanishing coefficient in a subsequent step. This proves
\eqref{eq:all-rank-stabilization} for every $N\ge m$.

In particular, for $N=m$ the multiset $\tau$ is empty.
The two factors $t^{m(N-m)/2}$ in \eqref{eq:tilde-XY} equal $1$.
Since $Y_m(X_m^d)=q^{-md}X_m^d$ and $\coin{X_m^d}=1$, the factor
from $Y_m^{b_r}$ is $q^{-mb_r\sum_{h=r}^s c_h}$. Their product
is $q^{-m\mu(\pi)}$, including for $gl_1$.

\smallskip\noindent{\bf Laurent integrality.}\
We first prove integrality at $a=-t^N$. Put
$\widetilde{\mathbb X}_j=t^{(N-1)/2}\mathbb X_j$.
The operators $vT_j$, $v^{-1}T_j$, their inverses, and
$\varpi^{\pm1}$ preserve
\[
 \mathbb Z[q^{\pm1},t^{\pm1},
       \widetilde{\mathbb X}_1^{\pm1},\ldots,\widetilde{\mathbb X}_N^{\pm1}]
\]
by the Hecke formulas \eqref{eq:gl-hecke} and the displayed
substitution formulas for $\varpi^{\pm1}$ in
Section~\ref{sec:polynomial-representation}.
Multiplication by
\[
 \widetilde{X}_m=t^{-m(m-1)/2}\widetilde{\mathbb X}_1\cdots
\widetilde{\mathbb X}_m
\]
and by its inverse preserves this ring. In \eqref{eq:gl-Y},
$\widetilde{Y}_m$ is $\varpi^m$ times a product of $m(N-m)$
factors $vT_j$. Its inverse uses the factors $v^{-1}T_j^{-1}$.
Acting on $1$ and evaluating at $\widetilde{\mathbb X}_j=t^{j-1}$
therefore gives an integral Laurent polynomial in $q,t$ for
every signed word.
To deduce integrality before specialization, put
$R=\mathbb Z[t^{\pm1},a^{\pm1}]$. Each denominator factor
$1-q^d t^j(-a)^k$ is a unit in $R[q^{\pm1}]$ times a monic
polynomial in $q$ with invertible constant term. After multiplying
the rational function by a power of $q$, we can divide its
numerator by such a monic denominator in $R[q]$. At $a=-t^N$,
the remainder divided by this denominator is Laurent in $q$ by
the preceding paragraph and regular at $q=0$ by the constant term
condition. Hence it is a polynomial in $q$, which must be zero
since the remainder has smaller degree than the denominator.
Each coefficient of the remainder vanishes for infinitely many
$N$ and is therefore zero in $R$. This proves integrality in
Theorem~\ref{thm:general-duality}(i).

At $t=1$, $T_j$ acts by $s_j$ and $Y_m$ acts by the
$q^{-1}$-shifts of the first $m$ variables. Thus
$\widetilde{\mathfrak{H}}_\pi(q,1,-1)[m]=q^{-m\mu(\pi)}$.
Consequently the Laurent polynomial in (i) and each of its
specializations at $a=-t^N$ are nonzero and have coefficient
$\gcd$ equal to $1$.

\smallskip\noindent{\bf The normalization in
Theorem~\ref{thm:general-duality}(ii).}\
By \eqref{eq:rank-normalization} and (i), for every $N\ge m$
we have
\[
 \Hh_\pi(q,t,-t^N)[m]
 =\pm q^\alpha t^{\beta+N\gamma+
    m(N-m)(\nu(\pi)+\deg_X(\pi))/2}\coin{\tW_\pi[m]}_{gl_N}.
\]
We explain why the powers and the sign in this formula give
\eqref{eq:normalized-stabilization} for all sufficiently large $N$.

A monomial $q^dt^e(-a)^f$ becomes $q^dt^{e+Nf}$ at $a=-t^N$.
For sufficiently large $N$, the exponents $e+Nf$ are ordered
first by $f$, then by $e$. Thus the smallest $q$-degree of the
specialized Laurent polynomial in (i) is $-\alpha$, and the
smallest $t$-degree is $-\beta-N\gamma$. Indeed, $-\beta$ is the
smallest $t$-degree among the terms of $a$-degree $-\gamma$.
After multiplication by $q^\alpha t^{\beta+N\gamma}$ both
minima are zero. The first nonzero coefficient in the order
$d,f,e$ now multiplies the smallest pure power of $t$.
The choice of $-a$ in the expansion ensures that its sign is
unchanged by specialization. Choosing the overall sign to make
this coefficient positive gives \eqref{eq:normalized-stabilization}.
Here $d_0,e_0$ are the smallest $q$- and $t$-degrees of the
unscaled coinvariant $\bigl\{\tW_\pi[m]\bigr\}_{gl_N}$.
\sq

\subsection{Useful action formula}\label{sec:action-formulas}
For $m=1$ we give another calculation of the coinvariant.
The purpose is to see directly how the substitution
$(q,t)\mapsto(t^{-1},q^{-1})$, with $a$ fixed, affects it.
For this we will use $t\widetilde{Y}_1$ in place of
$\widetilde{Y}_1$. The resulting factor in the coinvariant
is $t^{\nu(\pi)}$.

Recall from the proof of (i) that
$\widetilde{\mathbb X}_s=t^{(N-1)/2}\mathbb X_s$,
so $\widetilde{X}_1=\widetilde{\mathbb X}_1$. Put
\begin{equation}\label{eq:normalized-power-sums}
 P_r=(1-t^r)\sum_{s=1}^N\widetilde{\mathbb X}_s^r\ \
(r\in\mathbb Z\setminus\{0\}).
\end{equation}
At fixed $N$ the $P_r$ are symmetric Laurent polynomials.
To give the formulas for all $N$ at once we first take
$a,\widetilde{X}_1$ and the entries of
$\mathbf P=(P_r)_{r\ne0}$ to be independent variables.
We use boldface for the sequence to distinguish it from the
weight lattice $P$. Consider the finite sums
\[
 F=\sum_d f_d(\mathbf P)\widetilde{X}_1^d,\ \
 f_d\in\mathbb Q(q,t)[a^{\pm1}][P_r:\ r\ne0],\ \ d\in\mathbb Z .
\]
Multiplication by $\widetilde{X}_1^{\pm1}$ changes $d$ to
$d\pm1$. We will give two mutually inverse operators on these
sums which specialize to $(t\widetilde{Y}_1)^{\pm1}$ in
$\mathscr X$ upon setting $a=-t^N$,
$\widetilde{X}_1=t^{(N-1)/2}\mathbb X_1$ and substituting
\eqref{eq:normalized-power-sums}.

\smallskip\noindent{\bf The Hecke operators on monomials.}\
For $d>0$, \eqref{eq:gl-hecke} gives
\begin{align*}
 vT_s(\mathbb X_s^d)&=\mathbb X_{s+1}^d+
 (1-t)\sum_{r=1}^{d-1}\mathbb X_s^{d-r}\mathbb X_{s+1}^r,\\
 vT_s(\mathbb X_s^{-d})&=t\left(\mathbb X_{s+1}^{-d}+(1-t^{-1})
 \sum_{r=0}^{d-1}\mathbb X_s^{r-d}\mathbb X_{s+1}^{-r}\right).
\end{align*}
By homogeneity the same identities hold for
$\widetilde{\mathbb X}_s,\widetilde{\mathbb X}_{s+1}$.
Apply $vT_s$ successively for $s=1,\ldots,N-1$.
After the step with index $s$ no later Hecke operator changes
the exponent of $\mathbb X_s$. That of $\mathbb X_{s+1}$ is
positive for positive initial degree, and nonpositive for
negative initial degree. In the latter case every factor $vT_s$
contributes a factor $t$, even after this exponent becomes zero.

\smallskip\noindent{\bf Elements of plethystic.}\
To sum the terms in these Hecke actions over all $N$ variables,
we use the following polynomials in the entries of $\mathbf P$.
Define $\mathcal F_0^\pm(\mathbf P)=1$,
$\mathcal F_j^\pm(\mathbf P)=0$ for $j<0$, and, for $j>0$,
\begin{equation}\label{eq:F-definition}
 \mathcal F_j^\pm(\mathbf P)=
 \sum_{\substack{m_1,\ldots,m_j\ge0\\\sum_{r=1}^j r m_r=j}}
 \prod_{r=1}^j\frac{P_{\pm r}^{m_r}}{r^{m_r}m_r!}.
\end{equation}
For example, $\mathcal F_1^\pm(\mathbf P)=P_{\pm1}$ and
$\mathcal F_2^\pm(\mathbf P)=\tfrac12(P_{\pm1}^2+P_{\pm2})$.
Equivalently, with $z$ a formal variable,
\[
 \sum_{j\ge0}\mathcal F_j^\pm(\mathbf P)z^j
   =\exp\Bigl(\sum_{r\ge1}P_{\pm r}z^r/r\Bigr).
\]
We write $\mathcal F_j^\pm$ for $\mathcal F_j^\pm(\mathbf P)$.

\begin{lemma}\label{lem:F-identities}
Let $\mathbf P=(P_r)_{r\ne0}$ and $\mathbf Q=(Q_r)_{r\ne0}$
be sequences in a commutative $\mathbb Q$-algebra, with
addition and negation defined entrywise. For $j>0$,
\begin{equation}\label{eq:F-recurrence}
 j\mathcal F_j^\pm(\mathbf P)=\sum_{r=1}^jP_{\pm r}
     \mathcal F_{j-r}^\pm(\mathbf P).
\end{equation}
For $j\ge0$,
\begin{equation}\label{eq:F-addition}
 \mathcal F_j^\pm(\mathbf P+\mathbf Q)=\sum_{k=0}^j
    \mathcal F_k^\pm(\mathbf P)\mathcal F_{j-k}^\pm(\mathbf Q).
\end{equation}
Replacing $P_{\pm r}$ by $c^rP_{\pm r}$ for $r>0$ multiplies
$\mathcal F_j^\pm(\mathbf P)$ by $c^j$. For a Laurent monomial $M$,
if $P_r=M^r$ for all $r\ne0$, then $\mathcal F_j^\pm=M^{\pm j}$
for $j\ge0$. If $P_r=-M^r$, then $\mathcal F_1^\pm=-M^{\pm1}$
and $\mathcal F_j^\pm=0$ for $j>1$.
\end{lemma}
\proof
The recurrence follows by differentiating the above generating
series in $z$, and the addition formula by multiplying the
series for the two sequences. The scaling formula results from
$z\mapsto cz$. In the last two cases the series are
$(1-M^{\pm1}z)^{-1}$ and $1-M^{\pm1}z$, respectively.\sq

For the power sums in \eqref{eq:normalized-power-sums},
$P_r=\sum_{s=1}^N(\widetilde{\mathbb X}_s^r-
(t\widetilde{\mathbb X}_s)^r)$.
By the lemma the generating series specializes to
\[
 \prod_{s=1}^N\frac{1-(t\widetilde{\mathbb X}_s)^{\pm1}z}
                       {1-\widetilde{\mathbb X}_s^{\pm1}z}.
\]
Taking the coefficient of $z^j$ gives
\begin{equation}\label{eq:F-coordinate-sum}
 \mathcal F_j^\pm(\mathbf P)=
 \sum_{\substack{\ell_1,\ldots,\ell_N\ge0\\\ell_1+\cdots+\ell_N=j}}
 \prod_{s:\,\ell_s>0}(1-t^{\pm1})\widetilde{\mathbb X}_s^{\pm\ell_s}.
\end{equation}
Here $j\ge0$ and the empty product is $1$.

\smallskip\noindent{\bf Action on Laurent monomials.}\
For $r\in\mathbb Z$ put $Z_r=(t\widetilde{Y}_1)(\widetilde{X}_1^r)$.
The formulas for $Z_r$ use the sequence
$\mathbf P'=(P'_r)_{r\ne0}$ obtained by omitting the first
generator from each power sum. Thus
\[
 P'_r=P_r-(1-t^r)\widetilde{X}_1^r
      =(1-t^r)\sum_{s=2}^N\widetilde{\mathbb X}_s^r\ \ (r\ne0).
\]
In the product for $\widetilde{Y}_1$ in \eqref{eq:gl-Y}, apply
the factors $vT_s$ using the monomial formulas above. Then
$\varpi$ sends $\widetilde{\mathbb X}_N^r$ to
$q^{-r}\widetilde{X}_1^r$.
Suppose we start with exponent $\pm d$, $d>0$. At each step
a nonzero exponent left at position $s$ gives the factor
$1-t^{\pm1}$, apart from $t$ at every step for the negative
sign. After $\varpi$ these positions give the generators
with indices $2,\ldots,N$. Thus for exponent $\pm j$ in
$\widetilde{X}_1$ the sum over these positions gives
$\mathcal F_{d-j}^\pm(\mathbf P')$ by
\eqref{eq:F-coordinate-sum}. We have $j\ge1$ for the positive
sign, whereas $j=0$ is allowed for the negative sign.
Including the extra $t$ in $t\widetilde{Y}_1$, we obtain
\begin{equation}\label{eq:dual-forward}
 \begin{aligned}
 Z_d&=t\sum_{j=1}^d(\widetilde{X}_1/q)^j\mathcal F_{d-j}^+(\mathbf P')
       &&(d>0),\\
 Z_{-d}&=-a\sum_{j=0}^d(q/\widetilde{X}_1)^j\mathcal F_{d-j}^-(\mathbf P')
       &&(d\ge0).
 \end{aligned}
\end{equation}
In particular $Z_0=-a$. These formulas use $t^N=-a$.
Write $Z_r(\mathbf P)$ for the right-hand sides of
\eqref{eq:dual-forward}, with the indicated expressions for $P'_r$
in terms of $\mathbf P$ and $\widetilde{X}_1$.

\smallskip\noindent{\bf The actions of \mathversion{bold}
{$(t\widetilde{Y}_1)^{\pm1}$}.}\
Since the Hecke operators commute with multiplication by
symmetric polynomials, only $\varpi$ changes the coefficients
depending on $\mathbf P$. Put
\[
 \Delta P_r=(1-t^r)(q^{-r}-1)\widetilde{X}_1^r,\ \
 \Delta\mathbf P=(\Delta P_r)_{r\ne0}.
\]
We have $\varpi(P_r)=P_r+\Delta P_r$. Thus for
$F=\sum_r f_r(\mathbf P)\widetilde{X}_1^r$ as above, the action of
$t\widetilde{Y}_1$ is $\sum_r f_r(\mathbf P+\Delta\mathbf P)Z_r$.

For the inverse action, first consider $t\widetilde{Y}_1$
followed by the substitution $\mathbf P\mapsto
\mathbf P-\Delta\mathbf P$, keeping $\widetilde{X}_1$ fixed.
This gives $\sum_r f_r(\mathbf P)Z_r(\mathbf P-\Delta\mathbf P)$.
We show that in this expression $q,t$ enter the coefficients
of the operator only through $t/q$.

Indeed, the substitution replaces $P'_r$ in
\eqref{eq:dual-forward} by
$P_r-(1-t^r)(\widetilde{X}_1/q)^r$. By \eqref{eq:F-addition},
\[
 \begin{aligned}
 &\mathcal F_j^\pm\Bigl(
    \bigl(P_r-(1-t^r)(\widetilde{X}_1/q)^r\bigr)_{r\ne0}\Bigr)\\
 &\ =\mathcal F_j^\pm(\mathbf P)
   +(t^{\pm1}-1)\sum_{k=1}^j
     t^{\pm(k-1)}(\widetilde{X}_1/q)^{\pm k}
       \mathcal F_{j-k}^\pm(\mathbf P).
 \end{aligned}
\]
Insert this in \eqref{eq:dual-forward} and sum the geometric
progressions. We obtain the triangular formulas
\begin{equation}\label{eq:dual-compensated}
 \begin{aligned}
 Z_d(\mathbf P-\Delta\mathbf P)
    &=\sum_{j=1}^d(t/q)^j\widetilde{X}_1^j
                     \mathcal F_{d-j}^+(\mathbf P)&& (d>0),\\
 Z_{-d}(\mathbf P-\Delta\mathbf P)
    &=-a\sum_{j=0}^d(q/t)^j\widetilde{X}_1^{-j}
                     \mathcal F_{d-j}^-(\mathbf P)&& (d\ge0).
 \end{aligned}
\end{equation}
Indeed, the coefficients of
$(\widetilde{X}_1/q)^j\mathcal F_{d-j}^+(\mathbf P)$
and $(q/\widetilde{X}_1)^j\mathcal F_{d-j}^-(\mathbf P)$
in the two sums, apart from $-a$ in the second, are
\[
 t\left(1+(t-1)\sum_{k=0}^{j-2}t^k\right)=t^j,\ \
 1+(t^{-1}-1)\sum_{k=0}^{j-1}t^{-k}=t^{-j}.
\]
An empty sum is zero.

The action followed by the substitution $\mathbf P-\Delta\mathbf P$
is linear over the ring of polynomials in the formal $P_r$
with coefficients in $\mathbb Q(q,t)[a^{\pm1}]$. By
\eqref{eq:dual-compensated} this operator is triangular on the
span of $\widetilde{X}_1,\ldots,\widetilde{X}_1^d$ and on the span
of $1,\widetilde{X}_1^{-1},\ldots,\widetilde{X}_1^{-d}$.
The diagonal coefficients $(t/q)^j$ for $\widetilde{X}_1^j$
($j>0$) and $-a(q/t)^j$ for $\widetilde{X}_1^{-j}$ ($j\ge0$)
are units, so the operator is invertible on each of these
spans. The substitution itself is also invertible, by replacing
$\mathbf P-\Delta\mathbf P$ with $\mathbf P+\Delta\mathbf P$.
To deal with negative powers of $t\widetilde{Y}_1$ in the
signed word, we write $Z'_r$ for the images of
$\widetilde{X}_1^r$ under the inverse triangular map. The formulas are
\begin{equation}\label{eq:dual-inverse}
 \begin{aligned}
 Z'_d&=(q/t)^d\sum_{j=1}^d\widetilde{X}_1^j
             \mathcal F_{d-j}^+(-\mathbf P)&& (d>0),\\
 Z'_{-d}&=-a^{-1}(t/q)^d\sum_{j=0}^d\widetilde{X}_1^{-j}
             \mathcal F_{d-j}^-(-\mathbf P)&& (d\ge0).
 \end{aligned}
\end{equation}
They follow by composition from
$\sum_{j=0}^d\mathcal F_j^\pm(\mathbf P)
\mathcal F_{d-j}^\pm(-\mathbf P)=\delta_{d,0}$,
which is \eqref{eq:F-addition} for the zero sequence
($\delta_{d,0}=1$ for $d=0$ and $0$ otherwise).
To calculate the inverse action on $F$, first make the
substitution $\mathbf P-\Delta\mathbf P$ for $\mathbf P$ and
then apply the inverse triangular map. Write $[\widetilde{X}_1^r]$
for the coefficient of $\widetilde{X}_1^r$ in a Laurent sum,
keeping the $P_r$ formal. The two action formulas are
\begin{equation}\label{eq:universal-operators}
 \begin{aligned}
 (t\widetilde{Y}_1)(F)&=\sum_r f_r(\mathbf P+\Delta\mathbf P)Z_r,\\
 (t\widetilde{Y}_1)^{-1}(F)&=\sum_r
  \Bigl([\widetilde{X}_1^r]
     F(\widetilde{X}_1,\mathbf P-\Delta\mathbf P)\Bigr)Z'_r.
 \end{aligned}
\end{equation}
In particular, $Z'_r=(t\widetilde{Y}_1)^{-1}(\widetilde{X}_1^r)$.
At $a=-t^N$ and \eqref{eq:normalized-power-sums}, the first
formula gives the DAHA action. To check the second, apply the
first to its right-hand side before specializing. The result
is $F$. After specialization the DAHA operator
$t\widetilde{Y}_1$ is invertible on $\mathscr X$, so the
second formula gives its inverse, regardless of the relations
among the power sums at this $N$.

\subsection{Proof of superduality}\label{sec:laurent-duality}
To prove Theorem~\ref{thm:general-duality}(iii), consider the
involution before specialization
\[
 (q,t)\longmapsto(t^{-1},q^{-1})
\]
with $a$, $\widetilde{X}_1$, and the formal $P_r$ fixed.
The ratios $t/q,q/t$ are invariant, and so is each
$\Delta P_r$ because $(1-t^r)(q^{-r}-1)$ is unchanged.
Hence both the substitution and the triangular formulas
\eqref{eq:dual-compensated} commute with the involution.
So do their inverses, and therefore both operators
$(t\widetilde{Y}_1)^{\pm1}$ given by \eqref{eq:universal-operators}.
Multiplication by $\widetilde{X}_1^{\pm1}$ clearly commutes as well.

At $t^{-\rho}$ we have $\widetilde{\mathbb X}_s=t^{s-1}$,
so the evaluation in \eqref{eq:normalized-power-sums} gives
\[
 \widetilde{X}_1=1,\ \ P_r=1-t^{Nr}=1-(-a)^r.
\]
With $a$ independent this last substitution also commutes
with the involution. We now have
\[
 t^{\nu(\pi)}\widetilde{\mathfrak{H}}_\pi(q,t,a)=
 \left.\tW_\pi(\widetilde{X}_1,t\widetilde{Y}_1)(1)\right|_{
            \widetilde{X}_1=1,\ P_r=1-(-a)^r}.
\]
Indeed, each $Y^{b_r}$ in $\tW_\pi$ gives the additional
factor $t^{b_r}$ on the right. Thus for every $N\ge1$ the
two sides agree at $a=-t^N$ by \eqref{eq:all-rank-stabilization},
which proves the identity. Since the right-hand side is
invariant under the involution, we obtain
\[
 \widetilde{\mathfrak{H}}_\pi(q,t,a)
  =(qt)^{-\nu(\pi)}\widetilde{\mathfrak{H}}_\pi(t^{-1},q^{-1},a).
\]
In (ii) the factor $\pm q^\alpha t^\beta(-a)^\gamma$
becomes $\pm t^{-\alpha}q^{-\beta}(-a)^\gamma$ under the
involution. This gives \eqref{eq:normalized-superduality}.
The smallest $q$-degrees of the two sides are $0$ and
$\alpha+\beta-\nu(\pi)-\max\deg_t\Hh_\pi$, respectively.
Thus the exponent of $qt$ is $\max\deg_t\Hh_\pi$.
Comparing also the largest $q$-degrees gives
\[
 \max\deg_q\Hh_\pi+\min\deg_t\Hh_\pi=\max\deg_t\Hh_\pi,
\]
where the extrema are over all $a$-degrees.
This proves Theorem~\ref{thm:general-duality}(iii). \sq


\smallskip\noindent{\bf Relation to Conjecture~3.9 of
\cite{Ch}.}\
In particular we obtain the uncolored superduality conjectured
there for the words $W_\lambda Y^{-1}X^{-1}YX$ and their
products by $X$ on the right. Here $W_\lambda$ is the word
of the Young diagram $\lambda$ in the notation of \cite{Ch},
before the final $X$ is appended. The conjecture on the degree in
$a$ remains open in general. Theorem~\ref{thm:homfly} gives the
uncolored HOMFLY-PT specialization for the knots obtained from
the corresponding elliptic paths under the hypotheses of that
theorem. The identification of these knots with those obtained
by other constructions requires a separate proof.

\section{The \texorpdfstring{$A_1$}{A1}-reductions for pretzel knots}
\label{sec:AS}
Why do two subfamilies suffice for the calculation of the refined
Jones amplitudes of all $P(2i+1,2j,2k+1)$? Recall from
Section~\ref{sec:pretzel-amplitudes} that $F(i,j,k)$ is the
uncolored amplitude of \cite{AS} divided by the unknot amplitude
and multiplied by $(qt)^{i+j+k}$. We will see that
$F(i,j,k)-F(i+k,j,0)$ is independent of $j$. Thus it suffices
to calculate $F$ for $k=0$ and for $j=1$. In each case we give
a single DAHA word in type $A_1$ (Theorem~\ref{thm:words}).
The $a$-stabilizations of these words in type $gl_N$ then give
the three terms of \eqref{eq:three-lift}
(Theorem~\ref{thm:pretzel-lift}).

These pretzels belong to the family constructed in
\cite[Eq.~(52)]{AS} using a Heegaard surface of genus two in
$S^3$. A few occur in the tables of \cite[pp.~17--19]{AS}.
The construction for arbitrary signed words in
Section~\ref{sec:signed-stabilization} does not require such a
presentation of the knot.

Work in $A_1$, with $X_1=X_{\omega_1}$, $Y_1=Y_{\omega_1}$,
$u=qt$, $v=t^{1/2}$. Unless a subscript specifies otherwise,
the braces in this section refer to the $A_1$ coinvariant.
The polynomial representation in this case is on Laurent
polynomials in $X_1$ over $\mathbb Q(q^{1/2},v)$, with
coinvariant evaluation at $X_1=v^{-1}$. Its Hecke generator
$T$ and the operator $\varpi$ are given by
\begin{equation}\label{eq:rank1}
\begin{gathered}
 T(f(X_1))=v f(X_1^{-1})+
 (v-v^{-1})\frac{f(X_1^{-1})-f(X_1)}{X_1^2-1},\\
 Y_1=\varpi T,\ \  \varpi(f(X_1))=f(q^{1/2}X_1^{-1}).
\end{gathered}
\end{equation}
To compare this action with that for $gl_2$ in
Section~\ref{sec:polynomial-representation}, substitute
$\mathbb X_1=X_1$, $\mathbb X_2=X_1^{-1}$. This preserves
the Hecke action and the evaluation at $t^{-\rho}$. The two
actions of $\varpi$ differ by a factor on homogeneous polynomials
of degree $d$. Indeed, on $\mathbb X_1^r\mathbb X_2^{d-r}$,
applying $\varpi$ in $gl_2$ before substitution gives
$q^{r-d}X_1^{d-2r}$, whereas applying $\varpi$ in $A_1$ after
substitution gives $q^{r-d/2}X_1^{d-2r}$. Thus the factor for
$Y_1$ is $q^{d/2}$. When $Y_1^{b_r}$ acts in
$\tW_\pi[1]$, the degree is $d=\sum_{h=r}^s c_h$.
Multiplying the factors $q^{b_rd/2}$ and using
\eqref{eq:rank-normalization} for $gl_2$, we obtain
\begin{equation}\label{eq:rank-one-normalization}
 \coin{\tW_\pi(\widetilde{X}_1,\widetilde{Y}_1)}_{gl_2}
 =q^{-\mu(\pi)/2}t^{(\nu(\pi)+\deg_X(\pi))/2}
   \coin{\tW_\pi[1]}_{A_1}.
\end{equation}
Here $\tW_\pi[1]=\tW_\pi(X_1,Y_1)$ on the right.
The left-hand side is $\widetilde{\mathfrak{H}}_\pi(q,t,-t^2)$
in the Pieri normalization of Theorem~\ref{thm:general-duality}(i).

Evaluating $\varpi T(f)$ at $X_1=v^{-1}$ gives
\begin{equation}\label{eq:eval}
 \coin{Y_1(f(X_1))}=
 \frac{(1-tu)f(u^{-1/2})-(1-t)f(u^{1/2})}{v(1-u)}.
\end{equation}
For a word beginning with $Y$ (with exponent $1$),
\eqref{eq:eval} gives its coinvariant from two values of the
Laurent polynomial obtained by applying the rest of the word
to $1$. We will use these evaluations to compare the
dependence on the twist parameters with \cite[Eq.~(59)]{AS}.

For $(n_1,n_2,n_3)=(2i+1,2j,2k+1)$ the ratio $R(i,j,k)$
of the uncolored amplitude to that of the unknot is given by
\cite[Eq.~(59)]{AS},
\begin{equation}\label{eq:AS}
 R(i,j,k)=p\bigl(1+c(u^{-i-j}+u^{-j-k})
 +d u^{-i-k}+e u^{-i-j-k}\bigr),
\end{equation}
where
\[
 p=\frac{u^2(1-t)^2}{(1-u)^2},\
 c=\frac{tu-1}{u(1-t)},\
 d=\frac{(1-tu)(1-q)}{tq^2(1-t)^2},\
 e=\frac{(1-tu)(1+u)}{u^2(1-t)}.
\]
As the diagonal twist operators in \cite[Eqs.~(54)--(59)]{AS}
are invertible for generic $q,t$, we can use all
$i,j,k\in\mathbb Z$. Multiplying \eqref{eq:AS} by $u^{i+j+k}$
gives
\begin{equation}\label{eq:ASnorm}
 F(i,j,k)=p\bigl(u^{i+j+k}+c(u^i+u^k)+d\,u^j+e\bigr).
\end{equation}
In particular,
\[
 F(i,j,k)-F(i+k,j,0)=pc(u^i+u^k-u^{i+k}-1),
\]
as claimed. Before proving the general formula, we compare
\eqref{eq:AS} with the $A_1$ coinvariants for Coxeter pretzels
and twist knots.

\subsection{Coxeter pretzels P(3,-2,2r+1)}
The pretzels $P(3,-2,2r+1)$, $r\ge1$, have a negative even
twist and a positive DAHA word. Indeed, the Coxeter braid for
the transpose of the Young diagram $(r+1,1)$ is
\[
 \sigma_1^{2r}\sigma_2\sigma_1^2\sigma_2\sigma_1\sigma_2
\]
in the three-strand braid group with Artin generators
$\sigma_1,\sigma_2$. Its closure gives this pretzel up to the
choice of mirror, as in \cite[Appendix on the Volume Conjecture
for hooks]{Ch}. We compare the word
$\tW_{\pi_r}=YX^rYX^2$, $\pi_r=(1,r,1,2)$, with
\eqref{eq:AS} at $(i,j,k)=(1,-1,r)$.
By \eqref{eq:rank-one-normalization} and
\eqref{eq:positive-normalization},
\[
 \Hh_{\pi_r}(q,t,-t^2)=u^{(r+4)/2}\coin{Y_1X_1^rY_1X_1^2}.
\]
We omit the arguments $(q,t,-t^2)$ in the next formulas.
For every integer $j$, formula \eqref{eq:eval} gives
\[
 S_j=v u^{j/2}\coin{Y_1X_1^j}
    =\frac{1-tu-(1-t)u^j}{1-u}.
\]
Also $Y_1(X_1^2)=q^{-1}v^{-1}X_1^2+v^{-1}-v$. Consequently
\begin{equation}\label{eq:hook}
\begin{aligned}
 \Hh_{\pi_r}&=S_{r+2}+(1-t)q^2t S_r\\
 &=\frac{(1-tu)(1+q^2t(1-t))-q^2t(1-t)u^r}{1-u}.
\end{aligned}
\end{equation}
For the amplitude in \cite{AS},
$R(1,-1,r)=p(1+c)+p(cu+d/u+e)u^{-r}$.
Substitution gives
\[
 qp(1+c)=-\frac{q^2t(1-t)}{1-u},\ \
 qp(cu+d/u+e)=\frac{(1-tu)(1+q^2t(1-t))}{1-u}.
\]
Hence $\Hh_{\pi_r}=qu^r R(1,-1,r)$. In particular
\[
\begin{gathered}
 \Hh_{\pi_{r+2}}=(1+u)\Hh_{\pi_{r+1}}-u\Hh_{\pi_r},\\
 \Hh_{\pi_{r+1}}-\Hh_{\pi_r}=q^{r+2}t^{r+1}(1-t).
\end{gathered}
\]
The recurrence has the same explanation on both sides.
In \eqref{eq:AS}, $qu^rR(1,-1,r)$ is a linear combination
of $1$ and $u^r$ with coefficients independent of $r$.
In \eqref{eq:eval}, multiplication by $u^{1/2}X_1$ multiplies
the two values $f(u^{-1/2})$, $f(u^{1/2})$ by $1$ and $u$,
respectively.

\smallskip\noindent{\bf The knot K12n242.}\
For $K12n242=P(-2,3,7)$, the Young diagrams $(3,2)$ and $(4,1)$
give the same superpolynomial for all $a$ (see
Section~\ref{sec:positive-isotopy} and \cite[Secs.~3.4,6.4]{Ch}).
Let us see directly how the two $A_1$ calculations agree.
For $(4,1)$ we have \eqref{eq:hook} with $r=3$. For $(3,2)$,
$\pi=(1,1,1,3)$ and $\tW_\pi=YXYX^3$.
Equations (6.3)--(6.4) of \cite{Ch} give
\[
\begin{aligned}
\Hh_\pi(q,t,a)={}&u^5+
 (1+aq)(u^4+(1+q)u^3+qu^2+qu)\\
 &+(1+aq)(1+aq^2)(1+u+u^2).
\end{aligned}
\]
Here $t$ is replaced by $(qt)^{-1}$ in the formula of
\cite{Ch}, and the polynomial is multiplied by $(qt)^5$.
For the $A_1$ reduction, \eqref{eq:rank1} gives
\[
 q^{7/2}t^3\coin{Y_1X_1Y_1X_1^3}
 =S_4+(1-t)q^2t S_2+(1-t)q^4t^3
 =S_5+(1-t)q^2t S_3=\Hh_{\pi_3}.
\]
For the second equality use $S_{j+1}-S_j=(1-t)u^j$.
Thus the common amplitude at $a=-t^2$ for these diagrams is
\[
 1+qt+q^2t-qt^2+q^3t^2-q^2t^3-q^3t^3+q^4t^3-q^4t^4.
\]
For the next pretzel $P(-2,3,9)=K14n6022$ the Young diagram
$(5,1)$ gives $\Hh_{\pi_4}(q,t,-t^2)$
(\cite[Sec.~6.4]{Ch}).

\subsection{Twist knots P(1,2r,1)}
In a twist knot $P(1,2r,1)$ both odd bands have one half-twist.
For $r=0,1,2$ we obtain the unknot, $4_1$ and $6_1$, respectively.
For $k=0$ and $i=0$, Theorem~\ref{thm:words} uses $YXY^{-1}X^{-r}$.
It is convenient to put $r$ in the exponent of $Y$,
since $Y_1$ acts on the fixed space $\operatorname{span}(1,X_1^2)$
in $A_1$. Indeed,
\[
 \vph(Y_m X_m Y_m^{-1}X_m^{-r})
       =Y_m^r X_m Y_m^{-1}X_m^{-1}.
\]
By \eqref{eq:phi-coinvariant} the coinvariants coincide in
$gl_N$ for every $N\ge m$. In the Pieri normalization the
second is the first multiplied by
$t^{m(N-m)(r-1)}=(-a)^{m(r-1)}t^{-m^2(r-1)}$ at $a=-t^N$,
by \eqref{eq:rank-normalization}. Thus the standard normalization
of Theorem~\ref{thm:general-duality}(ii) gives the same
$\Hh$ for the two words.

We first calculate the $A_1$ coinvariant for the figure-eight
knot, where $r=1$ and $\pi_{4_1}=(1,1,-1,-1)$. We obtain
\begin{equation}\label{eq:f8}
 q^{3/2}t^2\coin{Y_1X_1Y_1^{-1}X_1^{-1}}
       =1-t+qt-qt^2+qt^3.
\end{equation}
We have
$(X_1Y_1^{-1}X_1^{-1})(1)=q^{-1/2}\bigl(v^{-1}+(v^{-1}-v)X_1^2\bigr)$.
Apply $Y_1$ using $Y_1(1)=v$,
$Y_1(X_1^2)=q^{-1}v^{-1}X_1^2+v^{-1}-v$,
and evaluate at $X_1=v^{-1}$. This proves \eqref{eq:f8}.
Its right-hand side is $q^2t^3$ times the expression in
\cite[Eq.~(53)]{AS}.

We use \eqref{eq:f8} and the case $r=0$ to prove that
\begin{equation}\label{eq:twist}
 u^r R(0,r,0)=
 q^{r+1/2}t^{(r+3)/2}\coin{Y_1^rX_1Y_1^{-1}X_1^{-1}}.
\end{equation}
The operator $qvY_1$ sends $1\mapsto u$ and
$X_1^2\mapsto X_1^2+q(1-t)$, so the eigenvalues on
$\operatorname{span}(1,X_1^2)$ are $u,1$.
The starting vector in this normalization is
\[
 q^{1/2}t^{3/2}(X_1Y_1^{-1}X_1^{-1})(1)=t+t(1-t)X_1^2,
\]
with evaluation $1$.
For the amplitude of \cite{AS}, \eqref{eq:AS} gives
\[
 R(0,r,0)=1+\frac{(1-t)(1-tu)}{1-u}(u^{-r}-1).
\]
Both sides of \eqref{eq:twist} satisfy the recurrence with
characteristic roots $1,u$, that is, each sequence $f_r$
satisfies $f_{r+2}=(1+u)f_{r+1}-uf_r$. They coincide at
$r=0$ by the displayed formulas, and at $r=1$ by \eqref{eq:f8}.
Both characteristic roots are nonzero, so the recurrence
also gives \eqref{eq:twist} for negative $r$.

The relation of the commutator $YXY^{-1}X^{-1}$ to the
loop in Conjecture~3.9 of \cite{Ch} is discussed in
Section~\ref{sec:signed-recipe}.

\subsection{The case of P(2i+1,2j,2k+1)}\label{sec:pretzel-proof}
We calculate $F(i,j,0)$ and $F(i,1,k)$ using \eqref{eq:eval}.
The difference obtained from \eqref{eq:ASnorm} then gives the
general case. Recall that $u=qt$, $v=t^{1/2}$.

\smallskip\noindent{\bf Proof of Theorem~\ref{thm:words}.}\
For the coinvariants $U_{i,j}$ and $V_{i,k}$ in
\eqref{eq:U}--\eqref{eq:V}, use the formula \eqref{eq:eval} and the Laurent
geometric sum $[j]_u=(1-u^j)/(1-u)$ for every integer $j$.
Since $T^{-1}=T-(v-v^{-1})$ and $Y_1^{-1}=T^{-1}\varpi$,
the inverse Hecke action gives, for every $j\in\mathbb Z$,
\[
 Y_1^{-1}(X_1^{-j})=q^{-j/2}v^{-1}
 \left(X_1^{-j}+(1-t) X_1^{2-j}\frac{1-X_1^{2j}}{1-X_1^2}\right).
\]
For $j\ge0$ we have
$X_1^{2-j}(1-X_1^{2j})/(1-X_1^2)
=\sum_{r=1}^j X_1^{-j+2r}$ (zero for $j=0$).
For $j<0$ the sum becomes $-\sum_{r=j+1}^0 X_1^{-j+2r}$.
Multiplying by $X_1^{i+1}$, applying \eqref{eq:eval} and
including the factor $q^{(i+2j+1)/2}t^{(i+j+3)/2}$ in
\eqref{eq:U} gives
\begin{equation}\label{eq:calcW}
 U_{i,j}=\frac{(1-tu)(u^j+(1-t)[j]_u)
       -(1-t)u^{i+1}(1+(1-t)u[j]_u)}{1-u}.
\end{equation}
Using $(1-u)[j]_u=1-u^j$, this is the right-hand side
of \eqref{eq:ASnorm} at $k=0$.

To find $V_{i,k}$, we need the action of $Y_1^{-(k+1)}$ on
$X_1^{-1}$ in \eqref{eq:V}. The space
$\operatorname{span}(X_1^{-1},X_1)$ is invariant under $Y_1^{-1}$
since
\[
 (q^{1/2}vY_1^{-1})(X_1^{-1})=X_1^{-1}+(1-t)X_1,\ \
 (q^{1/2}vY_1^{-1})(X_1)=uX_1.
\]
The matrix is invertible (its eigenvalues are $1,u$).
For every integer $k$, its $(k+1)$-st power sends $X_1^{-1}$ to
$X_1^{-1}+(1-t)[k+1]_uX_1$. Following multiplication by $X_1^{i+1}$,
formula \eqref{eq:eval} gives
\[
 V_{i,k}=\frac{(1-tu)(u+(1-t)[k+1]_u)
       -(1-t)u^{i+1}(1+(1-t)u[k+1]_u)}{1-u}.
\]
This is \eqref{eq:ASnorm} at $j=1$. As the difference
$F(i,j,k)-F(i+k,j,0)$ is independent of $j$, we obtain
\[
\begin{aligned}
 F(i,j,k)&=F(i+k,j,0)+F(i,1,k)-F(i+k,1,0)\\
         &=U_{i+k,j}+V_{i,k}-U_{i+k,1}.
\end{aligned}
\]
The last formula in the theorem follows from
$u^i+u^k-u^{i+k}-1=-(1-u)^2[i]_u[k]_u$ and
$pc=-u(1-t)(1-tu)/(1-u)^2$.
\sq

\smallskip\noindent{\bf Proof of Theorem~\ref{thm:pretzel-lift}.}\
To recover the factors in \eqref{eq:U} and \eqref{eq:V} at
$a=-t^2$, we use \eqref{eq:rank-one-normalization}. For the three
sequences of Theorem~\ref{thm:pretzel-lift}, with $I=i+k$,
the exponents entering this comparison are
\[
 \begin{array}{c|ccc}
 &\deg_X(\pi)&\nu(\pi)&\mu(\pi)\\ \hline
 \pi_0&I+1-j&0&I+1\\
 \pi_1&i&-k&i+k+1\\
 \pi_2&I&0&I+1 .
 \end{array}
\]
Thus at $a=-t^2$ the three terms in \eqref{eq:three-lift}
become $U_{I,j}$, $V_{i,k}$ and $-U_{I,1}$, respectively,
and their sum equals $F(i,j,k)$ by \eqref{eq:all}.

For arbitrary $a$, \eqref{eq:coinvariant-superduality} gives
the factor $(qt)^{\alpha+\beta-\nu(\pi)}$ under superduality
for $q^\alpha t^\beta(-a)^\gamma\widetilde{\mathfrak{H}}_\pi$.
In \eqref{eq:three-lift} these exponents are
\[
 (I+j+1)+(3-j)-0=I+4,\ \
 (I+2)+(2-k)-(-k)=I+4,\ \
 (I+2)+2-0=I+4.
\]
This proves superduality for their sum. If $k=0$, then
$\pi_1=\pi_2$ and the corresponding terms cancel for all $a$.
If $j=1$, the same holds for $\pi_0=\pi_2$.\sq

When $j=0$, the pretzel is the connected sum of two torus knots.
Correspondingly, \eqref{eq:ASnorm} gives
$F(i,0,k)=S_{i+1}S_{k+1}$, where
$S_r=(1-tu-(1-t)u^r)/(1-u)$. Since $F(i,j,k)$ is affine in $u^j$,
its values at $j=0,1$ give the formula used in
Section~\ref{sec:pretzel-skein-correction} for the skein relation,
\begin{equation}\label{eq:prod}
 F(i,j,k)=S_{i+1}S_{k+1}
      +[j]_u\bigl(V_{i,k}-S_{i+1}S_{k+1}\bigr).
\end{equation}

\subsection{The uncolored examples in 
\texorpdfstring{\cite{AS}}{[AS]}}
For the pretzels with positive twist parameters in
\cite[pp.~17--18]{AS}, the table gives the words of
Theorem~\ref{thm:words} and the exponents $\alpha,\beta$ in
$F(i,j,k)=q^\alpha t^\beta\{\tW_\pi[1]\}_{A_1}$.
In the last row, for $10_{61}$, the factors are included
in $U$ and $V$ as in \eqref{eq:U}--\eqref{eq:V}.
\[
\begin{array}{cclcc}
 \toprule
 K & (n_1,n_2,n_3)&\text{word or combination}&\alpha&\beta\\
 \midrule
 4_1 &(1,2,1)&YXY^{-1}X^{-1}&3/2&2\\
 6_1 &(1,4,1)&YXY^{-1}X^{-2}&5/2&5/2\\
 6_2 &(3,2,1)&YX^2Y^{-1}X^{-1}&2&5/2\\
 8_1 &(1,6,1)&YXY^{-1}X^{-3}&7/2&3\\
 8_2 &(5,2,1)&YX^3Y^{-1}X^{-1}&5/2&3\\
 8_4 &(3,4,1)&YX^2Y^{-1}X^{-2}&3&3\\
 8_5 &(3,2,3)&YX^2Y^{-2}X^{-1}&5/2&3\\
 10_1 &(1,8,1)&YXY^{-1}X^{-4}&9/2&7/2\\
 10_2 &(7,2,1)&YX^4Y^{-1}X^{-1}&3&7/2\\
 10_4 &(3,6,1)&YX^2Y^{-1}X^{-3}&4&7/2\\
 10_8 &(5,4,1)&YX^3Y^{-1}X^{-2}&7/2&7/2\\
 10_{46} &(5,2,3)&YX^3Y^{-2}X^{-1}&3&7/2\\
 10_{61} &(3,4,3)&U_{2,2}+V_{1,1}-U_{2,1}
                         &-&-\\
 \bottomrule
\end{array}
\]
Writing $F(K)$ for $F(i,j,k)$ of the indicated pretzel
presentation, the last row gives
$F(10_{61})=F(10_8)+F(8_5)-F(8_2)$. Explicitly, $F(10_{61})$ is
\[
 \begin{aligned}
 &1-t+3tq-4t^2q+3t^2q^2+t^3q-5t^3q^2\\
 &\ \ +2t^3q^3+3t^4q^2-4t^4q^3+t^4q^4
             +2t^5q^3-2t^5q^4+t^6q^4.
 \end{aligned}
\]
We do not know a single word giving $F(10_{61})$.

The torus knots $T(2,3)$, $T(2,5)$, $T(2,7)$, $T(3,4)$, $T(3,5)$
in \cite[p.~19]{AS} have words $YX^2,YX^3,YX^4,YXYX^2,YX^2YX^2$,
respectively, with the choice of mirror of \cite{AS}.
The two remaining examples are the granny and square knots.
Their amplitudes are products of trefoil amplitudes, as we
explain in Section~\ref{sec:pretzel-skein-correction}. For the
granny knot, \cite[Eq.~(59)]{AS} gives the polynomial in their
table upon reversing the signs of the triple printed there.
Theorem~\ref{thm:words} covers both triples.

The two presentations of the figure-eight knot in
\cite[Sec.~5]{AS} already illustrate the dependence of the
refined amplitudes on the choice of presentation. For the
mirror, put $\pi_{\rm mir}=(1,-1,-1,2)$, so that
$\tW_{\pi_{\rm mir}}=YX^{-1}Y^{-1}X^2$. The Pieri formulas of
Section~\ref{sec:rankfree-pieri} and the normalization of
Theorem~\ref{thm:general-duality}(ii) give
\[
 \Hh_{\pi_{\rm mir}}=1+a(q+t^{-1}-1)+qa^2/t.
\]
At $a=-t^2$ this is
$qt^3\Hh_{4_1}(q^{-1},t^{-1},-t^{-2})$. It differs from
\eqref{eq:f8} for generic $q,t$, although $4_1$ is amphicheiral.
We return to both presentations in
Section~\ref{sec:pretzel-homfly-proof}.

\subsection{Pretzel words and braids}
\label{sec:signed-recipe}
What is the relation between the exponents in
\eqref{eq:U}--\eqref{eq:V} and the three twist regions of a
pretzel? We first give the rule suggested by these two words.
For $j=1$ the rule has a direct interpretation in the
three-strand braid group. For $j>1$ the braid formula below
uses $j+2$ strands. The distinction matters already for
$10_{61}$, where the proposed word fails even at the Jones
specialization.

\smallskip\noindent{\bf Signed words.}\
Starting with the figure-eight $P(1,2,1)$ and its word
$C=YXY^{-1}X^{-1}$, consider the substitutions
\[
\begin{array}{cc}
\toprule
\text{number of half twists}&\text{modification of the word}\\
\midrule
2i+1& X\mapsto X^{i+1}\\
2j& X^{-1}\mapsto X^{-j}\\
2k+1& Y^{-1}\mapsto Y^{-(k+1)}\\
\bottomrule
\end{array}
\]
For integers $i,j,k$ this gives $\pi(i,j,k)=(1,i+1,-k-1,-j)$
and
\begin{equation}\label{eq:signed-recipe}
 \tW_{\pi(i,j,k)}=YX^{i+1}Y^{-(k+1)}X^{-j}.
\end{equation}
In calculating coinvariants we omit factors with exponent zero
and combine adjacent powers of the same generator.
For $i,k\ge0$, $j\ge1$, both the $X$- and the $Y$-exponents
have mixed signs. Thus Theorems~\ref{thm:jm-homfly}
and~\ref{thm:one-sign} on signed Coxeter knots do not apply
to these sequences. Theorem~\ref{thm:words} gives
\[\begin{aligned}
 q^{(i+k+3)/2}t^{(i+k+4)/2}\coin{\tW_{\pi(i,1,k)}[1]}&=F(i,1,k),\\
 q^{(i+2j+1)/2}t^{(i+j+3)/2}\coin{\tW_{\pi(i,j,0)}[1]}&=F(i,j,0).
\end{aligned}\]
For $i=0$ one can exchange the odd bands and use the second
identity for $F(k,j,0)=F(0,j,k)$. The formula valid for
arbitrary $i,j,k$ is \eqref{eq:all}.

\smallskip\noindent{\bf Relation to Conjecture 3.9 from \cite{Ch}.}\
To compare the figure-eight word with the example following
Conjecture~3.9 of \cite{Ch}, let $G=Y^{-1}X^{-1}YX$ be the
loop around the puncture there. For $h,j\in\mathbb Z$ put
\[
 G_{h,j}=Y^{-h}X^{-j}Y^hX^j,\ \ G_{1,1}=G.
\]
As for $\tW_\pi[m]$, write $G_{h,j}[m]=G_{h,j}(X_m,Y_m)$
and similarly for $C[m]$. In type $gl_N$ for $1\le m\le N$
and $d\in\mathbb Z$, we have
\begin{equation}\label{eq:rect-loop}
 \coin{Y_mX_m^dG_{h,j}[m]X_m^{-j}}
    =t^{h(\rho,\omega_m)}\coin{Y_mX_m^dY_m^{-h}X_m^{-j}}.
\end{equation}
Indeed, the word on the left reduces to $YX^dY^{-h}X^{-j}Y^h$
and $Y_m^h(1)=t^{h(\rho,\omega_m)}$. Taking $d=i+1,h=k+1$
gives the word \eqref{eq:signed-recipe} on the right.
In particular, for $d=h=j=1$,
\[
 \coin{Y_mX_mG[m]X_m^{-1}}=t^{(\rho,\omega_m)}\coin{C[m]}.
\]
Although $C=(YX)G(YX)^{-1}$, conjugacy alone would not give
this equality, since the coinvariant is not a trace.
The polynomial for the one-box Young diagram in
\cite[example (1) following Conjecture~3.9]{Ch}, at $a=-t^2$,
comes from $YXGX$ with the final $X$ of that convention.
The factor on the right of $G$ for the figure-eight here is $X^{-1}$.

For $h,j>0$ the commutator $G_{h,j}$ is a product of $hj$
conjugates of $G$, ordered by decreasing $r$ and, for each
$r$, increasing $s$,
\[
 G_{h,j}=\prod_{r=h-1}^{0}\prod_{s=0}^{j-1}
       Y^{-r}X^{-s}G X^s Y^r .
\]
Expanding the commutators proves this identity in the free
group. Similarly, we can display the three changes to $C$
separately,
\begin{equation}\label{eq:insertions}
 \tW_{\pi(i,j,k)}=(YX^iY^{-1})
 \bigl((YX)Y^{-k}(YX)^{-1}\bigr) C X^{-(j-1)}.
\end{equation}
The first two factors are conjugates of $X^i$ and $Y^{-k}$.
These identities explain the powers in the DAHA word.
To identify the pretzel knot we need a braid calculation.

\smallskip\noindent{\bf Pretzel braids.}\
We now express the pretzel braid in terms of twists of
its strands and compare it with \eqref{eq:signed-recipe}.
For $i,k\ge0$, $j\ge1$, use the braid group on $j+2$ strands
with Artin generators $\sigma_1,\ldots,\sigma_{j+1}$.
For a braid $\beta$, denote by $\beta^\dag$ the braid obtained
by reflecting its diagram, that is, replacing each $\sigma_r$
by $\sigma_r^{-1}$ without reversing the order of the factors.
The closure of $\beta^\dag$ is the mirror of the closure of
$\beta$. In general $\beta^\dag\ne\beta^{-1}$.
We first work with the mirror of the knot used for the
HOMFLY-PT comparisons in
Section~\ref{sec:pretzel-skein-correction}. Its braid is
\[
 \beta_{i,j,k}=\sigma_1^{2i+1}\sigma_2^{-1}\sigma_1^{2k+1}R_j,
\]
where $R_j=\mathcal U_j\sigma_2^{-1}M_j^{-1}$,
$\mathcal U_1=M_1=1$ and, for $j\geq2$,
\[
 \mathcal U_j=\sigma_{j+1}\cdots\sigma_3,\ \
 M_j=\sigma_3\cdots\sigma_j\sigma_{j+1}^2\sigma_j\cdots\sigma_3 .
\]
This is the formula of \cite[Eq.~(4.5), p.~669]{Suf}.
For example, $R_2=\sigma_3\sigma_2^{-1}\sigma_3^{-2}$.
Thus the closure of $\beta_{i,j,k}^\dag$ is $P(2i+1,2j,2k+1)$
with our choice of mirror.

Recall the multiplicative {\sf\em Jucys--Murphy (JM) elements}
\[
 L_d=\sigma_d\cdots\sigma_2\sigma_1^2\sigma_2\cdots\sigma_d
 \ \ (d\ge1),\ \ L_0=1
\]
of the Coxeter construction (\cite[Sec.~3.4]{Ch}).
Each $L_d$ is a pure braid. In particular, $L_1=\sigma_1^2$.
The last twist in the braid will involve
$\Lambda_j=\sigma_2 M_j\sigma_2$, obtained from $L_j$ by
replacing $\sigma_d$ with $\sigma_{j+2-d}$ for $1\le d\le j$.
To separate it from the factor closing the braid, put
\[
 P_j=\sigma_2^{-1}\sigma_1^{-1}\sigma_2^{-1}\mathcal U_j,\ \
 \mathcal L_j^-=P_j\Lambda_j^{-1}P_j^{-1},\ \
 \kappa_j=P_j\sigma_2^3 .
\]

\begin{theorem}\label{thm:braid-recipe}
For $i,k\ge0$, $j\ge1$, the braid $\beta_{i,j,k}$ is conjugate
to
\begin{equation}\label{eq:braid-recipe}
 \sigma_2^{-2}(\sigma_1^2)^{i+1}(\sigma_2^{-2})^{-(k+1)}
      \mathcal L_j^-\kappa_j .
\end{equation}
The closing factor $\kappa_j$ is conjugate to
$\sigma_2^{-1}\sigma_1\mathcal U_j$, a product of the $j+1$
generators each occurring once, with exponent $-1$ for
$\sigma_2$ and $1$ for the others. For $j=1$, $\mathcal L_1^-=\sigma_1^{-2}$.
\end{theorem}
\proof
The braid relation gives
$\sigma_2^{-1}\sigma_1^n\sigma_2
=\sigma_1\sigma_2^n\sigma_1^{-1}$, so
\[
 \beta_{i,j,k}=\sigma_1^{2i+2}\sigma_2^{2k+1}
                     \sigma_1^{-1}\sigma_2^{-1}R_j .
\]
Conjugating by $\sigma_2^{-2}$ gives
\[
 \sigma_2^{-2}\beta_{i,j,k}\sigma_2^2
 =\sigma_2^{-2}\sigma_1^{2i+2}\sigma_2^{2k+2}
    (\sigma_2^{-1}\sigma_1^{-1}\sigma_2^{-1}R_j\sigma_2^2).
\]
The parenthesized factor is $P_j\Lambda_j^{-1}\sigma_2^3$.
This proves \eqref{eq:braid-recipe}. Also, using the
braid relation and commutation of $\sigma_1$ with
$\mathcal U_j$,
\[
 (\sigma_1\sigma_2^3)\kappa_j(\sigma_1\sigma_2^3)^{-1}
 =\sigma_1\sigma_2^2\sigma_1^{-1}\sigma_2^{-1}
        \mathcal U_j\sigma_1^{-1}
 =\sigma_2^{-1}\sigma_1\mathcal U_j .
\]
For $j=1$, $P_1=(\sigma_2\sigma_1\sigma_2)^{-1}$
conjugates $\sigma_2$ to $\sigma_1$ and
$\Lambda_1=\sigma_2^2$.
\sq

For $j=1$, substituting $X=\sigma_1^2$, $Y=\sigma_2^{-2}$ in
\eqref{eq:signed-recipe} and appending $\kappa_1$ gives
\eqref{eq:braid-recipe}. For $j>1$ the last pure braid is
$P_j\Lambda_j^{-1}P_j^{-1}$ in the braid group on $j+2$ strands.
In particular, substituting $\sigma_1^2$ for $X$ in $X^{-j}$
would give a different braid. The substitution at $j=1$
is made in the word in the free group. Theorem~\ref{thm:braid-recipe}
does not identify the closure with the knot obtained from the
elliptic path in Section~\ref{sec:path-to-knot}.

\smallskip\noindent{\bf Crossing for two-row Young diagrams.}\
For $j=1$ there is a direct way to obtain the pretzel braid
by changing crossings in a positive Coxeter braid. We give
the construction first for $k=0$ to see which crossings
must change inside a JM element.

For the Young diagram $(r,2)$, $r\ge3$, use
$\pi=(1,r-2,1,3)$ and $\tW_\pi=YX^{r-2}YX^3$.
The transposed diagram $(2,2,1^{r-2})$ has the three-strand
Coxeter braid $\sigma_1^{2(r-2)}L_2^2\sigma_1\sigma_2$,
where $L_2=\sigma_2\sigma_1^2\sigma_2$
(\cite[Sec.~3.4]{Ch}). Make the crossing changes
\[
 L_2^2\sigma_1\sigma_2\longmapsto
 L_2^{-1}(\sigma_2\sigma_1^2\sigma_2^{-1})
       \sigma_1^{-1}\sigma_2 .
\]
The new factor simplifies to
\[
 \sigma_2^{-2}\sigma_1^{-1}\sigma_2
   =\sigma_2^{-1}\sigma_1\sigma_2^{-1}\sigma_1^{-1}.
\]
Moving the last factor $\sigma_1^{-1}$ to the front gives
$\sigma_1^{2r-5}\sigma_2^{-1}\sigma_1\sigma_2^{-1}$
without changing the isotopy class of the closure. This is
$\beta_{r-3,1,0}$ for $P(2r-5,2,1)$ before mirroring.
In \eqref{eq:U}, this amounts to replacing $YX^3$ by
$Y^{-1}X^{-1}$ in the positive word. For instance,
\[
 \begin{array}{c|c|c|c}
 \text{Young diagram}&\text{positive word}&\text{signed word}&
    \text{pretzel knot}\\ \hline
 (3,2)&YXYX^3&YXY^{-1}X^{-1}&4_1\\
 (6,2)&YX^4YX^3&YX^4Y^{-1}X^{-1}&10_2
 \end{array}
\]
For $r=3$ we obtain the figure-eight braid
$\sigma_1\sigma_2^{-1}\sigma_1\sigma_2^{-1}$.
The replacement of the second $L_2$ by
$M=\sigma_2\sigma_1^2\sigma_2^{-1}$ changes only its last
crossing, so this operation goes beyond changing the signs
of the powers of JM elements. For arbitrary $i,k\ge0$ the braids
\[
 \sigma_1^{2i+2}L_2^{-1}M^{k+1}\sigma_1^{-1}\sigma_2,\ \
 \sigma_1^{2i+1}\sigma_2^{-1}\sigma_1^{2k+1}\sigma_2^{-1}
\]
have isotopic closures. Indeed, in the first braid the factor
following $\sigma_1^{2i+2}$ simplifies to
$\sigma_2^{-1}\sigma_1^{2k+1}\sigma_2^{-1}\sigma_1^{-1}$.
A cyclic permutation then gives the second braid.

\smallskip\noindent{\bf Tunnel number.}\
For the alternating pretzels $P(2i+1,2j,2k+1)$ with
$i,k\ge0$, $j\ge1$, the two subfamilies in
Theorem~\ref{thm:words} have a common topological
characterization. Allowing interchange of the odd bands,
they consist precisely of the knots of tunnel number one.
Recall that the {\sf\em tunnel number} is the least number
of mutually disjoint arcs with endpoints on the knot and
interiors disjoint from it which, together with the knot,
form a graph with handlebody exterior.

Indeed, by \cite[Theorem~1]{Lac}, an alternating knot has
tunnel number one precisely when it is two-bridge or is a
Montesinos knot of length three with one denominator $2$
and both other denominators odd. A unit odd band gives the
two-bridge case, and $j=1$ gives the denominator $2$.

If $i,k\ge1$, $j\ge2$, the double cover of $S^3$ branched
over the pretzel has a Seifert fibration with exceptional
fibers of orders $2i+1,2j,2k+1$. Their reciprocals sum to
at most $1/3+1/4+1/3<1$. The fundamental group modulo its
center is therefore a hyperbolic triangle group. Its maximal
finite subgroups, up to conjugacy, are the stabilizers of
the three vertices and recover the three orders. Thus the
cover is neither a lens space nor a Seifert space with
orders $2$ and two odd integers. The tunnel number is two,
since the pretzel presentation gives bridge number at most
three.

Tunnel number one means that the knot exterior has Heegaard
genus two. In \cite{AS} the genus is that of a Heegaard
surface of $S^3$. Their construction also applies to the
pretzels of tunnel number two above.

\smallskip\noindent{\bf Why the single word fails for
\mathversion{bold}{$10_{61}$}.}\
For $10_{61}=P(3,4,3)$, a pretzel of tunnel number two,
\eqref{eq:signed-recipe} gives $YX^2Y^{-2}X^{-2}$. We compare
the absolute value of its $A_1$ coinvariant at $q=t=-1$ with
the determinant of the knot.
At $q=t=-1$ take $q^{1/2}=v=\imath$, where $\imath^2=-1$.
Formula \eqref{eq:rank1} gives
\[
 Y_1^{-2}(X_1^{-2})=4-X_1^{-2},\ \
 Y_1(4X_1^2-1)=4\imath X_1^2-9\imath .
\]
Evaluation at $X_1=-\imath$ gives $-13\imath$. Multiplication
by any $\pm q^\alpha t^\beta$, $\alpha,\beta\in\tfrac12\mathbb Z$,
leaves the absolute value $13$ unchanged. In contrast,
$F(1,2,1)|_{q=t=-1}=33$ by the table above, in agreement with
the pretzel determinant $|3\cdot4+4\cdot3+3\cdot3|=33$.
This rules out \eqref{eq:signed-recipe} for $10_{61}$.

The single word that we actually use for the first term of
\eqref{eq:all} gives $U_{i+k,j}=F(i+k,j,0)$. By
Theorem~\ref{thm:words} the required correction is
\begin{equation}\label{eq:rectangle-correction}
 F(i,j,k)=U_{i+k,j}+u(1-t)(1-tu)[i]_u[k]_u.
\end{equation}
For $i,k\ge0$ the difference is the sum of
$(1-t)(1-tu)u^{r+s+1}$ over $0\le r<i$, $0\le s<k$,
independently of $j$. For $10_{61}$ this gives
$F(1,2,1)-F(2,2,0)=qt(1-t)(1-qt^2)$, where
$P(5,4,1)=10_8$. Thus the word giving $U_{2,2}$ is
$YX^3Y^{-1}X^{-2}$.

In the next section we associate knots to signed words via
their elliptic paths.

\section{From elliptic paths to knots}
\label{sec:general-signed-braid}
Given a signed word $\tW_\pi$, we seek a knot in $S^3$ whose
reduced HOMFLY-PT polynomial is the specialization
\eqref{eq:general-signed-HOMFLY}. We give two constructions.

For arbitrary signs of $b_r,c_r$, we construct a planar knot
diagram from the elliptic path associated with $\pi$.
Theorem~\ref{thm:homfly} gives the required equality. 
Its proof in Appendix~\ref{sec:homfly-proof} uses the relative
skein of the annulus.

If all $c_r>0$, we can also take the closure of a product of
powers of Jucys--Murphy elements followed by the Coxeter braid,
with the reflection in \eqref{eq:general-signed-JM}. We prove
the same equality for this signed Coxeter knot by comparing
the Pieri formulas with the Markov trace
(Theorem~\ref{thm:jm-homfly}). Using $\vph$ and $\eta$, we
obtain a signed Coxeter knot or its mirror whenever all $b_r$
or all $c_r$ have the same sign (Theorem~\ref{thm:one-sign}).
In these cases the two constructions give the same reduced
HOMFLY-PT polynomial. Whether the knots are isotopic remains
open in general.

\subsection{Path-to-knot construction}
\label{sec:path-to-knot}
Recall that
\[
 \tW_\pi=Y^{b_1}X^{c_1}\cdots Y^{b_s}X^{c_s},
 \ \ \pi=(b_1,c_1,\ldots,b_s,c_s),\ \ s\ge1 .
\]
On the torus $\mathbb R^2/\mathbb Z^2$, $X$ and $Y$
correspond to the steps $(1,0)$ and $(0,1)$ in the covering
plane. Their inverses give the opposite steps. In the
convention for Young diagrams these directions are rotated
so that $X$ points down and $Y$ to the right.

For the closure in the annular skein of
Appendix~\ref{sec:homfly-proof}, we need the last horizontal
step to be positive, followed by one positive vertical step.
Thus we write $X^{c_s}=X^{c_s-1}X$ and append $Y$. We read
\[
 Y^{b_1}X^{c_1}\cdots Y^{b_s}X^{c_s-1}XY
\]
{\sf\em from left to right}, expanding each power into unit
steps. Zero powers are omitted. If $c_s<0$, this convention
adds two steps $X^{-1}X$ to the elliptic path. They cancel
in the DAHA word, but we keep both steps when drawing the
path. In the tables below we give the word before appending $Y$
and indicate any departure from this convention.

\smallskip\noindent{\bf Construction of \mathversion{bold}{$K(\pi)$}.}\
For monotone elliptic paths, see the construction of
Coxeter links in \cite[Prop.~7.5]{GL} and \cite[Sec.~3.4]{Ch}.
Here the steps along each axis may have either direction.
Let $p_0=(0,0),p_1,\ldots,p_L$ be the successive lattice
points of the path, including the last step $Y$. Keep $p_0,p_L$
fixed and replace the intermediate vertices by
\[
 \widetilde{p}_r=p_r+(\alpha_r,\beta_r)\ (1\le r<L-1),
 \ \
 \widetilde{p}_{L-1}=p_{L-1}+(-\alpha_{L-1},\beta_{L-1}),
\]
where $0<\alpha_1<\cdots<\alpha_{L-1}$ and
$0<\beta_1<\cdots<\beta_{L-1}$ are generic rational numbers.
Any sufficiently small upper bound for the offsets will do.
We use $1/20$ in the examples. Join consecutive vertices by
straight segments and project to the torus. The two endpoints
project to the same point. At a crossing the later arc of the
elliptic path passes over the earlier one.

Cut the torus along one horizontal and one vertical circle.
Take both circles transverse to the path, avoiding its vertices
and double points, and their common point off the path.
For example, translate the path by $(13/41,17/47)$ and cut
along the integer grid. In Appendix~\ref{sec:homfly-proof}
we take the horizontal cut away from all nearly horizontal
segments and the vertical cut away from all nearly vertical
segments.

In the resulting square, each intersection with a cut gives
two points on opposite sides. Join them by a straight segment
oriented so as to continue the path. The horizontal joining
segments pass {\sf\em under} all the fragments of the path
and the vertical joining segments. The vertical joining
segments pass {\sf\em over} all the fragments. Take the
perturbation and cuts so that all crossings in the plane are
transverse double points in the interiors of the arcs.

We call such a perturbation and pair of cuts {\sf\em admissible}.
Rejoining the two copies of each point restores the order of
traversal of a single closed curve. We have thus obtained a
planar diagram of an oriented knot $K(\pi)$ in $S^3$.

A crossing is positive if the determinant of the oriented
tangents of the lower and upper arcs, in that order, is positive
(horizontal axis to the right, vertical axis upwards).
For instance, $YX^2$ gives the closure of $\sigma_1^{-3}$,
in agreement with \eqref{eq:general-signed-JM}. We calculate
the reduced HOMFLY-PT polynomial from the planar diagram by
the skein relation
$\mathbbm{a}P_+-\mathbbm{a}^{-1}P_-=\mathbbm{z}P_0$ of
Section~\ref{sec:homfly-conjecture}, or from a braid for the
knot by the Markov trace.

\smallskip\noindent{\bf Effect of appending \mathversion{bold}{$Y$}.}\
Why does \eqref{eq:general-signed-HOMFLY} use $\tW_\pi$
although the elliptic path ends in an additional $Y$?
For any column $(1^m)$, the last factor acts first on $1$.
By \eqref{eq:tilde-XY} and \eqref{eq:gl-Y},
\[
 \widetilde{Y}_m(1)=t^{m(N-m)}=(-a)^mt^{-m^2}
 \ \ \text{at }a=-t^N .
\]
Thus appending $Y$ multiplies the polynomial in the Pieri
normalization of Theorem~\ref{thm:general-duality}(i)
by $(-a)^mt^{-m^2}$. It leaves the normalization in (ii)
unchanged.

For $m=1$ this multiplier is $-a/t$. Recall that $\nu(\pi)$
is the signed $Y$-degree and that each $Y$ contributes to
$\mu(\pi)$ the signed $X$-degree to its right. Appending $Y$
increases $\nu$ by one and leaves $\mu$ unchanged. Thus the
factor $q^{\nu(\pi)}(-a)^{\mu(\pi)-\nu(\pi)}$ in
\eqref{eq:general-signed-HOMFLY} acquires the multiplier
$q(-a)^{-1}$. At $q=t=Q^2$ the two multipliers cancel.
The same argument applies to any terminal power of $Y$.

\smallskip\noindent\phantomsection\label{sec:path-examples}%
{\bf Examples.}\
To identify the knots obtained from particular elliptic paths,
we give reductions of their planar diagrams. Equality of
HOMFLY-PT polynomials alone would not suffice.

\smallskip\noindent{\bf The figure-eight.}\
For $\pi_{4_1}=(1,1,-1,-1)$ both $(b_1,b_2)$ and $(c_1,c_2)$
equal $(1,-1)$, so Theorem~\ref{thm:one-sign} does not apply.
Section~\ref{sec:signed-recipe} obtains $4_1$ by changing
crossing signs in a Coxeter braid and taking the mirror.
We give the direct construction from the elliptic path.

\begin{figure}[ht]
\centering
\begin{tikzpicture}[x=7.5cm,y=7.5cm,line cap=round,line join=round,
 baseline=3.4cm]
\draw[black!40,thin] (0,0) rectangle (1,1);
\draw[line width=.46pt] (0.51935,0.19260)--(0.51972,0.28893);
\draw[line width=.46pt] (0.51975,0.29853)--(0.52024,0.42445);
\draw[line width=.46pt] (0.52027,0.43405)--(0.52178,0.82870);
\draw[line width=.46pt]
 (0.52182,0.83830)--(0.52213,0.92000)--(0.56032,1.00000);
\draw[line width=.46pt]
 (0.56032,1.00000)--(0.56032,0.92000)--(0.56032,0.08000)--(0.56032,0.00000);
\draw[line width=.46pt]
 (0.56032,0.00000)--(0.58311,0.08000)--(0.58375,0.24804);
\draw[line width=.46pt] (0.58375,0.24804)--(0.78739,0.24904);
\draw[line width=.46pt] (0.79699,0.24909)--(0.82822,0.24924);
\draw[line width=.46pt]
 (0.83782,0.24929)--(0.92000,0.24969)--(1.00000,0.27914);
\draw[line width=.46pt]
 (1.00000,0.27914)--(0.92000,0.27914)--(0.83782,0.27914);
\draw[line width=.46pt] (0.82822,0.27914)--(0.79679,0.27914);
\draw[line width=.46pt] (0.78719,0.27914)--(0.56512,0.27914);
\draw[line width=.46pt] (0.55552,0.27914)--(0.52448,0.27914);
\draw[line width=.46pt] (0.51488,0.27914)--(0.37166,0.27914);
\draw[line width=.46pt]
 (0.36206,0.27914)--(0.08000,0.27914)--(0.00000,0.27914);
\draw[line width=.46pt]
 (0.00000,0.27914)--(0.08000,0.29157)--(0.36206,0.29296);
\draw[line width=.46pt] (0.37166,0.29300)--(0.55552,0.29391);
\draw[line width=.46pt] (0.56512,0.29396)--(0.79188,0.29508);
\draw[line width=.46pt]
 (0.79188,0.29508)--(0.79331,0.08000)--(0.83302,0.00000);
\draw[line width=.46pt]
 (0.83302,0.00000)--(0.83302,0.08000)--(0.83302,0.92000)--(0.83302,1.00000);
\draw[line width=.46pt]
 (0.83302,1.00000)--(0.89957,0.92000)--(0.90023,0.82191);
\draw[line width=.46pt] (0.90029,0.81231)--(0.90295,0.41268);
\draw[line width=.46pt] (0.90295,0.41268)--(0.83782,0.41550);
\draw[line width=.46pt] (0.82823,0.41591)--(0.56512,0.42731);
\draw[line width=.46pt] (0.55553,0.42773)--(0.37165,0.43569);
\draw[line width=.46pt]
 (0.36206,0.43611)--(0.08000,0.44833)--(0.00000,0.55749);
\draw[line width=.46pt]
 (0.00000,0.55749)--(0.08000,0.55749)--(0.36206,0.55749);
\draw[line width=.46pt] (0.37166,0.55749)--(0.51594,0.55749);
\draw[line width=.46pt] (0.52554,0.55749)--(0.55552,0.55749);
\draw[line width=.46pt] (0.56512,0.55749)--(0.82822,0.55749);
\draw[line width=.46pt] (0.83782,0.55749)--(0.89719,0.55749);
\draw[line width=.46pt]
 (0.90679,0.55749)--(0.92000,0.55749)--(1.00000,0.55749);
\draw[line width=.46pt]
 (1.00000,0.55749)--(0.92000,0.81625)--(0.83782,0.81981);
\draw[line width=.46pt] (0.82823,0.82023)--(0.56512,0.83163);
\draw[line width=.46pt] (0.55553,0.83204)--(0.37165,0.84001);
\draw[line width=.46pt] (0.36206,0.84042)--(0.11428,0.85116);
\draw[line width=.46pt]
 (0.11428,0.85116)--(0.11601,0.92000)--(0.36686,1.00000);
\draw[line width=.46pt]
 (0.36686,1.00000)--(0.36686,0.92000)--(0.36686,0.08000)--(0.36686,0.00000);
\draw[line width=.46pt]
 (0.36686,0.00000)--(0.51652,0.08000)--(0.51935,0.19260);
\fill (0.51935,0.19260) circle[radius=.55pt];
\node[below=3pt] at (.5,0) {Diagram in the square};
\end{tikzpicture}
\hspace{.35cm}
\begin{tikzpicture}[baseline=0pt]
\node at (0,0) {$\longrightarrow$};
\end{tikzpicture}
\hspace{.35cm}
\begin{tikzpicture}[x=.64cm,y=1.2cm,line cap=round,baseline=2.5cm]
\draw[line width=.55pt] (0,4)--(.43,3.57) ( .57,3.43)--(1,3);
\draw[line width=.55pt] (1,4)--(0,3) (2,4)--(2,3);
\draw[line width=.55pt] (2,3)--(1.57,2.57) (1.43,2.43)--(1,2);
\draw[line width=.55pt] (1,3)--(2,2) (0,3)--(0,2);
\draw[line width=.55pt] (0,2)--(.43,1.57) ( .57,1.43)--(1,1);
\draw[line width=.55pt] (1,2)--(0,1) (2,2)--(2,1);
\draw[line width=.55pt] (2,1)--(1.57,.57) (1.43,.43)--(1,0);
\draw[line width=.55pt] (1,1)--(2,0) (0,1)--(0,0);
\foreach \x in {0,1,2}{
 \draw[->,line width=.55pt] (\x,0)--(\x,-.18);
}
\node[right] at (2.25,3.5) {$\sigma_1^{-1}$};
\node[right] at (2.25,2.5) {$\sigma_2$};
\node[right] at (2.25,1.5) {$\sigma_1^{-1}$};
\node[right] at (2.25,.5) {$\sigma_2$};
\node[below=5pt] at (1.5,-.18) {Three-strand braid};
\end{tikzpicture}
\caption{The elliptic path for the figure-eight and a braid
for the same knot. The crossings on the left are enlarged.}
\label{fig:four-one-path}
\end{figure}
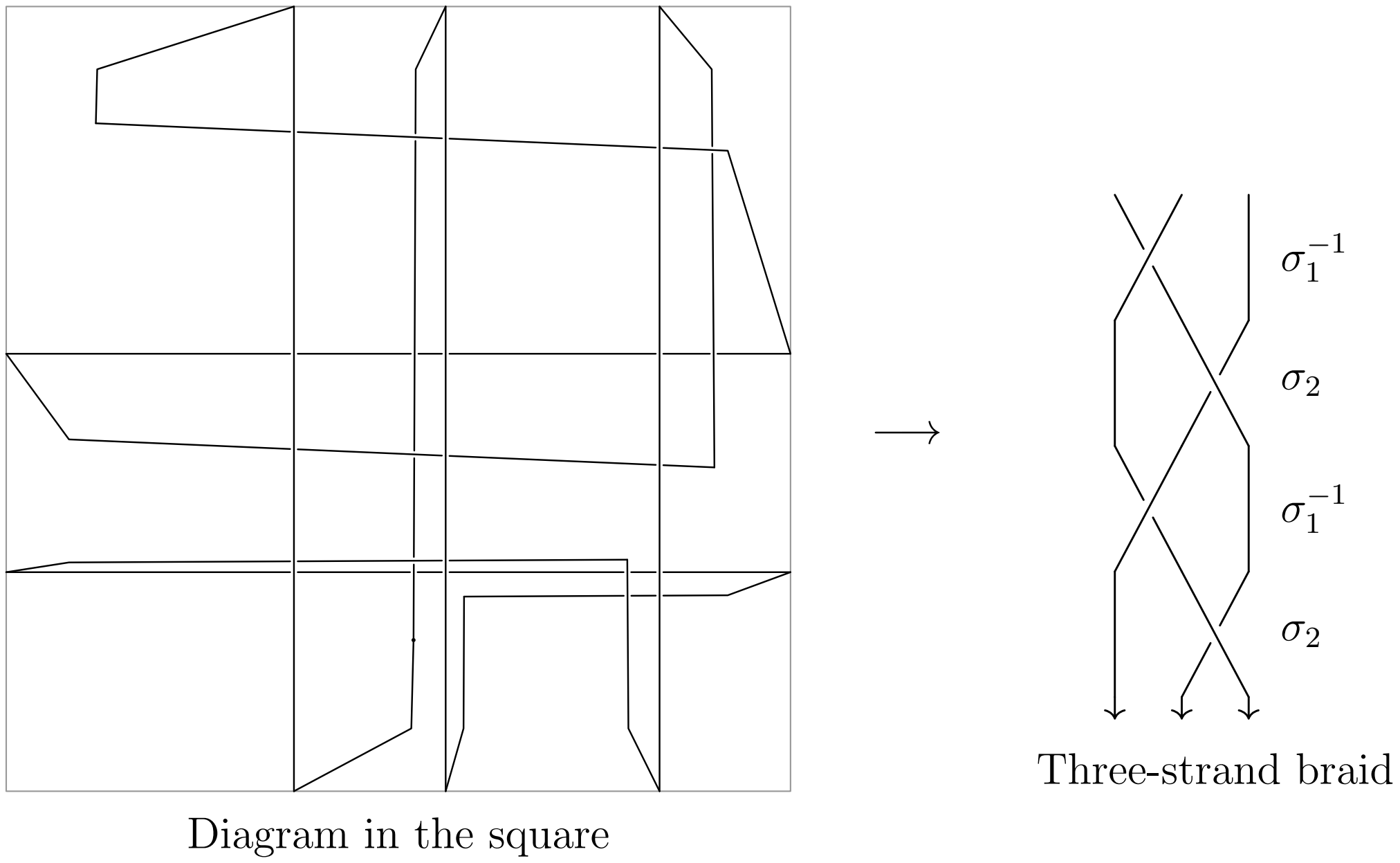

For clarity, we first draw the shorter path
$YXY^{-1}X^{-1}Y$, omitting the extra $X^{-1}X$. Its vertices
before perturbation are
\[
 (0,0),(0,1),(1,1),(1,0),(0,0),(0,1).
\]
Take the offsets $(\alpha_r),(\beta_r)$, respectively, to be
\[
 (69,292,411,434)/10000,\ \ (33,61,131,392)/10000,
\]
and translate by $(13/41,17/47)$. Cutting and joining gives
the planar diagram with 24 crossings on the left in
Figure~\ref{fig:four-one-path}. By 4 Reidemeister moves of
type I, 8 of type II and 5 of type III it reduces to the
closure of $\sigma_1\sigma_2^{-1}\sigma_1\sigma_2^{-1}$.
Conjugating by $\sigma_1\sigma_2\sigma_1$ and cyclically
permuting the factors gives the braid on the right.

The elliptic path used in Theorem~\ref{thm:homfly} is
$YXY^{-1}X^{-2}XY$. Use the same translation and take
\[
 \begin{aligned}
 10000(\alpha_r)_{r=1}^6&=(33,69,292,392,411,434),\\
 10000(\beta_r)_{r=1}^6&=(61,131,231,242,254,390).
 \end{aligned}
\]
The planar diagram has 34 crossings. It reduces to a
four-crossing diagram of $4_1$ by 4 Reidemeister moves of type I, 13 of type II
and 5 of type III. Thus the extra steps $X^{-1}X$ give
the same knot in this example.
\FloatBarrier

The degrees for $\pi_{4_1}$ are $\nu(\pi_{4_1})=0$,
$\mu(\pi_{4_1})=1$, so the polynomial on the right of
\eqref{eq:general-signed-HOMFLY} is
\[
 \begin{aligned}
 \mathbbm{a}^2\widetilde{\mathfrak{H}}_{\pi_{4_1}}
      (q=Q^2,t=Q^2,a=-\mathbbm{a}^2)
 &=\mathbbm{a}^{-2}\Hh_{4_1}(q=Q^2,t=Q^2,a=-\mathbbm{a}^2)\\
 &=\mathbbm{a}^2+\mathbbm{a}^{-2}-1-\mathbbm{z}^2 .
 \end{aligned}
\]
This is also the reduced HOMFLY-PT polynomial of the
braid closure in Figure~\ref{fig:four-one-path}, in agreement with
Theorem~\ref{thm:homfly}.

\smallskip\noindent{\bf Five examples from \cite{Ch}.}\
We now compare the knots obtained from five elliptic paths
with those listed after Conjecture~3.9 in \cite{Ch}.
The five words $\tW_\pi$ are obtained from positive words
for Young diagrams by inserting $G=Y^{-1}X^{-1}YX$
immediately before the last $X$
(Section~\ref{sec:signed-recipe}). All end in $X^2$.
Thus for the elliptic paths we need only append $Y$.

We use the translation $(13/41,17/47)$ and the offsets given
in Section~\ref{sec:all-odd-pretzels} for $d=7,8,8,10,10$,
respectively, where $d$ counts the intermediate vertices.
For each planar diagram the skein calculation agrees with
the specialization \eqref{eq:general-signed-HOMFLY} of the
Pieri formulas in Section~\ref{sec:rankfree-pieri}.

We give the numbers of crossings before and after reducing
the diagrams. In the first three cases Reidemeister moves
identify the unoriented knot with the signed Coxeter knot of
the word in the fourth column
(Section~\ref{sec:signed-JM-construction}). The last column
gives the names used in \cite{Ch}.
\[
\begin{array}{clccl}
\toprule
 &\tW_\pi&\text{crossings}&\text{signed Coxeter}&\text{in \cite{Ch}}\\
\midrule
1&YXY^{-1}X^{-1}YX^2&48\to5&YXY^{-1}X^2&5_2\\
2&Y^2XY^{-1}X^{-1}YX^2&62\to7&YX^2Y^{-1}X^2&7_3\\
3&YX^2Y^{-1}X^{-1}YX^2&62\to7&YXY^{-1}XYX^2&7_5\\
4&YX^2YXY^{-1}X^{-1}YX^2&98\to12&-&12n502\\
5&YXYX^2Y^{-1}X^{-1}YX^2&98\to14&-&14n21024\\
\bottomrule
\end{array}
\]
For the last two elliptic paths the reductions give the
mirrors of the braid closures in \cite{Ch}, up to a possible
reversal of orientation. For the fifth we also use isotopies
of arcs lying above or below the rest of the planar diagram,
with their endpoints fixed.

Already for $5_2$, the two words on the first line give
different DAHA superpolynomials for isotopic knots. We return
to this example in Section~\ref{sec:double-torus}.


\smallskip\noindent{\bf Further examples.}\
Here are braid presentations for several knots obtained
from elliptic paths, together with the $a$-degrees of
$\Hh_\pi$. For this table append $Y$ to each word as it
stands, without separating the final $X$. This changes the
path in the first and last lines from the one used in
Theorem~\ref{thm:homfly}. In the second column $r,-r$ ($r>0$)
stand for $\sigma_r,\sigma_r^{-1}$, respectively.
\begin{equation}\label{eq:path-short-examples}
\begin{array}{clc}
 \toprule
 \tW_\pi&\text{braid}&\deg_a\Hh_\pi\\
 \midrule
 YXY^{-1}X^{-1}&(-1,2,-1,2)&2\\
 YX^{-1}Y^{-1}X^2&(1,-2,1,-2)&2\\
 YXYX&(-1,-1,-1)&1\\
 YXY^{-1}X^{-1}YX^2&(1,-2,-2,3,-2,-1,-2,-3,-2)&2\\
 YXY^{-1}XYX^{-1}&(-1,2,2,-1,2,-1)&2\\
 \bottomrule
\end{array}
\end{equation}
For each of the five braids the Markov trace gives the
reduced HOMFLY-PT polynomial of its closure. Direct comparison
with the Pieri formulas gives \eqref{eq:general-signed-HOMFLY}
in all five cases, including the two shorter elliptic paths.

The fourth word is the first in the preceding table. Our
choice of the mirror for $5_2$ is fixed by its reduced
HOMFLY-PT polynomial
\[
 -\mathbbm{a}^6+\mathbbm{a}^4(\mathbbm{z}^2+1)
       +\mathbbm{a}^2(\mathbbm{z}^2+1).
\]
The fifth braid gives
\[
 \mathbbm{z}^4+3\mathbbm{z}^2+3
 -(\mathbbm{a}^2+\mathbbm{a}^{-2})(\mathbbm{z}^2+1).
\]

\subsection{Signed Coxeter knots}\label{sec:signed-JM-construction}
If all $c_r>0$, their sum gives the number of strands of
a braid. This allows us to use the Coxeter construction of
\cite[Sec.~3.4]{Ch} even when the $b_r$ have mixed signs.
We allow negative powers of the multiplicative JM elements
of Section~\ref{sec:signed-recipe}. For arbitrary nonzero
integers $b_r$ and positive integers $c_r$, put
\[
 n=\sum_{r=1}^s c_r,\ \  d_r=\sum_{j=r}^s c_j-1,\ \
 L_d=\sigma_d\cdots\sigma_2\sigma_1^2
                \sigma_2\cdots\sigma_d\ (1\le d<n),\ \  L_0=1.
\]
Here $0\le d_r\le n-1$. In the braid group on $n$ strands
each $L_d$ is pure, i.e., its permutation is the identity.
For instance, on three strands we have $L_1=\sigma_1^2$,
$L_2=\sigma_2\sigma_1^2\sigma_2$.

We multiply the powers $L_{d_r}^{b_r}$, append the Coxeter
braid $\sigma_1\cdots\sigma_{n-1}$ and reflect the diagram.
This gives
\begin{equation}\label{eq:general-signed-JM}
 \Bigl(L_{d_1}^{b_1}\cdots L_{d_s}^{b_s}\;
                       \sigma_1\cdots\sigma_{n-1}\Bigr)^\dag.
\end{equation}
Recall that $\dag$ replaces every $\sigma_i$ by $\sigma_i^{-1}$
without reversing the order of the factors
(Section~\ref{sec:signed-recipe}).
In particular $L_d^\dag=L_d^{-1}$ since the defining product
for $L_d$ reads the same in the opposite order.
The permutation of the reflected braid is a single cycle,
that of the Coxeter braid. Its closure is therefore a knot,
the {\sf\em signed Coxeter knot} $K_{\rm JM}(\pi)$.
For a Young diagram the number of horizontal steps to the
right of the $r$th $Y$-block is $d_r+1$, and $b_r$ is the
corresponding JM exponent of \cite[Sec.~3.4]{Ch}.
Compare \cite[Prop.~7.5]{GL}.

For example, the word $YXYX$ gives $n=2$, $d_1=1$, $d_2=0$
and the braid $\sigma_1^{-3}$, as in
\eqref{eq:path-short-examples}. 
In general we prove that $K_{\rm JM}(\pi)$ and $K(\pi)$
have the same reduced HOMFLY-PT polynomial.
Whether these two knots are isotopic for all such $\pi$
remains open.

\smallskip\noindent{\bf Torus knots.}\
For the connected sum in Section~\ref{sec:pretzel-skein-correction}
we need the knot for $YX^n$. We have
\begin{equation}\label{eq:jm-torus}
 K_{\rm JM}((1,n))=T(2,1-2n)\ \ (n\ge1),
\end{equation}
where $T(2,d)$ is the closure of $\sigma_1^d$ on two strands.
For $n=1$ this is the unknot. Before reflection, the braid
for $n\ge2$ is $\beta_n=L_{n-1}\sigma_1\cdots\sigma_{n-1}$,
with $\beta_2=\sigma_1^3$. For $n\ge3$ the braid relation gives
\[
 \beta_n=\sigma_{n-1}\beta_{n-1}\sigma_{n-1}\sigma_{n-2}.
\]
Indeed $L_{n-1}=\sigma_{n-1}L_{n-2}\sigma_{n-1}$, and
$\sigma_{n-1}$ commutes with $\sigma_1,\ldots,\sigma_{n-3}$.

For $d\ge0$, move the initial $\sigma_{n-1}$ in
$\beta_n\sigma_{n-1}^d$ to the end and use the braid relation
again. The result is
\[
 \beta_{n-1}\sigma_{n-1}\sigma_{n-2}\sigma_{n-1}^{d+1}
 =\beta_{n-1}\sigma_{n-2}^{d+1}\sigma_{n-1}\sigma_{n-2}.
\]
Moving the last factor to the front, destabilizing and
cyclically permuting gives $\beta_{n-1}\sigma_{n-2}^{d+2}$
with isotopic closure. Starting with $d=0$ and repeating,
we reach $\sigma_1^{3+2(n-2)}$. Reflection gives
\eqref{eq:jm-torus}.

\smallskip\noindent{\bf The figure-eight.}\
Could $4_1$ in Figure~\ref{fig:four-one-path} be obtained
from a different word by \eqref{eq:general-signed-JM}?
We can exclude all such presentations on three strands.
Indeed $L_2L_1=(\sigma_1\sigma_2)^3=\Delta^2$ is central,
where $\Delta=\sigma_1\sigma_2\sigma_1$, so before
mirroring such a braid is
$\Delta^{2k}\sigma_1^{2d+1}\sigma_2$ ($k,d\in\mathbb Z$).
The Morton--Franks--Williams inequalities
\cite{MFW1,MFW2}, applied to the interval $[-2,2]$ of
$\mathbbm{a}$-degrees of $4_1$, force the writhe $w$ of any
three-strand braid for $4_1$ to be zero. Indeed, in our
convention the interval must lie in $[-w-2,-w+2]$, where
$w$ is the exponent sum of the braid.
Hence $6k+2d+2=0$, i.e. $d=-3k-1$. At the parameter $-1$,
the reduced Burau representation sends
\[
 \sigma_1\mapsto\begin{pmatrix}1&1\\0&1\end{pmatrix},\ \
 \sigma_2\mapsto\begin{pmatrix}1&0\\-1&1\end{pmatrix}.
\]
The knot determinant (the absolute value of the Alexander
polynomial at $-1$) is the absolute value of two minus the
trace of the braid matrix \cite[Sec.~1]{MortonA}. Since
$\Delta^2$ acts by minus the identity, the trace is
$(-1)^k(1-2d)=(-1)^k(6k+3)$.
It cannot equal $7$ since it is divisible by $3$,
nor $-3$, since $|6k+3|=3$ gives $k=0,-1$, both with
trace $3$. Thus the determinant cannot be $5$, the
determinant of $4_1$. This argument leaves open the case
of more than three strands.

\subsection{HOMFLY-PT for signed Coxeter knots}
\label{sec:jm-homfly}
For $c_r>0$, each multiplication by $\widetilde{X}_1$ adds
one box to a Young diagram in the Pieri calculation of
Section~\ref{sec:rankfree-pieri}. At $q=t$ we will see that
the corresponding coefficient is a ratio of quantum dimensions
times a factor determined by the contents of two boxes.
The same factors occur in the trace of the braid
\eqref{eq:general-signed-JM} in the Hecke algebra. Equating the
two sums over standard Young tableaux gives the following
theorem, without using the general path-to-knot construction.

\begin{theorem}\label{thm:jm-homfly}
Let $\pi=(b_1,c_1,\ldots,b_s,c_s)$ ($s\ge1$) with all $c_r>0$
and arbitrary nonzero integers $b_r$. In the uncolored case
($m=1$), the reduced HOMFLY-PT polynomial of the signed Coxeter knot
$K_{\rm JM}(\pi)$ of \eqref{eq:general-signed-JM} is
\begin{equation}\label{eq:jm-homfly}
 P_{K_{\rm JM}(\pi)}(\mathbbm{a},Q-Q^{-1})=
 Q^{2\nu(\pi)}\mathbbm{a}^{2(\mu(\pi)-\nu(\pi))}
 \widetilde{\mathfrak{H}}_\pi(q=Q^2,t=Q^2,a=-\mathbbm{a}^2).
\end{equation}
The degrees $\nu(\pi),\mu(\pi)$ are as in
Section~\ref{sec:signed-stabilization}.
We use the Pieri normalization
\eqref{eq:all-rank-stabilization} of
$\widetilde{\mathfrak{H}}_\pi$.
We use the skein convention
 $\mathbbm{a}P_+-\mathbbm{a}^{-1}P_-=\mathbbm{z}P_0$,
$\mathbbm{z}=Q-Q^{-1}$, $P_{\bigcirc}=1$, of
Section~\ref{sec:homfly-conjecture}.
\end{theorem}

\proof
We index both the Pieri steps and the strands of the braid
by $1,\ldots,n$, where $n=\sum_r c_r$.
Number the unit $X$-steps from the right, in the order in
which they act on $1$ in
$\tW_\pi(\widetilde{X}_1,\widetilde{Y}_1)(1)$. Thus
\begin{equation}\label{eq:jm-homfly-unit-word}
 \tW_\pi=Y^{\ell_n}X\cdots Y^{\ell_2}XY^{\ell_1}X,
 \ \
 \ell_j=\sum_{r:\,c_r+\cdots+c_s=j}b_r
 \ \ (1\le j\le n).
\end{equation}
Here $\ell_j=0$ if there is no $Y$-block just before the
$j$th step. Thus $\nu(\pi)=\sum_j\ell_j$ and
$\mu(\pi)=\sum_j j\ell_j$. Since $d_r=c_r+\cdots+c_s-1$,
the braid \eqref{eq:general-signed-JM} becomes
\begin{equation}\label{eq:jm-homfly-unit-braid}
 \Bigl(L_{n-1}^{\ell_n}\cdots L_1^{\ell_2}L_0^{\ell_1}
                 \sigma_1\cdots\sigma_{n-1}\Bigr)^\dag .
\end{equation}
For this calculation we take $N>n$ so that all partitions
of size at most $n$ have a zero part when completed to length
$N$. Put $\mathbbm{a}=Q^N$ and $q=t=Q^2$. It suffices to
prove \eqref{eq:jm-homfly} for all such $N$, since a nonzero
Laurent polynomial in $\mathbbm{a},Q$ cannot vanish at
$\mathbbm{a}=Q^N$ for infinitely many $N$.

\smallskip\noindent{\bf Pieri coefficients at \mathversion{bold}{$q=t$}.}\
By \eqref{eq:pieri-affine} and \eqref{eq:pieri-coefficients},
after $j$ multiplications by $\widetilde{X}_1$ the entries of the
labels of the $\e_b$ in the Pieri formula are nonnegative and
sum to $j$. In the quotient by permutations of the last
$N-1$ entries described in Section~\ref{sec:rankfree-pieri},
a label can be specified by its decreasing rearrangement
$\lambda$, a partition of $j$ completed by zeros to length
$N$, and its first entry $h$. The first multiplication
gives $\widetilde{X}_1(1)=\e_{\omega_1}$, i.e. $\lambda=(1)$
and $h=1$ with coefficient one. At every later step the first
entry is positive by the affine interchange
\eqref{eq:pieri-affine}.

To calculate the coefficient of adding one box to $\lambda$,
we need to know the position of the removable box indicating
the first entry $h$. For each distinct row length
$d$ of $\lambda$ (including zero), set
\begin{equation}\label{eq:jm-homfly-contents}
 M_d=\#\{k:\lambda_k=d\},\ \
 \kappa_d^-=d+\#\{k:\lambda_k<d\}-N,\ \
 \kappa_d^+=\kappa_d^-+M_d .
\end{equation}
The {\sf\em content} of a box is its column number minus its
row number. Thus $\kappa_d^+$ is the content of the box that
can be added to the first row of length $d$. For $d>0$,
$\kappa_d^-$ is the content of the box that can be removed
from the last row of length $d$. Also $\kappa_0^-=-N$.
Put $c=\kappa_h^-$. This is the content of the last box
added in the Pieri calculation.

Use \eqref{eq:pieri-forward-compressed} with $t=q$,
taking the last $N-1$ entries in increasing order.
The block of entries of value $d$ has
$K=M_d-\delta_{d,h}$ entries, where $\delta_{d,h}$ is the
Kronecker symbol. If the moving entry is $u\ne d$,
the coefficient of passing through the block without
changing $u$ is
\begin{equation}\label{eq:jm-homfly-passing}
 C=\frac{q\zeta-1}{q^{1-K}\zeta-1},\ \
 \zeta=q^{\kappa_u^--\kappa_d^-+J_u-J_d},
\end{equation}
where $J_w$ counts the entries of value $w$ already left behind,
as in Section~\ref{sec:rankfree-pieri}.
The coefficient of replacing the moving entry by $d$ is $1-C$.
For equal entries the interchange is the identity.
After all the blocks, \eqref{eq:pieri-affine} increments
the final moving entry and makes it the first entry of
the new label.

To use \eqref{eq:jm-homfly-passing}, associate to the current
moving entry $u$ the integer $e=\kappa_u^-+J_u+1$.
If $u$ is the unchanged initial entry $h$, then $e=c+1$
until the block of length $h$ is processed ($J_h=0$).
After that block $e=\kappa_h^+$. If $u$ was taken from
an earlier block, then $J_u=M_u-1$ and $e=\kappa_u^+$.
For $u\ne d$ at the current block $d$, one has
$J_d=\delta_{d,h}$, since only the initial $h$ could have
contributed an entry equal to $d$ before this block. Put
$\kappa_d'=\kappa_d^-+\delta_{d,h}$.
Formula \eqref{eq:jm-homfly-passing} reads
\begin{equation}\label{eq:jm-homfly-pass-content}
 C=\frac{q^{e-\kappa_d'}-1}{q^{e-\kappa_d^+}-1}.
\end{equation}
Keeping the moving entry $u\ne d$ leaves $e$ unchanged,
and replacing it by $d$ changes $e$ to $\kappa_d^+$.
When the unchanged initial entry $h$ reaches its own block,
$e$ changes from $c+1$ to $\kappa_h^+$ with coefficient one.
This agrees with \eqref{eq:jm-homfly-pass-content} at
$e=\kappa_h'$ if $M_h>1$ (then $C=0$).
For $M_h=1$, the block is absent and $\kappa_h'=\kappa_h^+$,
so no change is needed.

We compute all coefficients at once by partial fractions.
At a given stage, let $w_e$ be the sum of the coefficients
for the value $e$ and put
\[
 F(z)=\sum_e\frac{w_e}{z-q^e}.
\]
Since the two coefficients for each interchange sum to one,
$\sum_e w_e=1$. Initially
$F(z)=1/(z-q^{c+1})$. For the block $d$, write
$x=q^e$, $\xi=q^{\kappa_d'}$, $\chi=q^{\kappa_d^+}$.
The rational function $C_d(x)=\chi(x-\xi)/(\xi(x-\chi))$
is precisely \eqref{eq:jm-homfly-pass-content}.
The identity
\[
 C_d(x)\frac{x}{z(z-x)}+(1-C_d(x))\frac{\chi}{z(z-\chi)}
 =C_d(z)\frac{x}{z(z-x)}
\]
gives, after multiplying by $w_e$ and summing over $e$,
the function $F_{\rm new}$ for the end of this block,
\begin{equation}\label{eq:jm-homfly-update}
 F_{\rm new}(z)-\frac1z
 =\frac{\chi(z-\xi)}{\xi(z-\chi)}
          \left(F(z)-\frac1z\right).
\end{equation}
For $u\ne d$ the denominator of $C_d(x)$ is nonzero.
Indeed, the $\kappa_d^+$ increase strictly with $d$,
and $\kappa_d^+<c+1$ when $d<h$. For the unchanged initial
entry at its own block we use the convention above.
If $\xi=\chi$, then $C_d(z)=1$ and
\eqref{eq:jm-homfly-update} is the identity.
Multiplying \eqref{eq:jm-homfly-update} over all the blocks
yields
\begin{equation}\label{eq:jm-homfly-F}
 F(z)=\frac1z+\frac{q^{N+c}}{z}
       \frac{\prod_{d\ne h}(z-q^{\kappa_d^-})}
            {\prod_d(z-q^{\kappa_d^+})}.
\end{equation}
Indeed, $\prod_d q^{\kappa_d^+-\kappa_d'}=q^{N-1}$
and the initial value
$F(z)-1/z=q^{c+1}/(z(z-q^{c+1}))$ cancels the
numerator factor $z-q^{\kappa_h'}$.
All products are over the distinct row lengths of $\lambda$
(including zero), as in \eqref{eq:jm-homfly-contents}.

The coefficient $p_u$ of incrementing the final moving entry $u$,
equivalently adding the box of content $\kappa_u^+$,
is the residue of \eqref{eq:jm-homfly-F} at $z=q^{\kappa_u^+}$,
namely
\begin{equation}\label{eq:jm-homfly-residue}
 p_u=q^{N+c-\kappa_u^+}
 \frac{\prod_{d\ne h}(q^{\kappa_u^+}-q^{\kappa_d^-})}
      {\prod_{d\ne u}(q^{\kappa_u^+}-q^{\kappa_d^+})}.
\end{equation}
The new first entry is $u+1$ and the content of the newly
added box is the removable content for that entry.

\smallskip\noindent{\bf Quantum dimensions.}\
For a partition $\lambda$ of length at most $N$ let
\[
 d_\lambda=s_\lambda(Q^{N-1},Q^{N-3},\ldots,Q^{1-N}),
 \ \ d_{(1)}=(\mathbbm{a}-\mathbbm{a}^{-1})/\mathbbm{z},
\]
where $s_\lambda$ is the Schur polynomial. We express
\eqref{eq:jm-homfly-residue} through these {\sf\em quantum
dimensions}. The Weyl dimension formula, with
$m_k=\lambda_k-k$, gives
\[
 d_\lambda=\prod_{k<j}\frac{Q^{m_k-m_j}-Q^{-(m_k-m_j)}}
                              {Q^{j-k}-Q^{-(j-k)}}.
\]
Let $\lambda^+$ be obtained from $\lambda$ by adding
the box with content $\kappa_u^+$ in row $r$. Thus
$m_r=\kappa_u^+-1$. Taking the ratio gives
\begin{equation}\label{eq:jm-homfly-dimension}
 \begin{split}
 \mathbbm{a}\mathbbm{z}\frac{d_{\lambda^+}}{d_\lambda}
 &=(q-1)\prod_{k\ne r}
     \frac{1-q^{\kappa_u^+-m_k}}{1-q^{\kappa_u^+-1-m_k}}\\
 &=-\frac{\prod_d(1-q^{\kappa_u^+-\kappa_d^-})}
           {\prod_{d\ne u}(1-q^{\kappa_u^+-\kappa_d^+})}.
 \end{split}
\end{equation}
For each row $k\ne r$ the ratio of the Weyl factors is
the indicated quotient multiplied by $Q^{-1}$. This gives
$\mathbbm{a}\mathbbm{z} Q^{-(N-1)}=q-1$. For the second
equality, $m_k$ in the block of length $d$ runs from
$\kappa_d^+-1$ down to
$\kappa_d^-$, so the product over that block telescopes.
In the selected block $u$, omitting its first row $r$
gives the denominator $1-q$ in the telescoping product.
This cancels the prefactor $q-1$ with sign $-1$,
also for $M_u=1$.
In terms of differences of powers of $q$, the last expression
in \eqref{eq:jm-homfly-dimension} equals
\[
 q^{N-\kappa_u^+}
 \frac{\prod_d(q^{\kappa_u^+}-q^{\kappa_d^-})}
      {\prod_{d\ne u}(q^{\kappa_u^+}-q^{\kappa_d^+})},
\]
since $\sum_d(\kappa_d^+-\kappa_d^-)=N$.
Canceling the factor $q^{\kappa_u^+}-q^c$ in the numerator
and comparing with \eqref{eq:jm-homfly-residue} gives
\begin{equation}\label{eq:jm-homfly-Pieri-dimension}
 p_u=\frac{\mathbbm{a}\mathbbm{z}}{q^{\kappa_u^+-c}-1}
                   \frac{d_{\lambda^+}}{d_\lambda}.
\end{equation}
The denominator is nonzero for generic $q$, since addable
and removable contents are distinct.

\smallskip\noindent{\bf The Markov trace.}\
For a label with first entry $h$, the eigenvalue
\eqref{eq:pieri-Y-eigenvalue} at $q=t$ is
\[
 q^{-h}t^{N-r_1}=q^{-c-1},\ \
 r_1=1+\#\{k:\lambda_k<h\}=N+1+c-h
 \ \ (c=\kappa_h^-).
\]
For every occurrence of $\widetilde{Y}_1$ after $j$
multiplications by $\widetilde{X}_1$, the monomial in
\eqref{eq:jm-homfly} supplies $q \mathbbm{a}^{2(j-1)}$.
Thus the contribution of its power $\ell_j$ in
\eqref{eq:jm-homfly-unit-word}, including this factor, is
\begin{equation}\label{eq:jm-homfly-Y}
 \bigl(\mathbbm{a}^{2(j-1)}q^{-c}\bigr)^{\ell_j}.
\end{equation}
Here $c$ is the content of the box just added, also for
$j=1$ (when $c=0$).

Use the type-$A$ Hecke algebra on $n$ strands with generators
$g_i$ ($1\le i<n$),
$g_i-g_i^{-1}=\mathbbm{z}$, and braid relations. In the skein
convention of \eqref{eq:jm-homfly}, evaluate the Artin
generator $\sigma_i$ as $\mathbbm{a}^{-1}g_i$.
The reduced HOMFLY-PT polynomial of the closure is the
sum of its matrix traces in the irreducible Hecke modules
of shapes $\lambda\vdash n$ with weights $d_\lambda/d_{(1)}$
\cite[Proposition~4.2, Theorem~4.3]{LZ}.
In their unreduced formula for the uncolored knot the factor
is $\mathbbm{a}^{-w}$ times the quantum trace, where $w$ is the
writhe of the braid. Their quantum dimensions are our
$d_\lambda$, so division by $d_{(1)}$ gives the weights above.

For a standard Young tableau (a filling by $1,\ldots,n$
increasing along rows and columns), write $c(j)$ for the
content of the box labeled $j$. In the seminormal basis the diagonal
coefficient of $g_i$ is $\mathbbm{z}/(1-q^{c(i)-c(i+1)})$,
and the only possible off-diagonal term interchanges the
labels $i,i+1$ \cite[Sec.~2.3, formulas (3), (4)]{Black}.
The diagonal coefficient of $g_i^{-1}=g_i-\mathbbm{z}$ is therefore
\begin{equation}\label{eq:jm-homfly-diagonal}
 \frac{\mathbbm{z}}{q^{c(i+1)-c(i)}-1}.
\end{equation}
Let $L_{j-1}(g)$ be the multiplicative JM element in the Hecke
algebra obtained from
$L_{j-1}$ by replacing each $\sigma_i$ by $g_i$.
It acts on the tableau by $q^{c(j)}$.
To see this, use the recursion $L_0(g)=1$,
$L_i(g)=g_iL_{i-1}(g)g_i$. For the pair of tableaux
interchanged by $g_i$ put $x=q^{c(i)}$, $y=q^{c(i+1)}$.
Their diagonal entries of $g_i$ are $\mathbbm{z}y/(y-x)$ and
$-\mathbbm{z}x/(y-x)$, so the off-diagonal entries of
$g_iL_{i-1}(g)g_i$ vanish since the sum of these two
coefficients multiplied by $x,y$, respectively, is zero.
By the Hecke relation $g_i^2=\mathbbm{z}g_i+1$, the first diagonal entry is
\[
 \left(\frac{\mathbbm{z}y}{y-x}\right)^2(x-y)
       +\mathbbm{z}\frac{\mathbbm{z}y}{y-x}y+y=y,
\]
and similarly the second is $x$.
For boxes in the same row or column, there is no
second tableau and the eigenvalue follows from
$g_i=Q$ or $-Q^{-1}$, respectively.

Since $L_{j-1}^\dag=L_{j-1}^{-1}$, the factor
$(L_{j-1}^{\ell_j})^\dag$ of
\eqref{eq:jm-homfly-unit-braid} acts by
$(\mathbbm{a}^{2(j-1)}q^{-c(j)})^{\ell_j}$, which coincides with
\eqref{eq:jm-homfly-Y}.
The other factor of \eqref{eq:jm-homfly-unit-braid}
is $\sigma_1^{-1}\cdots\sigma_{n-1}^{-1}$.
Since each simple transposition occurs at most once,
only the diagonal terms can contribute to the diagonal
entries of this product. Indeed, a nonempty product
of distinct adjacent transpositions cannot fix all
the labels. Each chosen transposition $(i,i+1)$ is the only
one interchanging labels across
$\{1,\ldots,i\}\sqcup\{i+1,\ldots,n\}$.
By \eqref{eq:jm-homfly-diagonal}, the contribution of a
standard tableau of shape $\lambda$ to the reduced trace is
\begin{equation}\label{eq:jm-homfly-tableau}
 \frac{d_\lambda}{d_{(1)}}
 \prod_{j=1}^{n-1}\frac{\mathbbm{a}\mathbbm{z}}{q^{c(j+1)-c(j)}-1}
 \prod_{j=1}^n\bigl(\mathbbm{a}^{2(j-1)}q^{-c(j)}\bigr)^{\ell_j}.
\end{equation}
On the DAHA side, labeling each box by the step at which
it was added gives a standard tableau. Conversely, the
successive subdiagrams on $1,\ldots,j$ in such a tableau
give a unique sequence of additions. The first box has
content zero and coefficient one. The dimension ratios in
\eqref{eq:jm-homfly-Pieri-dimension} telescope over all
subsequent additions, yielding the first two factors of
\eqref{eq:jm-homfly-tableau}. The product of the
contributions \eqref{eq:jm-homfly-Y} gives the last factor.
Since $\coin{\e_b}=1$ for every $b$, evaluation sums these
coefficients over all tableaux. By
\eqref{eq:all-rank-stabilization} we obtain
\eqref{eq:jm-homfly} for every $N>n$, and thus for independent
$\mathbbm{a},Q$.\sq

\subsection{The action of 
\texorpdfstring{\mathversion{bold}{$\vph\text{ and }\eta$}}{phi and eta}}
\label{sec:one-sign}
There are two ways to reduce to the hypothesis $c_r>0$ of
Theorem~\ref{thm:jm-homfly}. The anti-involution $\vph$
exchanges the roles of the sequences of exponents and
changes their signs, leaving $\Hh_\pi$ unchanged. Using
$\eta$ we can reverse the signs of the $X$-powers, with a
correction to the last exponent. In the uncolored case this
second operation gives the reduced HOMFLY-PT polynomial of
the mirror. We prove the two identities for the DAHA
coinvariants for every column.

\smallskip\noindent{\bf The action of \mathversion{bold}{$\vph$}.}\
Recall that $\vph$ exchanges $X_m$ with $Y_m^{-1}$ and
$Y_m$ with $X_m^{-1}$, and that
$\coin{\vph(H)}=\coin{H}$ by \eqref{eq:phi-coinvariant}.
It reverses the order of the factors. Consequently the two
words with sequences
\begin{equation}\label{eq:phi-sequence}
 \pi=(b_1,c_1,\ldots,b_s,c_s),\ \
 \pi_\vph=(-c_s,-b_s,\ldots,-c_1,-b_1)
\end{equation}
give $\coin{\tW_\pi[m]}=\coin{\tW_{\pi_\vph}[m]}$ for
$N\ge m$. We have
\[
 \nu(\pi_\vph)=-\deg_X(\pi),\ \
 \deg_X(\pi_\vph)=-\nu(\pi),\ \
 \mu(\pi_\vph)=\sum_{h}c_h\sum_{r\le h}b_r=\mu(\pi).
\]
Thus \eqref{eq:rank-normalization} and stabilization give
\[
 \widetilde{\mathfrak{H}}_{\pi_\vph}(q,t,a)[m]=
 \bigl((-a)^m t^{-m^2}\bigr)^{-\nu(\pi)-\deg_X(\pi)}
 \widetilde{\mathfrak{H}}_\pi(q,t,a)[m].
\]
By the normalization in Theorem~\ref{thm:general-duality}(ii),
$\Hh_{\pi_\vph}(q,t,a)[m]=\Hh_\pi(q,t,a)[m]$.
For $m=1$ and $q=t$, the two factors on the right of
\eqref{eq:general-signed-HOMFLY} change by reciprocal powers
of $-a/q$. Indeed,
\[
 \begin{aligned}
 &q^{\nu(\pi_\vph)}(-a)^{\mu(\pi_\vph)-\nu(\pi_\vph)}
 \widetilde{\mathfrak{H}}_{\pi_\vph}(q,q,a)\\
 &\ =q^{\nu(\pi)}(-a)^{\mu(\pi)-\nu(\pi)}
 \widetilde{\mathfrak{H}}_\pi(q,q,a).
 \end{aligned}
\]
Thus $\vph$ gives the desired passage from $b_r<0$ to
positive $X$-powers. For $b_r>0$ it gives negative
$X$-powers, which are treated by mirroring below.

\smallskip\noindent{\bf Mirroring.}\
The action of $\eta$ from \cite[Secs.~2.3--2.4]{Ch} inverts
the $X$-generators. To obtain the polynomial of the mirror we
must also multiply on the right by $X$. We put
\begin{equation}\label{eq:mirror-word}
 \tW_{\pi^\ast}=\tW_\pi(X^{-1},Y)X,
 \ \ \pi^\ast=(b_1,-c_1,\ldots,b_s,1-c_s).
\end{equation}
If $c_s=1$, the word ends in $Y^{b_s}$. We keep this power
in the Pieri normalization in the following lemma. It may
be dropped for $\Hh_{\pi^\ast}$ or for the right-hand side
of \eqref{eq:general-signed-HOMFLY}, by the calculation in
Section~\ref{sec:path-to-knot}. For $\pi=\emptyset$ the
right-hand side of the word identity in \eqref{eq:mirror-word}
is $X$.

\begin{lemma}\label{lem:mirror-inversion}
For every column $(1^m)$, $m\ge1$,
\begin{equation}\label{eq:mirror-inversion}
 \widetilde{\mathfrak{H}}_{\pi^\ast}(q,t,a)[m]
 =\bigl(q^{-m}(-a)^m t^{-m^2}\bigr)^{\nu(\pi)}
       \widetilde{\mathfrak{H}}_\pi(q^{-1},t^{-1},a^{-1})[m].
\end{equation}
\end{lemma}
\proof
Use the polynomial representation of $\HH_N$ from
Section~\ref{sec:polynomial-representation} for $N\ge m$.
On this representation $\eta$ acts by
$q\mapsto q^{-1}$, $v\mapsto v^{-1}$ and
$\mathbb X_j\mapsto\mathbb X_j^{-1}$, where $v=t^{1/2}$
\cite[Sec.~2.3]{Ch}.
By \eqref{eq:gl-hecke} and the action of $\varpi$,
$\eta T_j\eta=T_j^{-1}$ and $\eta\varpi\eta=\varpi$.
Write $Y_m=\varpi^m U$ as in \eqref{eq:gl-Y}, and let $U'$
be obtained from $U$ by replacing each $T_j$ by $T_j^{-1}$
in the same order. Using $T_j\mathbb X_j=\mathbb X_{j+1}T_j^{-1}$
and the commutation with $\mathbb X_k$ ($k\ne j,j+1$), move
$X_m=\mathbb X_1\cdots\mathbb X_m$ through $U$.
The successive factors, acting from right to left, move
the first $m$ indices to the last $m$ positions, so
\[
 U X_m=(\mathbb X_{N-m+1}\cdots\mathbb X_N)U',\ \
 \varpi^{-m}(X_m)=q^m\mathbb X_{N-m+1}\cdots\mathbb X_N.
\]
Thus $X_m\varpi^m U'=q^mY_m X_m$. To conjugate $Y_m$ back
to a multiple of itself, take $J=\widetilde{X}_m\eta$.
By \eqref{eq:tilde-XY},
\[
 J\widetilde{X}_m J^{-1}=\widetilde{X}_m^{-1},\ \
 J\widetilde{Y}_m J^{-1}=q^m t^{-m(N-m)}\widetilde{Y}_m,
 \ \ J(1)=\widetilde{X}_m.
\]
By \eqref{eq:gl-evaluation}, the evaluation of $J(f)$ is that
of $f$ with $q,t$ inverted, since $\coin{\widetilde{X}_m}_{gl_N}=1$.
In applying $J$ to
$\tW_\pi(\widetilde{X}_m,\widetilde{Y}_m)(1)$ the factor
$J(1)$ gives exactly the extra $X$ in \eqref{eq:mirror-word}.
Thus
\[
 \begin{aligned}
 &\widetilde{\mathfrak{H}}_\pi(q^{-1},t^{-1},-t^{-N})[m]\\
 &\ \ =\bigl(q^mt^{-m(N-m)}\bigr)^{\nu(\pi)}
 \widetilde{\mathfrak{H}}_{\pi^\ast}(q,t,-t^N)[m].
 \end{aligned}
\]
Since $t^{m(N-m)}=(-a)^mt^{-m^2}$ at $a=-t^N$,
this gives \eqref{eq:mirror-inversion} for every $N\ge m$,
hence for independent $a$ by
Theorem~\ref{thm:general-duality}(i).\sq

Keeping the last factor in \eqref{eq:mirror-word}, we obtain
$\nu(\pi^\ast)=\nu(\pi)$ and $\mu(\pi^\ast)=\nu(\pi)-\mu(\pi)$.
For $m=1$, set $q=t=Q^2$ and $a=-\mathbbm{a}^2$ in
\eqref{eq:mirror-inversion}. The factor multiplying
$\widetilde{\mathfrak{H}}_\pi(q^{-1},q^{-1},a^{-1})$ in
the right-hand side of \eqref{eq:general-signed-HOMFLY}
for $\pi^\ast$ becomes
\[
 q^{\nu(\pi)}(-a)^{-\mu(\pi)}
 \bigl(q^{-2}(-a)\bigr)^{\nu(\pi)}
 =q^{-\nu(\pi)}(-a)^{\nu(\pi)-\mu(\pi)}.
\]
Thus the whole expression for $\pi^\ast$ is that for $\pi$
with $Q,\mathbbm{a}$ inverted. Since $\mathbbm{z}=Q-Q^{-1}$,
this is precisely the substitution
$(\mathbbm{a},\mathbbm{z})\mapsto(\mathbbm{a}^{-1},-\mathbbm{z})$
for the mirror, by the skein relation of
Section~\ref{sec:homfly-conjecture}.

\begin{theorem}\label{thm:one-sign}
Let $\pi=(b_1,c_1,\ldots,b_s,c_s)$, $s\ge1$, have nonzero
integer entries. If all $c_r$ or all $b_r$ have the same sign,
the right-hand side of \eqref{eq:general-signed-HOMFLY} is
the reduced HOMFLY-PT polynomial of the indicated knot in
each applicable case,
\[
\begin{array}{ll}
 c_r>0\ \text{for all }r & K_{\rm JM}(\pi),\\
 c_r<0\ \text{for all }r & \text{the mirror of }K_{\rm JM}(\pi^\ast),\\
 b_r<0\ \text{for all }r & K_{\rm JM}(\pi_\vph),\\
 b_r>0\ \text{for all }r &
       \text{the mirror of }K_{\rm JM}((\pi_\vph)^\ast).
\end{array}
\]
Here $\pi_\vph,\pi^\ast$ are given by \eqref{eq:phi-sequence}
and \eqref{eq:mirror-word}. In particular,
\[
 (\pi_\vph)^\ast=(-c_s,b_s,\ldots,-c_1,b_1+1).
\]
\end{theorem}
\proof
For $c_r>0$ this is Theorem~\ref{thm:jm-homfly}.
For $c_r<0$ the $X$-powers in $\pi^\ast$ are positive, so
the same theorem applies to $\pi^\ast$. Use
Lemma~\ref{lem:mirror-inversion} and the mirror substitution
above. If the $b_r$ have a common sign, pass to $\pi_\vph$.
This preserves the right-hand side of
\eqref{eq:general-signed-HOMFLY} and gives $X$-powers
$-b_s,\ldots,-b_1$. Thus the first two cases give the last
two.\sq

For instance, for $YX^n$ with $n<0$ we have
$\pi^\ast=(1,1-n)$. By \eqref{eq:jm-torus} the mirror of
$K_{\rm JM}(\pi^\ast)$ is $T(2,1-2n)$. Thus for either sign
of $n$ the specialization for $YX^n$ gives the reduced
HOMFLY-PT polynomial of $T(2,1-2n)$.

\smallskip\noindent{\bf Expressions with zero exponents.}\
The parameters of some of our examples can give zero powers.
To apply Theorem~\ref{thm:one-sign} to the polynomial, first
omit such powers and combine adjacent powers of the same
letter. Neither operation changes the word, $\nu$ or $\mu$.
A power $X^d$ on the far left does not contribute to $\mu$
and can be omitted since
$\coin{\widetilde{X}_1^d f}_{gl_N}=\coin{f}_{gl_N}$
for $f\in\mathscr X$.
A power of $Y$ on the far right can be dropped in
\eqref{eq:general-signed-HOMFLY} by the calculation of
Section~\ref{sec:path-to-knot}. If the resulting word is
empty, the specialization is $1$. Otherwise apply
Theorem~\ref{thm:one-sign} when its sign condition holds
for the resulting sequence. These reductions concern the
polynomial only. They give no isotopy of the knots from
the two elliptic paths.

\smallskip\noindent{\bf The pretzel words.}\
For $i,k\ge0$, $j\ge1$, the word
$YX^{i+1}Y^{-(k+1)}X^{-j}$ of \eqref{eq:signed-recipe}
has both signs among its $X$-powers and among its $Y$-powers.
Theorem~\ref{thm:one-sign} does not apply.
Theorem~\ref{thm:homfly} gives the reduced HOMFLY-PT
polynomial of a knot obtained from the elliptic path of
this word. To obtain the polynomial of the pretzel
$P(2i+1,2j,2k+1)$ itself, we use the three-term formula
\eqref{eq:three-lift}. Its specialization is proved
independently in Theorem~\ref{thm:pretzel-homfly} for
arbitrary integers $i,j,k$. For $k=0$ or $j=1$ two of
the three terms cancel identically in $q,t,a$.
See Section~\ref{sec:pretzel-homfly-proof}.

\section{DAHA polynomials of pretzel knots}
Our goal is to identify the specialization of
\eqref{eq:three-lift} at $q=t=Q^2$, $a=-\mathbbm{a}^2$ with the
reduced HOMFLY-PT polynomial of $P(2i+1,2j,2k+1)$ for all
$i,j,k\in\mathbb Z$ (Theorem~\ref{thm:pretzel-homfly}).
Theorem~\ref{thm:homfly} gives a knot for each signed word.
Here we start with the given pretzel and use its skein
relation, independently of the construction by elliptic paths.

We first calculate the uncolored DAHA superpolynomials for
the twist knots $P(1,2r,1)$ and for $P(2i+1,2,2k+1)$.
The second calculation will express the sum of
the last two terms in \eqref{eq:three-lift} in terms of
torus knots.

\subsection{The twist knots}\label{sec:stabfund}
Recall from Section~\ref{sec:AS} that the two words for $P(1,2r,1)$,
$YXY^{-1}X^{-r}$ and $Y^rXY^{-1}X^{-1}$, are exchanged by
$\vph$. Their coinvariants agree by \eqref{eq:phi-coinvariant},
and their superpolynomials agree in the standard normalization
of Theorem~\ref{thm:general-duality}(ii) for every column.
We use the second word. Its dependence on $r$ comes from
the action of $Y_1$ on a two-dimensional space for $N\ge2$.
Theorem~\ref{thm:exttw} gives the extension to all columns
and hence, by transposition, to rows.

\smallskip\noindent{\bf The uncolored case of
Theorem~\ref{thm:comm}.}\
For $r=1$ both words are $YXY^{-1}X^{-1}$. We prove
\[
 \Hh_{4_1}=1+a(q+t^{-1}-qt^{-1})+qa^2/t .
\]
In the $gl_N$ polynomial representation of
Section~\ref{sec:polynomial-representation}, put
$n=N-1$, $G=\sum_{j=2}^N\mathbb X_j^{-1}$. Recall that
$X_1=\mathbb X_1=X_{e_1}$.
The inverse Hecke operators and cyclic shift in
\eqref{eq:gl-Y} give
\[
 (X_1Y_1^{-1}X_1^{-1})(1)=q^{-1}v^{-n}(1+(1-t)X_1G).
\]
Indeed, by \eqref{eq:gl-hecke},
$vT_j^{-1}(\mathbb X_{j+1}^{-1})
=\mathbb X_j^{-1}+(1-t)\mathbb X_{j+1}^{-1}$.
Applying these operators successively gives the formula.
Since $X_1G=X_1\sum_{j=1}^N\mathbb X_j^{-1}-1$ and the sum
is symmetric, we can move it through the Hecke operators
in $Y_1$ and apply $\varpi$ to it. Thus
\[
 Y_1(1)=v^n,\ \  Y_1(X_1G)=q^{-1}v^{-n}X_1G+v^{-n}-v^n.
\]
Using $\coin{X_1G}=(t^{-n}-1)/(1-t)$ gives
\[
 q^2t^{2n}\coin{\tW_{\pi_{4_1}}[1]}_{gl_N}
   =1-t^n+q(1-t)t^n+qt^{2n+1}.
\]
Here $\nu(\pi_{4_1})=\deg_X(\pi_{4_1})=0$, so the coinvariant
is already in the Pieri normalization. Replacing $t^n$ by
$-a/t$ gives the displayed polynomial, whose coefficient
of $a^0$ is $1$. At $N=2$ we recover \eqref{eq:f8} by
\eqref{eq:rank-one-normalization}.
\sq

For the twist family put $\pi(r)=(r,1,-1,-1)$, so
$\tW_{\pi(r)}=Y^rXY^{-1}X^{-1}$ and $\pi(1)=\pi_{4_1}$.
For $r=0$ we use the product $XY^{-1}X^{-1}$, including
the initial $X$ which acts by multiplication before evaluation.

\begin{theorem}\label{thm:twist}
For integers $r\ge0$ and $N\ge1$, we have
\[
 \Hh_{\pi(r)}(q,t,-t^N)=q^{r+1}t^{(r+3)(N-1)/2}
 \coin{\tW_{\pi(r)}[1]}_{gl_N},
\]
where
\begin{equation}\label{eq:stabletwist}
 \Hh_{\pi(r)}
 =1+(\Hh_{4_1}-1)\sum_{j=0}^{r-1}(-aq/t)^j.
\end{equation}
(The sum is empty for $r=0$.)
\end{theorem}
\proof
For $N\ge2$, put $n=N-1$ as above. Increasing $r$ by $1$ amounts
to applying $qv^nY_1$ to the polynomial before evaluation,
including the factors on the right of the formula.
On the span of $1,X_1G$ this operator is triangular with
diagonal entries $qt^n,1$. Hence the successive differences
of the evaluated expressions form a geometric progression
of ratio $qt^n$.

At $r=0$ we have $\coin{X_1Y_1^{-1}X_1^{-1}}=q^{-1}v^{-3n}$,
so the first value is $1$. At $r=1$ it is $\Hh_{4_1}(q,t,-t^N)$.
Summing the differences and replacing $t^n$ by $-a/t$
gives \eqref{eq:stabletwist}. For $N=1$, $Y_1$ acts by
$X_1\mapsto q^{-1}X_1$ and the coinvariant is $q^{-1}$.
Both sides of the specialization formula are then $q^r$.

By \eqref{eq:rank-normalization} the expression in
\eqref{eq:stabletwist} is
$q^{r+1}(a/t)^2\widetilde{\mathfrak{H}}_{\pi(r)}$.
It has no negative $q$- or $a$-degrees, and its coefficient of
$a^0$ is $1$. Thus it has the standard normalization of
Theorem~\ref{thm:general-duality}(ii).
\sq

For example, $6_1=P(1,4,1)$ has $\tW_{\pi(2)}=Y^2XY^{-1}X^{-1}$.
Putting $\Hh_{6_1}=\Hh_{\pi(2)}$, we get
\[
 \Hh_{6_1}=1+(1-aq/t)(\Hh_{4_1}-1).
\]
At $a=-t^2$ this becomes
\[
 1-t+qt-2qt^2+q^2t^2+qt^3-q^2t^3+q^2t^4,
\]
exactly the corresponding amplitude in \cite[p.~17]{AS}.

\subsection{The second pretzel subfamily}
For the last two terms of
\eqref{eq:three-lift}, we need $P(2i+1,2,2k+1)$.
The two half-twists in the middle band give the final $X^{-1}$
in \eqref{eq:signed-recipe}. Its advantage is that the powers
of $Y_1^{-1}$ in \eqref{eq:V} can be calculated on the span
of $\mathbb X_1^{-1}$ and $\sum_{j=2}^N\mathbb X_j^{-1}$.

Here and below put $\pi(i,k)=\pi(i,1,k)=(1,i+1,-k-1,-1)$,
so $\tW_{\pi(i,k)}=YX^{i+1}Y^{-(k+1)}X^{-1}$.

\begin{theorem}\label{thm:stable}
For integers $i,k\ge0$ put $u=qt$, $[j]_u=(1-u^j)/(1-u)$,
$L=[i+1]_u$, $M=[k+1]_u$ and $D=1+a/t$. For $N\ge1$,
\[
 \Hh_{\pi(i,k)}(q,t,-t^N)
 =q^{i+k+2}t^{(i+k+4)(N-1)/2}
 \coin{Y_1X_1^{i+1}Y_1^{-(k+1)}X_1^{-1}}_{gl_N},
\]
where
\begin{equation}\label{eq:stable}
 \begin{aligned}
 \Hh_{\pi(i,k)}(q,t,a)={}&qa^2/t^2-\frac{aD}{t^2}(L+M-1)\\
 &+LM D\left(D+\frac{a(1-t)(1-u)}{t^2}\right).
 \end{aligned}
\end{equation}
In particular $\Hh_{\pi(i,k)}=\Hh_{\pi(k,i)}$, and the
$a$-degree is two.
\end{theorem}
\proof
For $N=1$, the coinvariant is $q^{-(i+k+1)}$ since
$\mu(\pi(i,k))=i+k+1$. Both sides then equal $q$, as
$D=0$ for $a=-t$.

Suppose $N\ge2$. As above, put $n=N-1$,
$G=\sum_{j=2}^N\mathbb X_j^{-1}$. Set
$h=t^n$, $p_0=1-t$ and $S=\mathbb X_1^{-1}+G$.
Formula \eqref{eq:gl-Y} gives
\[
 Y_1^{-1}(\mathbb X_1^{-1})=q^{-1}v^{-n}(\mathbb X_1^{-1}+p_0G),
 \ \  Y_1^{-1}(G)=tv^{-n}G.
\]
The first identity was used for $4_1$. For the second, apply
$Y_1^{-1}$ to $S$, using its symmetry and
$\varpi^{-1}(S)=S+(q^{-1}-1)\mathbb X_N^{-1}$, then subtract
$Y_1^{-1}(\mathbb X_1^{-1})$.
Thus $qv^nY_1^{-1}$ has diagonal entries $1,u$ on this
space. Taking its $(k+1)$-st power gives the sum $M=[k+1]_u$
in
\[
 (X_1^{i+1}Y_1^{-(k+1)}X_1^{-1})(1)
 =q^{-k-1}v^{-(k+1)n}\mathbb X_1^i(1+p_0M(\mathbb X_1S-1)).
\]

To calculate the coinvariant, we use the following analogue of
\eqref{eq:eval}. For any polynomial $f(\mathbb X_1,S)$ in $S$
with Laurent coefficients in $\mathbb X_1$, we have
\begin{equation}\label{eq:gl-two-evaluation}
 \begin{aligned}
 \coin{Y_1(f)}&=\frac{v^{-n}}{1-u}
   \left((1-uh) f(q^{-1}v^{-n},S')
             -(1-h) f(tv^{-n},S')\right),\\
 S'&=v^n\left(q+\frac{h^{-1}-1}{p_0}\right).
 \end{aligned}
\end{equation}
Indeed, after the cyclic substitution $\varpi$ in $Y_1$,
the Hecke operators act at the tuple
\[
 (tv^{-n},t^2v^{-n},\ldots,t^n v^{-n},q^{-1}v^{-n}).
\]
In evaluating $T_n\cdots T_1(f)$, the coefficient of the
transposition in $T_j$ vanishes when the ratio of the
two arguments is $t^{-1}$. Thus, if the last entry stops
moving to the left at any step, all further transpositions
have coefficient zero and the first entry remains $tv^{-n}$.
The coefficient of the evaluation at which the last entry
reaches the first position is
\[
 \prod_{b=1}^{n}\frac{v^{-1}(1-qt^{b+1})}{1-qt^b}
   =v^{-n}\frac{1-uh}{1-u}.
\]
The sum of the two coefficients is $v^n$, by $Y_1(1)=v^n$.
The symmetric sum $S$ has the value $S'$ in both evaluations.
This proves \eqref{eq:gl-two-evaluation}.

Apply \eqref{eq:gl-two-evaluation} to the polynomial above
and multiply by $q^{i+k+2}t^{(i+k+4)n/2}$. We obtain
\[
 \begin{aligned}
 &\frac{(1-uh)(qh+M(1-h))}{1-u}\\
 &\ \ -\frac{(1-h)u^i(qh(1+p_0M(u-1))+uM(1-h))}{1-u}.
 \end{aligned}
\]
Using $(1-u)L=1-u^{i+1}$ and replacing $h$ by $-a/t$
gives \eqref{eq:stable}. By \eqref{eq:rank-normalization}
the result is
$q^{i+k+2}(-a/t)^{k+2}\widetilde{\mathfrak{H}}_{\pi(i,k)}$.
Its $q$- and $a$-degrees are nonnegative and its coefficient
of $a^0$ is $LM\in\mathbb Z[q,t]$, with constant term $1$.
This gives the normalization of Theorem~\ref{thm:general-duality}(ii).
At $t=1$ the coefficient of $a^2$ is
$q+([i+1]_q-1)([k+1]_q-1)\ne0$, proving that the $a$-degree is two.
\sq

For $6_2=P(3,2,1)$, put $\Hh_{6_2}=\Hh_{\pi(1,0)}$.
Then
\[
 \Hh_{6_2}=(1+qt)\Hh_{4_1}-q^2a^2/t.
\]

\subsection{Connected sums and skein relations}
\label{sec:pretzel-skein-correction}
Changing the middle band of $P(2i+1,2j,2k+1)$ to zero twists
gives the connected sum of two torus knots. We will see that
the product of their superpolynomials also occurs in the
difference of \eqref{eq:stable} for $(i,k)$ and $(i+k,0)$.

Let $i,k\ge0$. Write $S_{i+1}(q,t,a)=\Hh_{(1,i+1)}$
for the word $YX^{i+1}$. Its signed Coxeter knot is the
torus knot $T(2,-2i-1)$, the closure of $\sigma_1^{-(2i+1)}$
by \eqref{eq:jm-torus}. At $a=-t^2$ this gives
$S_{i+1}$ of Section~\ref{sec:AS}.
Recall $u=qt$, $[i]_u=(1-u^i)/(1-u)$.
Applying \eqref{eq:gl-two-evaluation} to $\mathbb X_1^{i+1}$
and multiplying by $q^{i+1}t^{(i+2)(N-1)/2}$ gives
\[
 S_{i+1}(q,t,a)=\frac{1+ua/t-(1+a/t)u^{i+1}}{1-u}
 =1+q(t+a)[i]_u.
\]
Suppressing $(q,t,a)$ in $S_{i+1}$ below, recall
from Theorem~\ref{thm:stable} that $L=[i+1]_u$,
$M=[k+1]_u$, $D=1+a/t$, and put $L_0=[i+k+1]_u$. The identities
\[
 LM-L_0=u[i]_u[k]_u,\ \
 L+M-1-L_0=u(1-u)[i]_u[k]_u
\]
give, by subtraction in \eqref{eq:stable},
\begin{align*}
 \Hh_{\pi(i,k)}-\Hh_{\pi(i+k,0)}
 &=uD\left(D-\frac{a(1-u)}{t^2}
       +\frac{a(1-t)(1-u)}{t^2}\right)[i]_u[k]_u\\
 &=uD(1+qa)[i]_u[k]_u=q(t+a)(1+qa)[i]_u[k]_u.
\end{align*}
Since $[i]_u+[k]_u-[i+k]_u=(1-u)[i]_u[k]_u$, we obtain
\begin{equation}\label{eq:pretzel-refined-connected-sum}
 \Hh_{\pi(i,k)}-\Hh_{\pi(i+k,0)}
       =S_{i+1}S_{k+1}-S_{i+k+1}.
\end{equation}
For $i=k=1$ we have $\Hh_{8_5}=\Hh_{\pi(1,1)}$,
$\Hh_{8_2}=\Hh_{\pi(2,0)}$, $\Hh_{3_1}=S_2$ and
$\Hh_{5_1}=S_3$. Thus
\[
 \Hh_{8_5}-\Hh_{8_2}=q(t+a)(1+qa)
          =\Hh_{3_1}^{\,2}-\Hh_{5_1}.
\]

\smallskip\noindent{\bf The skein relation.}\
The difference in \eqref{eq:pretzel-refined-connected-sum}
has a topological explanation at $q=t$. In the planar pretzel
diagrams for $(i,j,k)$ and $(i+k,j,0)$ the oriented smoothing
of a middle crossing gives the same link.

For $i,j,k\in\mathbb Z$, put $K_{i,j,k}=P(2i+1,2j,2k+1)$.
Write $P_K=P_K(\mathbbm{a},\mathbbm{z})$ for the reduced
HOMFLY-PT polynomial of Section~\ref{sec:homfly-conjecture}.
Our convention for positive twist parameters gives negative
crossings in the outer bands and positive crossings in the
middle band. Negating a twist parameter reverses the crossings
in that band. Thus for $i,k\ge0$, $j\ge1$ the knot is the
closure of $\beta_{i,j,k}^\dag$ in Section~\ref{sec:signed-recipe}.

In the oriented pretzel the strands within either outer band
are parallel, whereas those in the middle band are antiparallel.
For $j\geq1$, switching one middle crossing and applying
Reidemeister II reduces $2j$ to $2j-2$. The oriented smoothing
joins the strands at each end of the middle band, so the remaining
twists in that band can be removed by Reidemeister moves of
type I. The outer bands then form the two-strand torus link
$T(2,-2i-2k-2)$, the closure of $\sigma_1^{-(2i+2k+2)}$,
for both $(i,k)$ and $(i+k,0)$. For fixed $i,k$ put
\[
 D_j^{\mathrm H}=P_{K_{i,j,k}}-P_{K_{i+k,j,0}},
\]
and subtract the two skein equations to obtain
\begin{equation}\label{eq:pretzel-homfly-skein}
 \mathbbm{a}D_j^{\mathrm H}-\mathbbm{a}^{-1}D_{j-1}^{\mathrm H}=0,\ \
 D_j^{\mathrm H}=\mathbbm{a}^{-2j}D_0^{\mathrm H}.
\end{equation}
For $j\le0$ we switch a negative crossing in the band with
$2(j-1)$ twists to obtain $2j$ twists. This gives the same
equation, hence \eqref{eq:pretzel-homfly-skein} holds for
all $j$. At $j=0$ the knot is the connected sum
$T(2,-2i-1)\#T(2,-2k-1)$. Since the reduced polynomial
is multiplicative under connected sum, $i=k=1$ gives
\begin{equation}\label{eq:1061-homfly-skein}
 \begin{aligned}
 P_{10_{61}}&=P_{10_8}+\mathbbm{a}^{-2}(P_{8_5}-P_{8_2})\\
 &=P_{10_8}+\mathbbm{a}^{-4}(P_{3_1}^{\,2}-P_{5_1}).
 \end{aligned}
\end{equation}
The crossing switches in these two cases are
\[
\begin{array}{ccccc}
 P(3,4,3)&\longrightarrow&P(3,2,3)&\longrightarrow&P(3,0,3)\\
 10_{61}&&8_5&&3_1\#3_1\\[3pt]
 P(5,4,1)&\longrightarrow&P(5,2,1)&\longrightarrow&P(5,0,1)\\
 10_8&&8_2&&5_1.
\end{array}
\]
Each arrow switches one crossing and cancels two half-twists.
Each smoothing gives $T(2,-6)$. The two-strand skein relation
gives
\begin{equation}\label{eq:two-strand-examples}
\begin{aligned}
 P_{3_1}&=\mathbbm{a}^2(\mathbbm{z}^2+2)-\mathbbm{a}^4,\\
 P_{5_1}&=\mathbbm{a}^4(\mathbbm{z}^4+4\mathbbm{z}^2+3)
 -\mathbbm{a}^6(\mathbbm{z}^2+2).
\end{aligned}
\end{equation}
Since $P_{4_1}=\mathbbm{a}^2+\mathbbm{a}^{-2}-\mathbbm{z}^2-1$, one also has
$P_{3_1}^{\,2}-P_{5_1}=\mathbbm{a}^6(P_{4_1}-1)$ and hence
$P_{10_{61}}-P_{10_8}=\mathbbm{a}^2(P_{4_1}-1)$.
Thus the granny knot $3_1\#3_1$ enters through $P(3,0,3)$
after both crossing changes.

\smallskip\noindent{\bf The polynomial for \mathversion{bold}
{$10_{61}=P(3,4,3)$}.}\
In this example all three words of \eqref{eq:three-lift} occur.
With $(i,j,k)=(1,2,1)$ their sequences are
$\pi_0=(1,3,-1,-2)$, $\pi_1=(1,2,-2,-1)$ and
$\pi_2=(1,3,-1,-1)$. By the Pieri formulas of
Section~\ref{sec:rankfree-pieri} for $\pi_0$ and
Theorem~\ref{thm:stable} for $\pi_1,\pi_2$, we have
\[
\begin{aligned}
 \Hh_{10_8}&=q^5(-a/t)^3\widetilde{\mathfrak{H}}_{\pi_0},\\
 \Hh_{8_5}&=q^4(-a/t)^3\widetilde{\mathfrak{H}}_{\pi_1},\\
 \Hh_{8_2}&=q^4(-a/t)^2\widetilde{\mathfrak{H}}_{\pi_2}.
\end{aligned}
\]
Thus for $\Hh_{10_{61}}=(a^2/t^4)\widetilde{\mathfrak{H}}_{1,2,1}$
we obtain, using \eqref{eq:pretzel-refined-connected-sum},
\begin{equation}\label{eq:1061}
 \begin{aligned}
 \Hh_{10_{61}}
 &=\Hh_{10_8}-\Hh_{8_2}+\Hh_{8_5}\\
 &=\Hh_{10_8}+\Hh_{3_1}^{\,2}-\Hh_{5_1}.
 \end{aligned}
\end{equation}
Explicitly, the Pieri calculation gives
\[
\begin{aligned}
\Hh_{10_{61}}
=q^2+(a+t)(1+qa)\biggl(&2q+t^{-1}+q^2(t-t^{-1})\\
 &-\frac{aq}{t^2}(1-q+qt-q^2t+q^2t^2)\biggr).
\end{aligned}
\]
The $q$- and $a$-degrees are nonnegative. The coefficient of
$a^0$ is $1+2qt+q^2t^2$, so the factor $a^2/t^4$ gives the
standard normalization of Theorem~\ref{thm:general-duality}(ii).
Each of the three polynomials on the first line of
\eqref{eq:1061} satisfies superduality with factor $(qt)^2$
by \eqref{eq:normalized-superduality}. Hence so does their sum
with the indicated signs. At $a=-t^2$ it gives the refined
amplitude $F(1,2,1)$ by \eqref{eq:all}.

For comparison with \eqref{eq:1061-homfly-skein}, put
$q=t=Q^2$, $a=-\mathbbm{a}^2$, $\mathbbm{z}=Q-Q^{-1}$.
Theorem~\ref{thm:pretzel-homfly} below gives
\[
\begin{aligned}
 \left.\Hh_{10_8}\right|_{q=t=Q^2,\,a=-\mathbbm{a}^2}
   &=Q^4P_{10_8},\\
 \left.\Hh_K\right|_{q=t=Q^2,\,a=-\mathbbm{a}^2}
   &=Q^4\mathbbm{a}^{-2}P_K\ \ (K=8_2,8_5).
\end{aligned}
\]
Consequently, \eqref{eq:1061} and \eqref{eq:1061-homfly-skein}
give
\[
 \Hh_{10_{61}}(q=Q^2,t=Q^2,a=-\mathbbm{a}^2)
 =Q^4P_{10_{61}}(\mathbbm{a},Q-Q^{-1}).
\]
This calculation uses three words. We do not know a single
word for $10_{61}$.

\smallskip\noindent{\bf The granny knot and the square knot.}\
At $j=0$ the two choices of mirror for the second trefoil
give the granny and square knots. The words $YX^2$ and $YX^{-1}$
give $\Hh_{(1,2)}=1+qt+aq$ and $\Hh_{(1,-1)}=1+a/t+aq$.
Their products satisfy
\[
\begin{aligned}
\Hh_{(1,2)}^2&=\Hh_{(1,3)}+\Hh_{(1,2,-2,-1)}-\Hh_{(1,3,-1,-1)},\\
\Hh_{(1,2)}\Hh_{(1,-1)}&=\Hh_{(1,2)}-\Hh_{(1,1,-1,2)}
                          +\Hh_{(1,1,-1,1,1,-1)}.
\end{aligned}
\]
The first equality follows from
\eqref{eq:pretzel-refined-connected-sum}. For the second,
the Pieri formulas of Section~\ref{sec:rankfree-pieri} give
\[
 \Hh_{(1,1,-1,1,1,-1)}-\Hh_{(1,1,-1,2)}
    =(1+qt+aq)a(q+t^{-1}).
\]
By \eqref{eq:normalized-superduality} the factor for superduality
is $(qt)^2$ for each summand of the first identity and $qt$ for
each summand of the second. At $a=-t^2$ these give the granny and
square amplitudes of \cite[p.~19]{AS}.

\subsection{HOMFLY-PT for pretzel knots}
\label{sec:pretzel-homfly-proof}
We now prove that the three-term formula gives the HOMFLY-PT
polynomial of the given pretzel for all integers $i,j,k$.
We first compare the DAHA calculation for $k=0$ with the skein
relation in the middle band. The connected sum identity
\eqref{eq:pretzel-refined-connected-sum} then gives the result
for $j=1$, and \eqref{eq:pretzel-homfly-skein} supplies the
general case. The proof applies also when the signs of both
sequences of exponents are mixed, as they are in
\eqref{eq:signed-recipe} for $i,k\ge0$, $j\ge1$.

\begin{theorem}\label{thm:pretzel-homfly}
For $i,j,k\in\mathbb Z$, set $I=i+k$ and use the
chirality of $K_{i,j,k}=P(2i+1,2j,2k+1)$ defined above.
Then
\[
 \left.\frac{a^2}{t^4}\widetilde{\mathfrak{H}}_{i,j,k}(q,t,a)
 \right|_{q=t=Q^2,\ a=-\mathbbm{a}^2}
 =Q^{2I}\mathbbm{a}^{2(j-I)}
   P_{K_{i,j,k}}(\mathbbm{a},Q-Q^{-1}).
\]
For $k=0$ or $j=1$ we have, with $\pi=\pi(i,j,k)$ of
\eqref{eq:signed-recipe},
\[
 P_{K_{i,j,k}}(\mathbbm{a},Q-Q^{-1})
 =Q^{2\nu(\pi)}\mathbbm{a}^{2(\mu(\pi)-\nu(\pi))}
   \widetilde{\mathfrak{H}}_\pi(Q^2,Q^2,-\mathbbm{a}^2).
\]
For $i=0$ one may exchange the odd bands and use $\pi(k,j,0)$.
\end{theorem}

\proof
We work at $q=t=Q^2$, with $h=-a=\mathbbm{a}^2$ and
$\mathbbm{z}=Q-Q^{-1}$.
For $k=0$ put $\pi=\pi(i,j,0)=(1,i+1,-1,-j)$. We will prove
that $P_{K_{i,j,0}}$ equals
\[
 U_{i,j}^{\rm H}=h^{i+1}
      \widetilde{\mathfrak{H}}_\pi(q,q,-h).
\]
Here $\nu(\pi)=0$ and $\mu(\pi)=i+1$, giving the factor
$h^{i+1}$ in \eqref{eq:general-signed-HOMFLY}. If a power
is zero, we evaluate the indicated product as it stands,
including any initial $X$ or terminal $Y$ powers.

\smallskip\noindent{\bf A recurrence in \mathversion{bold}
{$j$ \text{ for } $k=0$}.}\
Recall the formulas of Section~\ref{sec:action-formulas}.
We use $Z_r=(t\widetilde{Y}_1)(\widetilde{X}_1^r)$ and the
sequences $\mathbf P=(P_r)_{r\ne0}$,
$\Delta\mathbf P=(\Delta P_r)_{r\ne0}$, where
\[
 P_r=(1-t^r)\sum_{s=1}^N\widetilde{\mathbb X}_s^r,\ \
 \Delta P_r=(1-t^r)(q^{-r}-1)\widetilde{X}_1^r.
\]
Braces denote the $gl_N$ evaluation with $h=t^N$. Laurent
polynomial identities holding for all $N$ are identities in
the independent variable $h$. By
\eqref{eq:normalized-power-sums},
\[
 \coin{\widetilde{X}_1}=1,\ \
 \coin{P_r}=1-h^r,\ \
 \coin{P_r+\Delta P_r}=q^{-r}+q^r-1-h^r .
\]
The defining formula \eqref{eq:F-definition} implies
\[
 \sum_{d\ge0}\mathcal F_d^\pm(\mathbf P)\xi^d
   =\exp\left(\sum_{r>0}P_{\pm r}\frac{\xi^r}{r}\right)
\]
for a formal variable $\xi$. Evaluating after replacing each
$P_r$ by $-P_r-\Delta P_r$ gives, for
$C_d^\pm=\coin{\mathcal F_d^\pm(-\mathbf P-\Delta\mathbf P)}$,
\begin{equation}\label{eq:pretzel-homfly-C}
 \sum_{d\ge0} C_d^\pm \xi^d=
 \frac{(1-q\xi)(1-q^{-1}\xi)}{(1-\xi)(1-h^{\pm1}\xi)} .
\end{equation}
At $q=t$, substitute $\mathbf P+\Delta\mathbf P$ for
$\mathbf P$ in \eqref{eq:dual-compensated} and evaluate.
The generating series of the resulting $\mathcal F_j^\pm$ is
the reciprocal of \eqref{eq:pretzel-homfly-C}. Summing also over
the powers of $\widetilde{X}_1$, whose evaluations are $1$, gives
\[
 \sum_{r\ge1}\coin{Z_r}\xi^{r-1}=
 \frac{1-h\xi}{(1-q\xi)(1-q^{-1}\xi)},\ \
 \sum_{d\ge0}\coin{Z_{-d}}\xi^d=
 \frac{h-\xi}{(1-q\xi)(1-q^{-1}\xi)}.
\]
In particular $\coin{Z_0}=h$, $\coin{Z_1}=1$,
and $\coin{Z_2}=q+q^{-1}-h$. These values
and the two series show that, for all $r\in\mathbb Z$,
\begin{equation}\label{eq:pretzel-Z-recurrence}
 \coin{Z_r}-(q+q^{-1})\coin{Z_{r+1}}+\coin{Z_{r+2}}=0.
\end{equation}

For $j\ge0$, apply \eqref{eq:dual-inverse} to
$\widetilde{X}_1^{-j}$, multiply by $\widetilde{X}_1^{i+1}$
and apply $t\widetilde{Y}_1$ by \eqref{eq:universal-operators}.
The factors $t^{-1}$ and $t$ cancel and $-a^{-1}=h^{-1}$
in the inverse formula. Thus
\begin{equation}\label{eq:pretzel-U-positive-j}
 U_{i,j}^{\rm H}=h^i\sum_{\ell=0}^j
                     C_{j-\ell}^-\coin{Z_{i+1-\ell}} .
\end{equation}
For $j=-d<0$ use the formula for the inverse action on
$\widetilde{X}_1^d$ in \eqref{eq:dual-inverse}. We obtain
\begin{equation}\label{eq:pretzel-U-negative-j}
 U_{i,-d}^{\rm H}=h^{i+1}
        \sum_{\ell=1}^d C_{d-\ell}^+\coin{Z_{i+1+\ell}} .
\end{equation}
The exponent $i+1$ can have either sign in both calculations.

By \eqref{eq:pretzel-Z-recurrence}, the product of
$(1-q\xi)(1-q^{-1}\xi)$ and the series
$\sum_{\ell\ge0}\coin{Z_{i+1-\ell}}\xi^\ell$
is $\coin{Z_{i+1}}-\xi\coin{Z_{i+2}}$.
Thus, on multiplying the generating series of
\eqref{eq:pretzel-U-positive-j} by $1-h^{-1}\xi$ and
using \eqref{eq:pretzel-homfly-C}, we obtain
\begin{equation}\label{eq:pretzel-U-recurrence}
 U_{i,j}^{\rm H}-h^{-1}U_{i,j-1}^{\rm H}
       =h^i(\coin{Z_{i+1}}-\coin{Z_{i+2}})\ \ (j\ge1).
\end{equation}
For the negative powers, the product of
$(1-q\xi)(1-q^{-1}\xi)$ and
$\sum_{\ell\ge0}\coin{Z_{i+2+\ell}}\xi^\ell$
is $\coin{Z_{i+2}}-\xi\coin{Z_{i+1}}$.
Multiplying the series $\sum_{d\ge0}U_{i,-d-1}^{\rm H}\xi^d$
by $1-h\xi$, using \eqref{eq:pretzel-U-negative-j} and
\eqref{eq:pretzel-homfly-C}, gives
\[
 h^{i+1}\frac{\coin{Z_{i+2}}-\xi\coin{Z_{i+1}}}{1-\xi}.
\]
Comparing the coefficients for $d\ge1$ proves
\eqref{eq:pretzel-U-recurrence} for $j=-d$ as well.
For $j=0$ the recurrence follows directly from the two
values $U_{i,0}^{\rm H}=h^i\coin{Z_{i+1}}$ and
$U_{i,-1}^{\rm H}=h^{i+1}\coin{Z_{i+2}}$.

\smallskip\noindent{\bf Comparison with the skein relation.}\
The initial value in \eqref{eq:pretzel-U-recurrence} comes
from the two-strand torus knot $T(2,-2i-1)$, the closure of
$\sigma_1^{-(2i+1)}$. Indeed, in the two-strand Hecke algebra
with $g_1-g_1^{-1}=Q-Q^{-1}$, the image of $\sigma_1^{-1}$ is
$\mathbbm{a}g_1^{-1}$ in the skein convention of
Section~\ref{sec:homfly-conjecture} (see the proof of
Theorem~\ref{thm:jm-homfly}). Its eigenvalues are
$\mathbbm{a}Q^{-1}$ and $-\mathbbm{a}Q$.
Consequently the HOMFLY-PT polynomials of these closures,
as a sequence in $i$, have characteristic roots $hq^{-1}$
and $hq$. By \eqref{eq:pretzel-Z-recurrence} these are also
the roots for $h^i\coin{Z_{i+1}}$.
The initial values $1$ and $h(q+q^{-1}-h)$ agree with the
HOMFLY-PT polynomials of the unknot and trefoil
(\eqref{eq:two-strand-examples}).
The recurrence holds in both directions, since the roots
are invertible. We obtain
\begin{equation}\label{eq:pretzel-torus-Z}
 P_{T(2,-2i-1)}=h^i\coin{Z_{i+1}}\ \ (i\in\mathbb Z).
\end{equation}
The skein relation for the negative crossing of the
two-strand braid gives
\[
 \frac{\mathbbm{z}}{\mathbbm{a}}P_{T(2,-2i-2)}
 =P_{T(2,-2i-1)}-h^{-1}P_{T(2,-2i-3)}
 =h^i(\coin{Z_{i+1}}-\coin{Z_{i+2}}).
\]
This is the right-hand side of \eqref{eq:pretzel-U-recurrence}.
For $K_{i,j,0}$ the oriented smoothing of a middle crossing
gives exactly $T(2,-2i-2)$, as in the derivation of
\eqref{eq:pretzel-homfly-skein}. Thus $P_{K_{i,j,0}}$ satisfies
the same recurrence for every integer $j$. Its value at $j=0$
is $P_{T(2,-2i-1)}$, as required. This proves
\begin{equation}\label{eq:pretzel-U-HOMFLY}
 h^{i+1}\widetilde{\mathfrak{H}}_{\pi(i,j,0)}(q,q,-h)
             =P_{K_{i,j,0}} .
\end{equation}

\smallskip\noindent{\bf The case \mathversion{bold}{$j=1$}.}\
We now need the right-hand side of \eqref{eq:stable} for
arbitrary integers $i,k$. For these parameters the expression
it gives is precisely
\[
 q^{i+k+2}(-a/t)^{k+2}
 \widetilde{\mathfrak{H}}_{\pi(i,1,k)}.
\]
Indeed, the action of $qv^{N-1}Y_1^{-1}$ in the proof of
Theorem~\ref{thm:stable} is triangular with diagonal entries
$1,u$. Its power formula with $[k+1]_u$ therefore holds for
every integer $k$. Also, \eqref{eq:gl-two-evaluation} applies
to Laurent powers for every $i$. For negative $i$ or $k$ we
use the displayed factor as it stands, without applying the
normalization of Theorem~\ref{thm:general-duality}(ii).

The subtraction giving \eqref{eq:pretzel-refined-connected-sum}
therefore holds for all integers $i,k$ with these factors
and $S_{i+1}=1+q(t+a)[i]_{qt}$. For $q=t=Q^2$ and $a=-h$,
$S_{i+1}=q^i\coin{Z_{i+1}}$ by \eqref{eq:pretzel-Z-recurrence}
and the values for $i=0,1$. Consequently
$S_{i+1}=q^ih^{-i}P_{T(2,-2i-1)}$ by \eqref{eq:pretzel-torus-Z}.
The displayed expression for $(i,k)=(I,0)$ becomes
$q^Ih^{1-I}P_{K_{I,1,0}}$ by \eqref{eq:pretzel-U-HOMFLY}.
Using \eqref{eq:pretzel-refined-connected-sum} with $I=i+k$
now gives
\[
 \begin{aligned}
 q^ih^{k+2}\widetilde{\mathfrak{H}}_{\pi(i,1,k)}(q,q,-h)
 &=q^Ih^{1-I}P_{K_{I,1,0}}\\
 &\ \ +q^Ih^{-I}
  \bigl(P_{T(2,-2i-1)}P_{T(2,-2k-1)}
                   -P_{T(2,-2I-1)}\bigr)\\
 &=q^Ih^{1-I}P_{K_{i,1,k}}.
 \end{aligned}
\]
The last equality follows from \eqref{eq:pretzel-homfly-skein}
at $j=1$, since at $j=0$ the two odd bands give the connected
sum. Dividing by $q^Ih^{1-I}$ gives
\begin{equation}\label{eq:pretzel-V-HOMFLY}
 q^{-k}h^{i+2k+1}
  \widetilde{\mathfrak{H}}_{\pi(i,1,k)}(q,q,-h)=P_{K_{i,1,k}}.
\end{equation}

\smallskip\noindent{\bf The three terms.}\
By \eqref{eq:pretzel-U-HOMFLY} and \eqref{eq:pretzel-V-HOMFLY},
the three terms of $(a^2/t^4)\widetilde{\mathfrak{H}}_{i,j,k}$
in \eqref{eq:three-lift} give, at $q=t=Q^2$, $a=-h$,
\[
 q^Ih^{j-I}\left(
    P_{K_{I,j,0}}+h^{1-j}(P_{K_{i,1,k}}-P_{K_{I,1,0}})
             \right).
\]
By \eqref{eq:pretzel-homfly-skein},
$D_j^{\rm H}=h^{1-j}D_1^{\rm H}$, so the expression in parentheses
equals $P_{K_{i,j,k}}$. Finally, specializing $a=-t^2$ and
then $t=1$ in \eqref{eq:three-lift} gives
$F(i,j,k)|_{t=1}=q^j$ by \eqref{eq:ASnorm}.
Thus the $\gcd$ of the coefficients of the integral Laurent
polynomial $\widetilde{\mathfrak{H}}_{i,j,k}$ is $1$.
\sq

\smallskip\noindent{\bf Two presentations of \mathversion{bold}{$4_1$}.}\
Away from $q=t$, even the standard normalization of
\eqref{eq:three-lift} depends on the pretzel presentation.
Indeed, $P(1,2,1)$ and $P(-1,-2,-1)$ are mirrors, and $4_1$
is amphicheiral. For $(i,j,k)=(0,1,0)$ two terms cancel.
For $(-1,-1,-1)$ the three words reduce to
$YX^{-1}Y^{-1}X$, $YX^{-1}$ and $YX^{-1}Y^{-1}X^{-1}$.
The Pieri formulas give, in this order,
\[
\begin{aligned}
 \widetilde{\mathfrak{H}}_{\pi_0}&=-aq/t,\\
 \widetilde{\mathfrak{H}}_{\pi_1}&=-aq/t-a/t^2-1/t,\\
 \widetilde{\mathfrak{H}}_{\pi_2}&=q-1+t^{-1}
     +(1-t-q^{-1})/a-t/(qa^2).
\end{aligned}
\]
Substitution in \eqref{eq:three-lift} and the normalization
preceding Theorem~\ref{thm:general-duality} give
\[
\begin{aligned}
 (a^2/t^4)\widetilde{\mathfrak{H}}_{0,1,0}
       &=1+a(q+t^{-1}-qt^{-1})+qa^2/t,\\
 (qa^2/t^3)\widetilde{\mathfrak{H}}_{-1,-1,-1}
       &=1+a(q+t^{-1}-1)+qa^2/t.
\end{aligned}
\]
These are $\Hh_{4_1}$ and $\Hh_{\pi_{\rm mir}}$ from
Section~\ref{sec:AS}. Their difference is $a(1-q/t)$.
Whether a single signed word suffices for each pretzel
presentation remains open.

\smallskip\noindent{\bf The two words for twist knots.}\
For $\pi(r)=(r,1,-1,-1)$ and $(1,1,-1,-r)$, $r\ge0$, the
pairs $(\nu,\mu)$ are $(r-1,1)$ and $(0,1)$, respectively.
By \eqref{eq:phi-coinvariant}, \eqref{eq:rank-normalization}
and Theorem~\ref{thm:twist}, the right-hand side of
\eqref{eq:general-signed-HOMFLY} for either word is
$h^{-r}\Hh_{\pi(r)}(q,q,-h)$. Thus both words give
$P_{P(1,2r,1)}$ by Theorem~\ref{thm:pretzel-homfly}.
The equality of their superpolynomials for every column
was proved in Section~\ref{sec:AS}.

\subsection{Pretzels with odd twist parameters}
\label{sec:all-odd-pretzels}
Theorem~\ref{thm:pretzel-homfly} concerns one even and two
odd parameters. We give nine examples with all three parameters
odd. In each case an elliptic path gives the pretzel itself.
A unit band reduces the Montesinos presentation to two rational
tangles, so these are two-bridge knots. They belong to the
construction of \cite[Sec.~6]{AS} on a Heegaard surface of
genus two, though \cite[Eq.~(59)]{AS} uses different parities.

As in Section~\ref{sec:pretzel-skein-correction}, we draw a
positive parameter as negative half-twists of a vertical band.
Here the strands of every band have opposite orientations,
so positive parameters give positive oriented crossings.
The words are
\begin{equation}\label{eq:all-odd-words}
\begin{aligned}
 P(1,3,3)&:\ \ YXYX^{-1}Y^{-1}XYX^{-1},\\
 P(-3,-1,-2k-1)&:\ \ YXY^{-1}X^{-1}YXY^{-1}X^{k+1}
                         \ \ (1\le k\le8).
\end{aligned}
\end{equation}
The signed sequences, in the same order, are
\[
 \pi=(1,1,1,-1,-1,1,1,-1),
 \ \ \pi_k=(1,1,-1,-1,1,1,-1,k+1).
\]
Both sequences of $X$-powers and $Y$-powers in each word
have mixed signs. Hence these examples are outside
Theorems~\ref{thm:jm-homfly} and \ref{thm:one-sign}.

For the elliptic paths we follow
Section~\ref{sec:path-to-knot}, writing the last $X$ separately
and appending $Y$. For the first word this replaces the final
$X^{-1}$ by $X^{-2}XY$. In all nine cases translate by
$(13/41,17/47)$. To give the offsets concisely, let $d$ be the
number of intermediate vertices, $10$ for the first word and
$k+8$ for the others. Use the list
\[
\begin{gathered}
 69,292,434,411,392,33,131,61,254,390,231,242,334,195,404,108,\\
 49,250,15,458,428,200,222,312,391,393,2,357,229,137,370,411 .
\end{gathered}
\]
Sort the first $d$ entries and the next $d$ entries separately
in increasing order and divide by $10000$ to obtain
$(\alpha_r)$ and $(\beta_r)$, respectively.

The first planar diagram reduces from $98$ crossings to the
seven-crossing diagram of $P(1,3,3)$ by $13$, $39$ and $56$
Reidemeister moves of types I, II and III, respectively.
All seven crossings are positive. In the other eight cases
the diagrams reduce from $62+18k$ crossings to $2k+5$ negative
crossings by Reidemeister moves and sliding an arc passing
entirely over or entirely under the remaining diagram.
In each case the cyclic list of crossings, with their signs
and over- and underpasses, agrees with that of the indicated
pretzel diagram up to relabeling. This identifies the knots
and their choices of mirror independently of the polynomial
comparison.

For the comparison, compute the left sides below by the
Pieri formulas and the right sides by the skein relation on
the pretzel diagrams. In \eqref{eq:general-signed-HOMFLY},
$(\nu,\mu)=(2,-2)$ for $\pi$ and $(0,2)$ for $\pi_k$.
For $q=t=Q^2$, $a=-\mathbbm{a}^2$, $\mathbbm{z}=Q-Q^{-1}$,
the results are
\[
\begin{aligned}
 Q^4\mathbbm{a}^{-8}\widetilde{\mathfrak{H}}_\pi(q,q,a)
 &=P_{P(1,3,3)}(\mathbbm{a},\mathbbm{z}),\\
 \mathbbm{a}^{4}\widetilde{\mathfrak{H}}_{\pi_k}(q,q,a)
 &=P_{P(-3,-1,-(2k+1))}(\mathbbm{a},\mathbbm{z})
         \ \ (1\le k\le8).
\end{aligned}
\]
The equalities hold in $\mathbb Z[q^{\pm1},a^{\pm1}]$.
Section~\ref{sec:double-torus} gives the first polynomial
explicitly for $7_4$. The identification of the knots in
the second line is limited to $1\le k\le8$.

\subsection{Colored twist family}\label{sec:twist-columns}
For the twist knots $P(1,2r,1)$ we extend the formula of
Theorem~\ref{thm:twist} to every column $(1^m)$. Transposing
the columns gives formulas for the rows $(m)$. For the row
$(2)$ we then compare the specialization at $a=-t^2$ with the
refined Jones amplitudes of \cite{AS}.

Recall from Section~\ref{sec:stabfund} that $\vph$ exchanges
the two words $YXY^{-1}X^{-r}$ and $Y^rXY^{-1}X^{-1}$.
By \eqref{eq:phi-coinvariant} their coinvariants agree for
every column if we use $X_m,Y_m$ in both. We take
\[
 \pi(r)=(r,1,-1,-1),\ \ \tW_{\pi(r)}=Y^rXY^{-1}X^{-1},
 \ \ r\ge0,
\]
omitting $Y^0$ for $r=0$. The advantage of this word is that
$r$ occurs only in the power of $Y_m$ on the left. We will
calculate its action on a space of dimension $m+1$, generalizing
the two-dimensional space for $m=1$ in the proof of
Theorem~\ref{thm:twist}. This gives a recurrence in $r$.
For $m=1$ the comparison with \cite{AS} is given by
\eqref{eq:twist}. For $m>1$ our calculation concerns the DAHA
coinvariants.

Use the $gl_N$ polynomial representation of
Section~\ref{sec:polynomial-representation}, with
$\widetilde{Y}_m=t^{m(N-m)/2}Y_m$ as in \eqref{eq:tilde-XY}.
Put $M=N-m$, $h=t^M$ and
\[
 p_j=\prod_{k=1}^j(1-t^k),\ \ \
 \gbinom{b}{j}_t=\frac{p_b}{p_jp_{b-j}}\ (0\le j\le b).
\]
Here $p_0=1$ and $\gbinom{b}{j}_t$ is the
{\sf\em Gaussian binomial coefficient}, a polynomial in $t$,
taken to be zero for $j<0$ or $j>b$.
First suppose $N\ge2m$. For $0\le j\le m$ put
\begin{equation}\label{eq:twist-basis}
 F_j=p_j\left(\sum_{1\le k_1<\cdots<k_j\le m}
             \mathbb X_{k_1}\cdots\mathbb X_{k_j}\right)
       \left(\sum_{m<k_1<\cdots<k_j\le N}
             \mathbb X_{k_1}^{-1}\cdots\mathbb X_{k_j}^{-1}\right),
\end{equation}
where $F_0=1$. The monomials in different $F_j$ are distinct,
and $N\ge2m$ ensures that each sum is nonempty. This is the
only reason for the restriction on $N$.

To pass from $h=t^{N-m}$ to $h=-a/t^m$ we also use
$F_0,\ldots,F_m$ as a basis over $\mathbb Q(q,t,h)$, with
$h$ independent. The action of $\widetilde{Y}_m$ and the
evaluation on this basis are defined by \eqref{eq:3mat} and
\eqref{eq:twist-eval} below. We will prove these formulas for
the Laurent polynomials \eqref{eq:twist-basis} at $h=t^{N-m}$
and then use Theorem~\ref{thm:general-duality}(i).

\begin{theorem}\label{thm:exttw}
For integers $N\ge m\ge1$ and $r\ge0$ we have
\[
 \Hh_{\pi(r)}(q,t,-t^N)[m]
 =q^{m(r+1)}t^{(r+3)m(N-m)/2}\coin{\tW_{\pi(r)}[m]}_{gl_N}.
\]
For independent $a$ the formula is
\begin{equation}\label{eq:exttw}
 \Hh_{\pi(r)}(q,t,a)[m]
 =\left.h^m\coin{(q^m\widetilde{Y}_m)^r\Bigl(\sum_{j=0}^m F_j\Bigr)}
   \right|_{h=-a/t^m},
\end{equation}
where
\begin{align}
 \widetilde{Y}_m(F_j)&=
 \sum_{k=0}^j q^{-k}h^{m-j}t^{-j(m-j)}
 \gbinom{m-k}{j-k}_t
 \prod_{s=k}^{j-1}(1-ht^{-s})
 \prod_{s=k+1}^j(1-t^s)\,F_k,\label{eq:3mat}\\
 \coin{F_j}&=h^{-j}t^{-j(m-j)}\gbinom{m}{j}_t
                 \prod_{s=0}^{j-1}(1-ht^{-s}).
 \label{eq:twist-eval}
\end{align}
Empty products equal $1$. The polynomial \eqref{eq:exttw}
belongs to $\mathbb Z[q,t^{-1},a]$ and its coefficient of
$a^0$ is $1$. As a function of $r$ it has initial value $1$
at $r=0$ and satisfies the linear recurrence of order $m+1$
with characteristic roots
\[
 q^{m-j}h^{m-j}t^{-j(m-j)}\ (0\le j\le m),\ \ h=-a/t^m .
\]
At $t=1$ it is the $m$th power of the uncolored polynomial
\begin{equation}\label{eq:twist-t-one}
 \Hh_{\pi(r)}(q,1,a)[m]
 =\bigl(1+a+q^r(-a)^{r+1}\bigr)^m.
\end{equation}
\end{theorem}

\proof
Take $N\ge2m$. We first calculate the polynomial to which
$Y_m^r$ is applied and then the action of $\widetilde{Y}_m$.
Both calculations use the product of $mM$ Hecke operators in
\eqref{eq:gl-Y}. Replacing these by simple reflections gives
the permutation interchanging the first $m$ and last $M$
positions, preserving the order within each block.

Label the first block by $u=1,\ldots,m$ and the second by
$w=1,\ldots,M$ in their original orders. Follow these labels
under the permutation. Each $u$ crosses each $w$ once, so
the pairs $(u,w)$ form an array of $m$ rows and $M$ columns.
For $Y_m$ the crossings occur in decreasing order of $u$ and,
for each $u$, in increasing order of $w$, since the factors in
\eqref{eq:gl-Y} act from right to left. For $Y_m^{-1}$ the
order is reversed. At a crossing we list the two exponents
from left to right. The labels always exchange places, even
in a term where the exponents do not.

\smallskip\noindent{\bf The action of \mathversion{bold}{$Y_m^{-1}$}.}\
We claim that
\begin{equation}\label{eq:invshuffle}
 (X_mY_m^{-1}X_m^{-1})(1)
 =q^{-m}t^{-mM/2}\sum_{j=0}^mF_j.
\end{equation}
Indeed, $\varpi^{-m}$ takes the $m$ exponents $-1$ of
$X_m^{-1}$ to the last $m$ positions and contributes $q^{-m}$.
Thus each row starts with exponent $-1$ and each column with
exponent $0$. The column is to the left of the row at each
crossing. Writing $1$ for exponent $-1$ and $0$ for exponent
$0$, we have by \eqref{eq:gl-hecke} for $vT_s^{-1}$
\[
 01\mapsto10+(1-t)01,\ \ \ 10\mapsto t\,01,
\]
with equal pairs unchanged. In the term $(1-t)01$ the $1$
passes from the row to the column. In every other term both
labels keep their exponents. Consequently a row can give up
its $1$ only once, and a column can receive a $1$ only once.
A term with $j$ such transfers is specified by $j$ rows, $j$
columns and a bijection between them. Conversely every such
choice occurs. At each chosen pair both labels still have their
initial exponents since neither has been used earlier.

A factor $t$ occurs in the case $10$, when the column has
already received a $1$ and the row has already given up its
$1$. For two transfers $(u_1,w_1),(u_2,w_2)$ with $u_1<u_2$,
this happens at $(u_2,w_1)$ precisely when $w_1<w_2$.
Thus the number of factors $t$ is the inversion number of the
bijection in the reversed column order. For fixed sets of rows
and columns we sum over the bijections. Inserting the $k$th
element in a permutation of $k-1$ elements adds from $0$ to
$k-1$ inversions, giving
\[
 (1-t)^j\prod_{k=1}^j(1+t+\cdots+t^{k-1})=p_j.
\]
Multiplication by $X_m$ changes the exponents on the chosen
rows to $1$ and those on the other rows to $0$. The chosen
columns have exponent $-1$. These are exactly the monomials
in $F_j$, with the coefficient $p_j$ just found. Finally
$T_s^{-1}=v^{-1}(vT_s^{-1})$ gives the factor $t^{-mM/2}$
in \eqref{eq:invshuffle}.

\smallskip\noindent{\bf The action of \mathversion{bold}
{$\widetilde{Y}_m$}.}\
Since $\widetilde{Y}_m=t^{mM/2}Y_m$ we now use $vT_s$ at each
crossing. In a monomial of $F_j/p_j$, exactly $j$ rows have
exponent $1$ and $j$ columns have exponent $-1$. All the other
exponents are zero. At a crossing the row is on the left.
By \eqref{eq:gl-hecke} the four possible pairs transform as
\[
 \begin{aligned}
 (1,0)&\mapsto(0,1),& (0,-1)&\mapsto(-1,0),\\
 (1,-1)&\mapsto(-1,1)+(1-t)(0,0),&
 (0,0)&\mapsto t(0,0).
 \end{aligned}
\]
The only change to the exponents along the labels is the
cancellation of $1$ with $-1$ in the term $(1-t)(0,0)$.
After all crossings $\varpi^m$ returns the rows to the first
block and supplies $q^{-k}$ if $k$ positive exponents remain.

Fix the $k$ rows and $k$ columns with nonzero final exponents.
Their crossings have coefficient $1$, so omit them from the
array. To obtain this monomial we must choose $j-k$ rows and
$j-k$ columns for cancellations and a bijection between them.
Every such choice occurs once since neither label at a chosen
pair has been used in an earlier cancellation. The cancellations
give the factor $(1-t)^{j-k}$. It remains to count crossings
where both exponents are zero.

The originally zero rows and columns contribute
$t^{(m-j)(M-j)}$. A row after cancellation contributes $t$
for each originally zero column still to be crossed. Similarly
a column after cancellation contributes $t$ for each originally
zero row still to be crossed. These counts depend only on the
two chosen sets. In increasing column order, count each pair
of a chosen column followed by an originally zero column.
For rows use decreasing order. The sums of weights over choices
of the rows and columns are therefore
$\gbinom{m-k}{j-k}_t$ and $\gbinom{M-k}{j-k}_t$.
Indeed, marking the chosen positions by $1$ and the others
by $0$, the exponent counts inversions. For $d$ positions
and $b$ ones, separating the words according to the last
entry gives the recurrence
\[
 \gbinom{d}{b}_t=t^b\gbinom{d-1}{b}_t+\gbinom{d-1}{b-1}_t .
\]

Finally, for canceled pairs $(u_1,w_1),(u_2,w_2)$ with
$u_1>u_2$, the crossing of row $u_2$ and column $w_1$
contributes $t$ exactly when $w_2<w_1$, since both exponents
are then already zero. These are the inversions of the
bijection in the crossing orders. The sum of their weights
over bijections is $\prod_{s=1}^{j-k}(1+t+\cdots+t^{s-1})$.
There are no other crossings of two zero exponents.
The coefficient before restoring the factors $p_j$ is thus
\[
 q^{-k}t^{(m-j)(M-j)}
 \gbinom{m-k}{j-k}_t\gbinom{M-k}{j-k}_t p_{j-k}.
\]
We have $\gbinom{M-k}{j-k}_t p_{j-k}
=\prod_{s=k}^{j-1}(1-ht^{-s})$ and
$t^{(m-j)(M-j)}=h^{m-j}t^{-j(m-j)}$.
Multiplying by $p_j/p_k$ now gives the coefficient of $F_k$
in \eqref{eq:3mat}. Thus $\widetilde{Y}_m$ preserves the span
of the $F_j$.

\smallskip\noindent{\bf Evaluation.}\
Since $F_j$ has total degree zero, we can evaluate it at
$\mathbb X_s=t^{s-1}$ by \eqref{eq:gl-evaluation}. Let $e_j$
be the elementary symmetric polynomial of degree $j$. Using
$e_j(1,t,\ldots,t^{d-1})=t^{j(j-1)/2}\gbinom{d}{j}_t$
for the two sums in \eqref{eq:twist-basis}, we obtain
\[
 \coin{F_j}
 =p_jt^{j(j-1)-(N-1)j}\gbinom{m}{j}_t\gbinom{M}{j}_t .
\]
Here the inverse variables in the second sum run from
$t^{1-N}$ to $t^{-m}$. Since
$p_j\gbinom{M}{j}_t=\prod_{s=0}^{j-1}(1-ht^{-s})$,
this proves \eqref{eq:twist-eval}.

\smallskip\noindent{\bf The normalization.}\
Substituting \eqref{eq:invshuffle} and
$Y_m^r=t^{-rmM/2}\widetilde{Y}_m^r$ in the coinvariant gives
\[
 q^{m(r+1)}t^{(r+3)mM/2}\coin{\tW_{\pi(r)}[m]}_{gl_N}
 =h^m\coin{(q^m\widetilde{Y}_m)^r\Bigl(\sum_{j=0}^m F_j\Bigr)}.
\]
Since $\nu(\pi(r))+\deg_X(\pi(r))=r-1$,
\eqref{eq:rank-normalization} and
Theorem~\ref{thm:general-duality}(i) identify the left side
for every $N\ge m$ with the value at $a=-t^N$ of
\[
 q^{m(r+1)}(-a/t^m)^{2m}
 \widetilde{\mathfrak{H}}_{\pi(r)}(q,t,a)[m].
\]
On the right the entries of $q^m\widetilde{Y}_m$ in
\eqref{eq:3mat} are polynomials in $q,h$ over
$\mathbb Z[t^{\pm1}]$, and $h^m$ cancels all negative powers
of $h$ in \eqref{eq:twist-eval}. Thus both expressions are
Laurent polynomials after setting $h=-a/t^m$. Since they agree
at $a=-t^N$ for all $N\ge2m$, they coincide for independent
$a$, hence also for $m\le N<2m$.

To verify the normalization in Theorem~\ref{thm:general-duality}(ii),
set $h=0$ after multiplication by $h^m$. Only the evaluation of
$F_m$ contributes, with value $1$. The coefficient of $F_m$ in
$(q^m\widetilde{Y}_m)^r(\sum_j F_j)$ is $1$ by triangularity
and the last diagonal entry in \eqref{eq:3mat}. Thus the
coefficient of $a^0$ is $1$. Since all $q$- and $a$-degrees
are nonnegative, this proves \eqref{eq:exttw}. In particular,
at $N=m$ we have $h=1$ and
$\Hh_{\pi(r)}(q,t,-t^m)[m]=q^{mr}$ by $\mu(\pi(r))=1$.

For the passage to rows we also need a bound on the $t$-degrees.
After $h=-a/t^m$, the largest $t$-degree of
$h^m\coin{F_k}$ is $-m(m-k)$. Using
$\deg_t\gbinom{b}{j}_t=j(b-j)$, the largest $t$-degree
of the coefficient of $F_k$ in $q^m\widetilde{Y}_m(F_j)$
is at most
\[
 -(m+k)(m-j)+\sum_{s=k+1}^j s
 \ \le\sum_{s=k+1}^j s.
\]
In successive applications the index can only decrease.
For terms ending at $F_k$ the sum of these upper bounds is at
most $\sum_{s=k+1}^m s\le m(m-k)$. Thus there are no positive
$t$-degrees after evaluation. In particular the polynomial
obtained by $(q,t)\mapsto(t^{-1},q^{-1})$ also satisfies
the normalization in Theorem~\ref{thm:general-duality}(ii).

\smallskip\noindent{\bf The recurrence.}\
For $r=0$, using \eqref{eq:twist-eval} and
$\gbinom{m}{j}_{t^{-1}}=t^{-j(m-j)}\gbinom{m}{j}_t$,
the equality $\Hh_{\pi(0)}[m]=1$ reduces to
\[
 \sum_{j=0}^m\gbinom{m}{j}_t
 h^{m-j}t^{-j(m-j)}\prod_{s=0}^{j-1}(1-ht^{-s})=1.
\]
Indeed, substitute
$\gbinom{m}{j}_{t^{-1}}=t^{-j}\gbinom{m-1}{j}_{t^{-1}}
+\gbinom{m-1}{j-1}_{t^{-1}}$ and combine the two contributions
with factors $ht^{-j}$ and $1-ht^{-j}$. The sum for $m$
reduces to that for $m-1$, with value $1$ for $m=0$.
By the Cayley--Hamilton theorem, the characteristic polynomial
of $q^m\widetilde{Y}_m$ gives the recurrence. Its roots are
the diagonal entries in \eqref{eq:3mat} multiplied by $q^m$.

Finally set $t=1$ with $h$ independent. The off-diagonal
coefficients vanish and \eqref{eq:twist-eval} gives the
binomial sum
\[
 \sum_{j=0}^m\binom mj(1-h)^jh^{(m-j)(r+1)}q^{r(m-j)}
 =(1-h+q^rh^{r+1})^m.
\]
This proves \eqref{eq:twist-t-one}.
\sq

For $m=1$ this gives Theorem~\ref{thm:twist}. For $m=2$ the
three roots are $1,qh/t,q^2h^2$. Taking $r=1$ in
\eqref{eq:exttw} gives \eqref{eq:omega2} for $4_1$,
with $h=-a/t^2$. In particular,
$\Hh_{4_1}(q,t,-t^2)[2]=q^2$ since $\omega_2$ is the
determinant weight of $gl_2$.

\subsection{The case of rows}
\label{sec:color-as}
We first complete the calculation for $4_1$ in
Theorem~\ref{thm:comm}. Recall the definition of the row
polynomials in Section~\ref{sec:homfly-conjecture}. For the
twist knots the degree bounds just proved and the coefficient
$1$ of $a^0$ give
\[
 \Hh_{\pi(r)}(q,t,a)[m\omega_1]
 =\Hh_{\pi(r)}(t^{-1},q^{-1},a)[m]
\]
without any further factor. Here $a$ is fixed when we
interchange $q$ and $t^{-1}$. Thus for $m=2$ the variable
$h=-a/t^2$ in \eqref{eq:omega2} becomes $-aq^2$. It equals
$q^2t^2$ when we subsequently set $a=-t^2$. Substitution
in \eqref{eq:omega2} gives the formula for the row $(2)$
following Theorem~\ref{thm:comm}, and at $a=-t^2$ gives
\begin{equation}\label{eq:symjones}
\begin{aligned}
 \Hh_{4_1}(q,t,-t^2)[2\omega_1]={}&1-t+(t^2-t)q\\
 &+(t^3-2t^2+t)q^2\\
 &+(-t^4+2t^3-2t^2+t)q^3+q^4t^2\\
 &+(-t^5+2t^4-t^3)q^5+(t^6-t^5)q^6 .
\end{aligned}
\end{equation}
For comparison, setting $q=t=Q^2$, $a=-\mathbbm{a}^2$ in the
three-variable polynomial for this row and multiplying by
$Q^{-4}\mathbbm{a}^{-4}$ gives the reduced HOMFLY-PT polynomial
of $4_1$ by \eqref{eq:homfly-four-symmetric} below. We now ask whether
the specialization at $a=-t^2$ for all $r\ge0$ agrees with
the refined Jones amplitudes of \cite{AS}. For the row $(2)$
this is conjectural. We give the precise comparison and two
exact examples.

\smallskip\noindent{\bf The operators of \cite{AS}.}\
We recall the matrices associated in \cite{AS} with a Heegaard
surface of genus two. For level $K\ge2$ and real $\beta>0$ put
\[
 q=\exp\left(\frac{2\pi\mathrm{i}}{K+2\beta}\right),\ \ \
 t=\exp\left(\frac{2\pi\mathrm{i}\beta}{K+2\beta}\right).
\]
Thus $q^K t^2=1$. We use the same exponentials for fractional
powers. The basis vectors $|j_1,j_2,j_3\rangle$ are indexed by
triples of integers between $0$ and $K$ satisfying the triangle
inequalities, with $j_1+j_2+j_3$ even and at most $2K$.
Such triples are called {\sf\em admissible}. We write $000$
for $|0,0,0\rangle$.

All equation numbers in the following definitions refer
to \cite{AS}. The $A_1$ Macdonald polynomials, their
norms $g_j$ and dimensions, and the normalized Macdonald
matrix $S$ (with $S^2=1$) are as in Eqs.~(22)--(25).
Equation~(32) defines the deformed $6j$-square by a linear
system on the labels of the six edges of a tetrahedron. The
array is invariant under the symmetries of the tetrahedron
and vanishes unless the four triples in the $6j$-symbol are
admissible. It is fixed by $S^{\otimes6}\mathcal P$, where
$\mathcal P$ exchanges opposite edges. We set its all-zero
entry equal to $1$.

Equations (27)--(29) give the five matrices for Dehn twists
in terms of the deformed $6j$-square. We denote them by
$\mathcal A_1,\mathcal A_2,\mathcal A_3,\mathcal B_1,\mathcal B_2$.
That these matrices satisfy the mapping class group relations
up to scalars is Conjecture~I of \cite{AS}. Our comparison
uses only the matrix formulas. Let $O_j^{(2)}$ be the operator
for the unknot of the second type in Eq.~(49), corresponding
to the row $(j)$. The Macdonald polynomial formula for these
operators in Section~7, Eq.~(66), gives in particular
(Eq.~(64))
\[
 O_2^{(2)}=(O_1^{(2)})^2-
           \frac{(1-q)(1+t)}{1-qt}\,1 ,
\]
where $1$ denotes the identity operator. For the gluing and the
twists of the knot we use the matrices
\[
 I=\mathcal A_1\mathcal B_1\mathcal A_2\mathcal B_2\mathcal A_3,\ \ \
 \mathcal U_r=\mathcal A_2^r\mathcal B_2^{-1}\mathcal A_3
   \mathcal B_1^{-1}\mathcal A_1.
\]
The normalized matrix coefficient for $P(1,2r,1)$ is
\[
 R_r^{\rm mat}[j\omega_1]
 =\frac{(I \mathcal U_r O_j^{(2)}\mathcal U_r^{-1})_{000,000}}
        {(I \mathcal U_0 O_j^{(2)}\mathcal U_0^{-1})_{000,000}}
 \ \ (j=1,2).
\]
We consider parameters for which the matrices are defined and
the denominator is nonzero.

\smallskip\noindent{\bf Comparison for the two-row.}\
To compare the matrix formulas with the pretzel polynomials
of \cite{AS} we must account for the choice of mirror.
Write $^\ast$ for simultaneous inversion of $q,t$, which is
complex conjugation at the above parameters. For $j=1$, $r=1$
the two examples below give
$(qt)^r\bigl(R_r^{\rm mat}[\omega_1]\bigr)^\ast=F(0,r,0)$,
where $F$ is defined in Theorem~\ref{thm:words}.
For $j=2$ we conjecture that
\begin{equation}\label{eq:test}
 q^{4r}t^{2r}\bigl(R_r^{\rm mat}[2\omega_1]\bigr)^\ast
 =\Hh_{\pi(r)}(t^{-1},q^{-1},-t^2)[2]\ \ (r\ge0).
\end{equation}
Here $[2]$ denotes the column $(1,1)$ and the substitution
gives the row $(2)$. For $r=1$ this is \eqref{eq:symjones}.
For independent $q,t$, the comparison would require an
extension of the amplitudes of \cite{AS} to such parameters.
In this case $^\ast$ would still invert $q,t$.

The factor $q^{4r}t^{2r}$ in \eqref{eq:test} is suggested by
the recurrence. For $m=2$, the three roots in
Theorem~\ref{thm:exttw} become, after transposition and the
substitution $a=-t^2$,
\[
 1,\ \ q^3t,\ \ q^4t^2 .
\]
These are $q^{4}t^2q^{-s^2/4}t^{-s/2}$ for $s=4,2,0$,
where $q^{-s^2/4}t^{-s/2}$ is the twist eigenvalue in
\cite[Eq.~(23)]{AS}. At level $K$, the allowed
intermediate labels for two factors corresponding to the row $(2)$
are even $s$, $0\le s\le\min(4,2K-4)$, by the admissibility
conditions above. For $K\ge4$ all three labels occur.
For $K=2,3$ the set is smaller. This comparison of eigenvalues
alone does not give the recurrence for the matrix coefficient
in \eqref{eq:test}. If its left-hand side satisfies the same
recurrence as its right-hand side, it will suffice to check
$r=1,2$, since both sides equal $1$ at $r=0$. This argument
also applies if two of the roots coincide.

\smallskip\noindent{\bf Two exact specializations.}\
We verify \eqref{eq:test} for $r=1$ at two finite levels
using exact arithmetic in cyclotomic fields.
For $(K,\beta)=(3,2),(4,2)$, the fields are
$\mathbb Q(\zeta_{28})$ and $\mathbb Q(\zeta_{32})$, respectively,
where $\zeta_d=\exp(2\pi\mathrm{i}/d)$.
They contain $q^{1/4}$ as required by the matrix formulas.
The fixed-point equations on the tetrahedral orbits of
admissible edge labelings, with the all-zero entry equal to
$1$, have a unique solution in each case. The solutions
satisfy all the fixed-point equations, including those for
inadmissible labelings, and Eqs.~(35), (64) of \cite{AS}.

In each case we obtain \eqref{eq:test} for $r=1$.
For $K=3$, the factor $q^4t^2=q$ differs from $1$.
Here the row $(2)$ corresponds to the row $(1)$ under
$j\mapsto K-j$. Using $q^7=1$, $t=q^2$, we obtain
\[
 R_1^{\rm mat}[\omega_1]=R_1^{\rm mat}[2\omega_1]
 =1-q+2q^3-q^5 .
\]
At $K=4$, $\beta=2$ we obtain
\[
 R_1^{\rm mat}[\omega_1]=-\sqrt2+\mathrm{i},\ \ \
 R_1^{\rm mat}[2\omega_1]=1-\sqrt2+\mathrm{i}(\sqrt2-2).
\]
Here $q^4t^2=1$, and substitution in \eqref{eq:symjones}
gives $1-\sqrt2+\mathrm{i}(2-\sqrt2)$.
These calculations compare the two polynomials at $q\ne t$.
At level $3$ the intermediate label $4$ is excluded, and at
the level-$4$ parameters two of the three roots coincide.
Thus neither calculation determines the coefficients of all
three powers of the twist eigenvalues for general parameters.
Numerical comparisons for $r=1,2,3$ at levels $4,5,6$ also
support \eqref{eq:test}. The identity remains conjectural for
general $r$ and level $K$.

\section{HOMFLY-PT and isotopy invariance}
The HOMFLY-PT specialization leaves two questions open.
When do our superpolynomials coincide with the reduced
Khovanov--Rozansky (KhR) polynomials? When do two signed
words giving isotopic knots have the same superpolynomial?
We give examples of both coincidence and noncoincidence.
For Coxeter knots associated with Young diagrams with two columns,
we prove that equality of the uncolored superpolynomials is
equivalent to isotopy of the knots
(Theorem~\ref{thm:positive-isotopy}).

\subsection{Two examples with mixed signs}
\label{sec:signed-tunnel-two}
We first illustrate a limitation of the HOMFLY-PT comparison.
The following two words have both signs among the $X$-powers
and among the $Y$-powers. Thus neither is covered by the signed
Coxeter construction of Theorem~\ref{thm:one-sign}.
Their specializations in \eqref{eq:general-signed-HOMFLY}
give the reduced HOMFLY-PT polynomials of $10_{103}$ and $10_{62}$,
two knots of tunnel number two \cite[Theorem~2.6]{MSY}.
The first polynomial is also that of a knot of tunnel number one.
Thus the first specialization cannot distinguish two
tabulated knots with different tunnel numbers. In particular
we cannot infer that the elliptic path gives a knot of tunnel
number two.
Let
\[
\begin{aligned}
 \pi'_1&=(1,1,-1,1,1,1,-1,1,1,-1),\\
 \pi'_2&=(1,2,-1,-1,1,2,1,-2).
\end{aligned}
\]
Then
\begin{equation}\label{eq:signed-t2-words}
\begin{aligned}
 \tW_{\pi'_1}&=(YXY^{-1}X)^2YX^{-1},\\
 \tW_{\pi'_2}&=YX^2Y^{-1}X^{-1}YX^2YX^{-2}.
\end{aligned}
\end{equation}
For comparison with \cite[Conjecture~3.9]{Ch}, write
\[
 \tW_{\pi'_1}=YX^2(X^{-1}Y^{-1}XY)X^2(X^{-1}Y^{-1}XY)X^{-1}.
\]
Each parenthesis is the inverse of the loop
$Y^{-1}X^{-1}YX$ around the puncture in
Section~\ref{sec:signed-recipe}.

\begin{theorem}\label{thm:signed-t2}
The DAHA superpolynomials
$\Hh_{\pi'_1},\Hh_{\pi'_2}\in\mathbb Z[q,t^{\pm1},a]$
have $a$-degree three. For $N\ge1$,
\begin{equation}\label{eq:signed-t2-norm}
\begin{aligned}
 -t^2\Hh_{\pi'_1}(q,t,-t^N)&=q^2t^{2N+1}\coin{\tW_{\pi'_1}[1]}_{gl_N},\\
 -t^2\Hh_{\pi'_2}(q,t,-t^N)&=q^4t^{(5N+3)/2}\coin{\tW_{\pi'_2}[1]}_{gl_N}.
\end{aligned}
\end{equation}
The polynomials satisfy
\begin{equation}\label{eq:signed-t2-dual}
 \Hh_{\pi'_r}(q,t,a)=(qt)^{d_r}\Hh_{\pi'_r}(t^{-1},q^{-1},a),
 \ \  r=1,2,\  (d_1,d_2)=(2,3).
\end{equation}
For the expansion $-t^2\Hh_{\pi'_r}(q,t,a)
=\sum_{j=0}^3a^j f_{r,j}$, the coefficients in $\mathbb Z[q,t]$ are
\begin{align*}
 f_{1,0}&=-t^2(1-q+qt)^2,\\
 f_{1,1}&=-t\bigl(1+q(5t-3)+q^2(t-1)(5t-2)
                  +q^3t(t-2)(t-1)\bigr),\\
 f_{1,2}&=q\bigl(1-2t-q(t-1)(5t-1)
            -q^2t(2t^2-6t+3)+q^3t^2(t-1)\bigr),\\
 f_{1,3}&=q^2(1-q+qt)(1-t+qt),
\end{align*}
and
\begin{align*}
 f_{2,0}&=-t^2(qt+1)^2(1-t+qt),\\
 f_{2,1}&=-t\bigl(1-2t+q(1+5t-5t^2)
             +q^2(-5t^3+7t^2+2t-1)\\
 &\hspace{3em}-q^3t(2t-1)(t^2-2t-2)
             +q^4t^2(t^2+t-1)\bigr),\\
 f_{2,2}&=t+q(4t^2-2t-1)+q^2(6t^3-5t^2-3t+1)\\
 &\hspace{3em}+q^3t(4t^3-5t^2-4t+3)
   +q^4t^2(t^3-2t^2-3t+3)-q^5t^3(t-1),\\
 f_{2,3}&=-q(q-t)(1-q+qt)(q^2t^2+qt+1).
\end{align*}
\end{theorem}

\proof
We calculate the two polynomials in the Pieri normalization
of Theorem~\ref{thm:general-duality}(i). In
\eqref{eq:signed-t2-words} replace $X,Y$ by
$\widetilde{X}_1,\widetilde{Y}_1$, respectively, and apply
the letters to $1$ from right to left. For the $Y$-powers use
$\widetilde{Y}_1^{\pm1}=t^{\mp1}(t\widetilde{Y}_1)^{\pm1}$
and \eqref{eq:universal-operators}. Recall that we evaluate
the result by setting $\widetilde{X}_1=1$ and
$P_j=1-(-a)^j$ in \eqref{eq:normalized-power-sums}.
Collecting powers of $a$ gives
\[
 q^2t^3\widetilde{\mathfrak H}_{\pi'_1}=\sum_{j=0}^3a^jf_{1,j},
 \ \ -aq^4t^3\widetilde{\mathfrak H}_{\pi'_2}
     =\sum_{j=0}^3a^jf_{2,j}.
\]
In each sum the coefficient of $a^0$ has lowest $t$-degree $2$
and the coefficient of $q^0t^2$ in it is $-1$. Hence the
normalization in Theorem~\ref{thm:general-duality}(ii)
multiplies each sum by $-t^{-2}$. Since
$\nu(\pi'_r)+\deg_X(\pi'_r)$ equals $4$ and $3$, respectively,
\eqref{eq:rank-normalization} gives \eqref{eq:signed-t2-norm}.
The two maximal $t$-degrees are $2$ and $3$, so
Theorem~\ref{thm:general-duality}(iii) gives
\eqref{eq:signed-t2-dual}.
\sq

\smallskip\noindent{\bf The HOMFLY-PT polynomials.}\
We compare the $q=t$ specializations of the two
polynomials in Theorem~\ref{thm:signed-t2} with the reduced
HOMFLY-PT polynomials $P_K(\mathbbm{a},\mathbbm{z})$ of
Section~\ref{sec:homfly-conjecture}. For $\pi'_2$ the
coefficient of $a^3$ vanishes at $q=t$, so that
$\deg_a\Hh_{\pi'_2}(q,q,a)=2$. Set $q=t=Q^2$, $a=-\mathbbm{a}^2$
and $\mathbbm{z}=Q-Q^{-1}$. For $\pi'_1,\pi'_2$ we have
$(\nu,\mu)=(1,1),(2,0)$, respectively. Thus the factors
multiplying $\widetilde{\mathfrak{H}}_\pi$ in
\eqref{eq:general-signed-HOMFLY} are $q$ and $q^2(-a)^{-2}$.
In the normalization of Theorem~\ref{thm:general-duality}(ii)
the comparisons become
\begin{equation}\label{eq:signed-t2-homfly}
\begin{aligned}
 \Hh_{\pi'_1}(q=Q^2,t=Q^2,a=-\mathbbm{a}^2)&=-Q^4
 P_{10_{103}}(\mathbbm{a},\mathbbm{z}),\\
 \Hh_{\pi'_2}(q=Q^2,t=Q^2,a=-\mathbbm{a}^2)&=-Q^6\mathbbm{a}^6
 P_{10_{62}}(\mathbbm{a},\mathbbm{z}).
\end{aligned}
\end{equation}
The reduced HOMFLY-PT polynomials, with chirality fixed by the
braid representatives below, are
\begin{align*}
 P_{10_{103}}={}&-(1+\mathbbm{z}^2)^2(1+\mathbbm{a}^6)
 +\mathbbm{a}^2\bigl((1+\mathbbm{z}^2)^3+\mathbbm{z}^2+2\bigr)\\
 &+\mathbbm{a}^4\bigl((1+\mathbbm{z}^2)^3-1\bigr),\\
 P_{10_{62}}={}&-\mathbbm{a}^{-2}(\mathbbm{z}^6+5\mathbbm{z}^4
 +7\mathbbm{z}^2+2)\\
 &+\mathbbm{a}^{-4}(\mathbbm{z}^8+7\mathbbm{z}^6+18\mathbbm{z}^4
 +20\mathbbm{z}^2+7)\\
 &-\mathbbm{a}^{-6}(\mathbbm{z}^6+5\mathbbm{z}^4+8\mathbbm{z}^2+4).
\end{align*}
The identities \eqref{eq:signed-t2-homfly}
follow by substituting in $-t^{-2}\sum_{j=0}^3a^jf_{r,j}$.
The same expressions follow independently from the
Markov trace \cite{Jo} for the following braids.
For the polynomial of $10_{103}$, use
\[
 (-1,2,-3,2,-4,-3,-3,2,1,-3,-3,-2,-3,4,-3,2),
\]
where a positive integer $j$ means $\sigma_j$ and $-j$ means
$\sigma_j^{-1}$, and for the polynomial of $10_{62}$ use
\[
 \sigma_1\sigma_2^{-1}\sigma_1^3\sigma_2^{-2}\sigma_1^3.
\]
The first polynomial also equals that of the mirror of
$10_{40}$ in the convention of \cite{KA}, as one sees by
inverting $\mathbbm{a}$ in the tabulated knot polynomial
and using our skein convention. The knot $10_{40}$ has tunnel
number one \cite[Theorem~2.6]{MSY}. Hence the first equality
of \eqref{eq:signed-t2-homfly} does not identify $K(\pi'_1)$.

\smallskip\noindent{\bf A braid for the second word.}\
For $\pi'_2$ the braid used to calculate $P_{10_{62}}$
can also be obtained by a substitution in the word itself,
followed by multiplication by $\sigma_2^5$. Indeed,
\begin{equation}\label{eq:signed-t2-braid}
 \tW_{\pi'_2}(\sigma_1,\sigma_2^{-1})\sigma_2^5
 =\sigma_2^{-1}\sigma_1^2\sigma_2\sigma_1^{-1}
  \sigma_2^{-1}\sigma_1^2\sigma_2^{-1}\sigma_1^{-2}\sigma_2^5 .
\end{equation}
Conjugation by $\sigma_1^2\sigma_2^6$ gives
$\sigma_1\sigma_2^{-1}\sigma_1^3\sigma_2^{-2}\sigma_1^3$.
To see this, use the homomorphism $B_3\to SL_2(\mathbb Z)$
sending $\sigma_1,\sigma_2$ to
$\left(\begin{smallmatrix}1&1\\0&1\end{smallmatrix}\right)$,
$\left(\begin{smallmatrix}1&0\\-1&1\end{smallmatrix}\right)$. The
two words have respective matrices
$\left(\begin{smallmatrix}64&-11\\99&-17\end{smallmatrix}\right)$,
$\left(\begin{smallmatrix}16&55\\9&31\end{smallmatrix}\right)$.
Conjugation $g(\cdot)g^{-1}$ with $g=\sigma_1^2\sigma_2^6$ gives the second.
Both words have writhe $4$; equality of conjugated matrices and
writhe proves equality in $B_3$, since the matrix homomorphism has
kernel generated by the square of the full twist.

This substitution uses the Artin generators, whereas
the two loops in the pretzel braid formula
\eqref{eq:braid-recipe} are represented by pure braids.
We have no general rule for the final factor $\sigma_2^5$.
Whether the closure of \eqref{eq:signed-t2-braid} is isotopic
to the knot constructed from the elliptic path of $\pi'_2$
remains open.
\subsection{HOMFLY-PT comparisons for the
figure-eight}\label{sec:classical-degenerations}
The row $(2)$ for $4_1$ is defined by transposition. We can
test this definition at $q=t$ by comparing with the known
reduced HOMFLY-PT polynomial for this row. We include the
uncolored case and the column $(1,1)$ to compare all three
factors in the specialization.
Recall the HOMFLY-PT specialization $q=t=Q^2$, $a=-\mathbbm{a}^2$,
$\mathbbm{z}=Q-Q^{-1}$ from Section~\ref{sec:homfly-conjecture}.
Put $D_j=\mathbbm{a}Q^j-\mathbbm{a}^{-1}Q^{-j}$.
The polynomials for $\pi_{4_1}=(1,1,-1,-1)$ give
\begin{align}
 &\mathbbm{a}^{-2}\Hh_{4_1}(q=Q^2,t=Q^2,a=-\mathbbm{a}^2) \notag\\
   &\ \ =1+D_1D_{-1},\label{eq:homfly-four-one}\\
 &Q^4\mathbbm{a}^{-4}\Hh_{4_1}(q=Q^2,t=Q^2,a=-\mathbbm{a}^2)[2] \notag\\
   &\ \
 =1+(Q+Q^{-1})D_{-2}D_1+D_{-2}D_{-3}D_1D_0,\label{eq:homfly-four-exterior}\\
 &Q^{-4}\mathbbm{a}^{-4}\Hh_{4_1}(q=Q^2,t=Q^2,a=-\mathbbm{a}^2)[2\omega_1]
 \notag\\
   &\ \ =1+(Q+Q^{-1})D_2D_{-1}+D_2D_3D_{-1}D_0.\label{eq:homfly-four-symmetric}
\end{align}
These are the reduced HOMFLY-PT polynomials of $4_1$ in
the uncolored case, the column $(1,1)$ and the row $(2)$,
respectively;
see \cite[Eqs.~(6), (10)]{IMMM} and
\cite[Sec.~2, Eqs.~(1), (2)]{Mor}. In particular, the
definition by transposition in Theorem~\ref{thm:comm}
gives the correct HOMFLY-PT polynomial for the row $(2)$.

Two small ranks illustrate the difference between specializing
the polynomial normalized in Theorem~\ref{thm:general-duality}(ii)
and normalizing after specialization. In $gl_3$,
\eqref{eq:omega2} gives
\[
 \Hh_{4_1}(q,t,-t^3)[2]=q\Hh_{4_1}(q,t,-t^3).
\]
For $A_2$ the diagram automorphism interchanges the two
fundamental weights and preserves the evaluation at $t^{-\rho}$.
Thus the $A_2$ coinvariants coincide. The factor $q$ above
disappears if we divide out the lowest power of $q$ after
specialization. In $gl_2$ the weight $\omega_2$ is the
determinant weight and \eqref{eq:omega2} gives $q^2$ at $a=-t^2$.
Taking $m=2$, $r=1$ in \eqref{eq:twist-t-one} gives
\[
 \Hh_{4_1}(q,1,a)[2]=\Hh_{4_1}(q,1,a)^2=(1+a+qa^2)^2 .
\]

\subsection{Toward Khovanov--Rozansky homology}
\label{sec:comparison-khr}
It was conjectured in \cite[Sec.~3.5]{Ch} for Coxeter knots
that positivity of the uncolored DAHA superpolynomial is
necessary and sufficient for coincidence with reduced KhR,
after the change of variables and normalization below.
For signed words we compare $4_1,6_1,6_2$, where the
polynomials differ, with $10_{125}$ and its mirror, where
they coincide. In the first three cases we give the differences
explicitly.
Write $\Hh_{4_1}$, $\Hh_{6_1}$ and $\Hh_{6_2}$ for the
normalized stabilizations of
\[
 YXY^{-1}X^{-1},\ \ Y^2XY^{-1}X^{-1},\ \ YX^2Y^{-1}X^{-1},
\]
respectively. Their formulas are given in
Sections~\ref{sec:stabfund} and \ref{sec:pretzel-skein-correction}
and Theorem~\ref{thm:stable}.
Use the homological parameters $(\mathbbm{a},Q,T)$ with the
change of variables from \cite[Eq.~(2.25)]{ChDan}:
\begin{equation}\label{eq:khr-variables}
 q=(QT)^2,\ \ t=Q^2,\ \ a=\mathbbm{a}^2T,\ \ T=\sqrt{q/t}.
\end{equation}
Here $T$ denotes the homological parameter. We treat $T$ as
a formal square root of $q/t$, so $q=tT^2$.
The HOMFLY-PT specialization is $T=-1$, hence $q=t$, $a=-\mathbbm{a}^2$.

For a knot $K$ let $H_K^{i,j,k}$ be the graded components
of the reduced triply graded Khovanov--Rozansky homology
over $\mathbb Q$ \cite{KR}, with Poincar\'e polynomial
$\mathcal P_K(\mathbbm{a},Q,T)=\sum_{i,j,k}\dim H_K^{i,j,k}
 \mathbbm{a}^iQ^jT^k$.
Write $P_K^{\rm KR}$ for this polynomial multiplied by the
normalizing monomial in the table below and then expressed
in the variables \eqref{eq:khr-variables}:
\[
\begin{array}{c|ccc}
 K&4_1&6_1&6_2\\ \hline
 \text{monomial}&\mathbbm{a}^2T^2&\mathbbm{a}^4T^4&Q^2T^2 .
\end{array}
\]
For $6_1$ take the mirror of the entry in \cite[Table~2]{DGR},
i.e., invert $\mathbbm{a},Q,T$ before multiplication by the monomial,
in order to use the chirality of our word.
All three knots are two-bridge knots. By
\cite[Corollary~1]{Ras}, their reduced KhR homology is determined
by their HOMFLY-PT polynomials and signatures. This justifies
using the entries of \cite[Table~2]{DGR} for these three knots.
For the left column we use \eqref{eq:stabletwist} and
\eqref{eq:stable}. For the right column we apply
\eqref{eq:khr-variables} with the factors given above.
\begin{align}
 \Hh_{4_1}&=(1+aq)(1+a/t)-aT^2,&
 P_{4_1}^{\rm KR}&=(1+aq)(1+a/t)+aT,\label{eq:khr-four}\\
 \Hh_{6_1}&=1+(1-aT^2)(\Hh_{4_1}-1),&
 P_{6_1}^{\rm KR}&=1+(1+aT)(P_{4_1}^{\rm KR}-1),
 \label{eq:khr-six-one}\\
 \Hh_{6_2}&=(1+qt)\Hh_{4_1}-a^2qT^2,&
 P_{6_2}^{\rm KR}&=(1+qt)P_{4_1}^{\rm KR}+a^2qT.
 \label{eq:khr-six-two}
\end{align}
Consequently
\begin{equation}\label{eq:khr-corrections}
\begin{aligned}
 P_{4_1}^{\rm KR}-\Hh_{4_1}&=aT(1+T),\\
 P_{6_1}^{\rm KR}-\Hh_{6_1}&=aT(1+T)(\Hh_{4_1}+aT),\\
 P_{6_2}^{\rm KR}-\Hh_{6_2}&=aT(1+T)(1+qt+aq).
\end{aligned}
\end{equation}
All three differences vanish at $T=-1$, as required by the
HOMFLY-PT specialization. Conversely, after $q=tT^2$, any
Laurent polynomial in $t,T,a$ vanishing at $T=-1$ is
divisible by $1+T$. We do not know a DAHA interpretation of
the three quotients in \eqref{eq:khr-corrections}.

There is a direct obstruction to coincidence before specialization.
Each of the three DAHA polynomials has coefficients of both signs.
Distinct monomials $q^it^ja^k$ give distinct monomials
$\mathbbm{a}^{2k}Q^{2(i+j)}T^{2i+k}$ under
\eqref{eq:khr-variables}, so these signs cannot disappear.
The coefficients of the reduced KhR polynomials are dimensions.

\smallskip\noindent{\bf Superduality.}\
The two polynomials for each of the three examples also satisfy
superduality. Thus superduality and agreement of the HOMFLY-PT
specializations do not suffice for coincidence with reduced KhR.
The involution $(q,t)\mapsto(t^{-1},q^{-1})$ fixes $a$ and $T$;
the polynomials in \eqref{eq:khr-four},
\eqref{eq:khr-six-one} and their differences are invariant
under it. For $6_2$ both polynomials and their difference
satisfy $F(q,t,a)=qt\,F(t^{-1},q^{-1},a)$
(where $F$ is any of these three polynomials), in agreement with
Theorem~\ref{thm:general-duality}(iii) for the DAHA polynomials.

For the KhR homology of Coxeter links see \cite{ORC}.
For arbitrary knots the superduality of reduced KhR
conjectured in \cite{DGR} was proved in
\cite[Theorem~1.2]{GHM} using hard Lefschetz
and in \cite{OR} by geometric methods. The grading symmetry
\[
 \dim H_K^{i,-2j,k}=\dim H_K^{i,2j,k+2j}
\]
is equivalent to
$\mathcal P_K(\mathbbm{a},Q,T)=\mathcal P_K(\mathbbm{a},Q^{-1}T^{-1},T)$
in the unshifted normalization. By \eqref{eq:khr-variables}
this is precisely the DAHA parameter involution
$q\leftrightarrow t^{-1}$.

Since the involution fixes $T$, each quotient by $1+T$ in
\eqref{eq:khr-corrections} has the same superduality factor
as the difference itself.

\smallskip\noindent{\bf Positivity.}\
The conjectural criterion concerns the signs of the coefficients
in $q,t,a$, not those after $a=-t^2$. For example the refined
Jones amplitude of $4_1$ in \cite[Eq.~(53)]{AS} is
\[
 \Hh_{4_1}(q,t,-t^2)=1-t+qt-qt^2+qt^3.
\]
The substitution $a=-t^2$ itself can introduce negative
coefficients, so the signs of this specialization do not
decide the positivity of the polynomial in $q,t,a$.

Nor do signs of the exponents of the word decide positivity:
both words $YX^2$ and $Y^2X^3$ have positive exponents, but
$\Hh_{(1,2)}=1+qt+aq$ is positive
(Section~\ref{sec:pretzel-skein-correction}), whereas
$\Hh_{(2,3)}$ contains $-q^3t$ (the $10_{139}$ example in
\cite[Sec.~3.5]{Ch}). Mixed signs need not preclude positivity:
for $\pi=(1,1,-1,1)$,
\[
 \tW_\pi=YXY^{-1}X,\ \ \
 \Hh_\pi(q,t,a)=1+qt+aq .
\]
Indeed in the $gl_N$ representation,
$\widetilde{Y}_1^{-1}(\widetilde{X}_1)=q\widetilde{X}_1$,
by the eigenvalue formula for $Y_1(X_1)$ in
Section~\ref{sec:polynomial-representation}. It follows that
\[
 \coin{\tW_\pi(\widetilde{X}_1,\widetilde{Y}_1)}_{gl_N}
 =q\coin{\widetilde{Y}_1(\widetilde{X}_1^2)}_{gl_N}.
\]
Thus the two words have the same polynomial after the
normalization in Theorem~\ref{thm:general-duality}(ii).

For $\pi=(1,3,1,-1)$ the situation is different. We will see
that $\Hh_\pi$ is positive although neither it nor its mirror
can be obtained from a positive word. Applying the formulas
of Section~\ref{sec:action-formulas} to $YX^3YX^{-1}$ gives
$\Hh_\pi=-q^3t\widetilde{\mathfrak H}_\pi$ and
\begin{equation}\label{eq:mixed-positive-new}
 \begin{aligned}
 \Hh_\pi={}&1+qt+q^2t^2\\
 &+a(q^3t^2+2q^2t+q^2+2q+t^{-1})\\
 &+a^2(q^3t+q^2+q/t).
 \end{aligned}
\end{equation}
Every nonzero coefficient is positive. But $a/t$ occurs, whereas
the normalized polynomial of any positive word belongs
to $\mathbb Z[q,t,a]$ by \eqref{eq:positive-normalization}.
The mirror polynomial, normalized using
\eqref{eq:mirror-inversion}, is
$q^3ta^2\Hh_\pi(q^{-1},t^{-1},a^{-1})$ and contains
$qa^2/t$. Thus neither polynomial can arise from a positive
word. Theorem~\ref{thm:one-sign} identifies the uncolored
HOMFLY-PT specialization for this $\pi$ with that of the
mirror of the signed Coxeter knot for $(1,1,-3,2)$. Indeed the specialization
in \eqref{eq:general-signed-HOMFLY}, with $q=Q^2$ and
$h=\mathbbm{a}^2$, is
\[
 q^3+2q+1+2q^{-1}+q^{-3}
   -(h+h^{-1})(q^2+1+q^{-2}).
\]
It contains both positive and negative $\mathbbm{a}$-degrees,
which is impossible for a nontrivial Coxeter knot or its
mirror (Section~\ref{sec:positive-isotopy}).

\smallskip\noindent{\bf The pretzel \mathversion{bold}
{$10_{125}$} and its mirror.}\
We obtain the two polynomials discussed in the Introduction
directly from the three-term pretzel formula \eqref{eq:three-lift}.
To see why the mirror requires a separate calculation,
recall that the cancellation for $j=1$ in
Theorem~\ref{thm:pretzel-lift} need not occur for $j=-1$.
For $P(5,2,-3)$, the parameters are $(i,j,k)=(2,1,-2)$
and the first and third summands cancel. The remaining summand
is $-t^3/(qa^2)$ times \eqref{eq:mixed-positive-new}.
For the mirror $P(-5,-2,3)$, the parameters are
$(-3,-1,1)$ and the three words in \eqref{eq:three-lift} are
\[
 YX^{-1}Y^{-1}X,\ \ YX^{-2}Y^{-2}X^{-1},\ \
 YX^{-1}Y^{-1}X^{-1}.
\]
Using the action formulas of Section~\ref{sec:action-formulas},
their indicated linear combination equals
\[
 -\frac{t^2}{q^2a^2}\bigl(\Hh_\pi+aq(t-q)\bigr),
 \ \ \pi=(1,3,1,-1).
\]
For $P(5,2,-3)$ and $P(-5,-2,3)$ the normalization preceding
Theorem~\ref{thm:general-duality} thus gives the factors
$-qa^2/t^3$ and $-q^2a^2/t^2$, respectively. The results are
$\Hh_\pi$ and $\Hh_\pi+aq(t-q)$. The latter equals
$\Hh_{\pi^\ast}$ for the word $YX^{-3}YX^2$ by
\eqref{eq:mirror-inversion}. Both polynomials are positive,
since the second replaces the term $aq^2$ in
\eqref{eq:mixed-positive-new} by $aqt$.
For $K=10_{125}$ write $K'$ for its mirror and
$\pi^\ast=(1,-3,1,2)$ as in \eqref{eq:mirror-word}. The comparison with the
reduced KhR polynomials of \cite[Appendix~A]{NS} gives
\[
\begin{aligned}
 \Hh_\pi((QT)^2,Q^2,\mathbbm{a}^2T)
 &=\mathbbm{a}^2Q^4T^5\mathcal P_K(\mathbbm{a},Q,T),\\
 \Hh_{\pi^\ast}((QT)^2,Q^2,\mathbbm{a}^2T)
 &=\mathbbm{a}^2Q^4T^3\mathcal P_{K'}(\mathbbm{a},Q,T).
\end{aligned}
\]
To check these equalities directly, take the entry for
$10_{125}$ in \cite[Appendix~A]{NS}. In the order $q,a,t$
of the variables there, substitute
$(Q^{-1},\mathbbm{a}^{-1},T)$ for the first comparison and
$(Q,\mathbbm{a},T^{-1})$ for the second. The substitutions
differ by simultaneous inversion, as required by
\cite[Proposition~2.5]{NS}. See also \cite[Sec.~2.1]{ChaGo}
for the grading conventions. The two reduced KhR polynomials are
distinct in spite of the coincidence of their HOMFLY-PT
polynomials \cite[Proposition~5.2]{NS}.

These examples leave open whether positivity suffices for
coincidence with reduced KhR in general. We also do not
know a criterion for positivity in terms of the exponents
of a signed word.

\subsection{Skein algebras and further examples}\label{sec:double-torus}
The comparison with \cite{AS} in Theorem~\ref{thm:words}
concerns the matrix coefficients for pretzels. Here we explain
how the surface of genus two enters this construction and
that of Hikami \cite{Hi19,Hi24}. We then compare the polynomials
for four knots and use $5_2$ to show that the superpolynomial
can distinguish two words giving the same knot.

\smallskip\noindent{\bf Relation to skein algebras.}\
The surface in \cite{AS} is a Heegaard surface of $S^3$,
the common boundary of two handlebodies of genus two. Its
genus imposes no such bound on the Seifert genus of the knot.
Arthamonov and Shakirov \cite{AS2} generalize the spherical
$A_1$ DAHA using three commuting difference operators and
multiplications in three variables. They realize the Dehn twists
as automorphisms satisfying the relations of the mapping class
group of the closed surface of genus two. Arthamonov \cite{Ar}
proves flatness of the resulting deformation of the skein algebra
and describes its monomial basis.

Hikami \cite{Hi19} uses the spherical DAHA of types $A_1$ and
$C^\vee C_1$ for the skein algebras of the once-punctured torus
and the four-punctured sphere, respectively. Combining these
representations gives one for the skein algebra of the surface
of genus two. A knot represented by a simple closed curve on the
genus-two Heegaard surface in $S^3$ is called a double-torus knot
in \cite{Hi19}. The double-twist family of
\cite[Fig.~8, Table~1, Eq.~(5.33)]{Hi19} includes knots beyond
those tabulated in \cite{AS}, for instance $8_3$ with
$(k,\ell)=(-2,2)$.

For the signed words we use the DAHA of type $gl_N$.
Neither the Pieri formulas of Section~\ref{sec:rankfree-pieri}
nor the construction of Section~\ref{sec:path-to-knot}
requires a presentation on a surface of genus two.

\smallskip\noindent{\bf Four examples.}\
The table gives the specializations \eqref{eq:general-signed-HOMFLY}
and, independently, the reduced HOMFLY-PT polynomials calculated
by the Markov trace. Recall from Section~\ref{sec:homfly-conjecture}
that $q=t=Q^2$, $a=-\mathbbm{a}^2$, $\mathbbm{z}=Q-Q^{-1}$.
The polynomials specify the choice of mirror for the chiral knots.

For $5_2$ and $7_2$ all the $X$-exponents are positive.
We can thus use the signed Coxeter formula
\eqref{eq:general-signed-JM}. For $7_4$ and $8_3$ both
sequences have mixed signs. The identification of these
two knots uses reductions of the planar diagrams in
Sections~\ref{sec:all-odd-pretzels} and
\ref{sec:isotopic-invariance}, respectively. Equality of
the HOMFLY-PT polynomials alone would not suffice.
\[
\begin{array}{cll}
\toprule
K&\tW_\pi&P_K(\mathbbm{a},\mathbbm{z})\\
\midrule
5_2&YXY^{-1}X^2
&-\mathbbm{a}^6+(\mathbbm{a}^4+\mathbbm{a}^2)(\mathbbm{z}^2+1)\\
7_2&YXY^{-1}X^3
&-\mathbbm{a}^8+(\mathbbm{a}^6+\mathbbm{a}^2)(\mathbbm{z}^2+1)
  +\mathbbm{a}^4\mathbbm{z}^2\\
7_4&YXYX^{-1}Y^{-1}XYX^{-1}
   &-\mathbbm{a}^{-8}+(\mathbbm{a}^{-2}+\mathbbm{a}^{-6})\mathbbm{z}^2
     +2\mathbbm{a}^{-4}(\mathbbm{z}^2+1)\\
8_3&YXY^{-1}X^{-1}YXY^{-1}X^{-2}
   &\mathbbm{a}^4+\mathbbm{a}^{-4}
      -(\mathbbm{a}^2+\mathbbm{a}^{-2}+2)\mathbbm{z}^2-1\\
\bottomrule
\end{array}
\]

\smallskip\noindent{\bf Different polynomials for isotopic knots.}\
For $5_2$ the two words below give different DAHA superpolynomials
but isotopic knots. They also permit a direct comparison of
the path-to-knot and signed Coxeter constructions. Take
$\pi=(1,1,-1,-1,1,2)$ (the fourth row of
\eqref{eq:path-short-examples}) and
$\pi'=(1,1,-1,2)$ (the first row above).
The Pieri formulas of Section~\ref{sec:rankfree-pieri} give
\[
 \begin{aligned}
 \Hh_\pi&=(-a)q^3t^{-1}\widetilde{\mathfrak{H}}_\pi
   =1+qt-t+a(q-qt-1)-a^2q,\\
 \Hh_{\pi'}&=q\widetilde{\mathfrak{H}}_{\pi'}
   =1+qt-q+a(q-q^2-q/t)-a^2q^2/t.
 \end{aligned}
\]
In particular,
\begin{equation}\label{eq:distinct-words}
 \Hh_\pi-\Hh_{\pi'}=\frac{(q-t)(a+t)(1+aq)}{t}.
\end{equation}
The two polynomials coincide at $q=t$ but differ for
independent $q,t,a$. The pairs $(\nu(\pi),\mu(\pi))$ and
$(\nu(\pi'),\mu(\pi'))$ are $(1,3)$ and $(0,1)$.
For either word the right-hand side of
\eqref{eq:general-signed-HOMFLY} equals
$Q^{-2}\mathbbm{a}^2\Hh_\pi(q=Q^2,t=Q^2,a=-\mathbbm{a}^2)
=P_{5_2}(\mathbbm{a},\mathbbm{z})$, using the equality
$\Hh_\pi(q,q,a)=\Hh_{\pi'}(q,q,a)$.

Compare the four-strand braid for $\pi$ in
\eqref{eq:path-short-examples} with the three-strand braid
of the signed Coxeter formula
\eqref{eq:general-signed-JM} for $\pi'$:
the latter is $(L_2L_1^{-1}\sigma_1\sigma_2)^\dag$, where
$\dag$ replaces each $\sigma_j$ by $\sigma_j^{-1}$ in the
same order. To prove that the closures are isotopic, we
first use the braid relations on four strands.
\[
\begin{aligned}
 &\sigma_1\sigma_2^{-2}\sigma_3\sigma_2^{-1}\sigma_1^{-1}
             \sigma_2^{-1}\sigma_3^{-1}\sigma_2^{-1}\\
 &\ =\sigma_1\sigma_2^{-2}\sigma_1^{-1}\sigma_2^{-1}
      \sigma_3^{-1}\sigma_2\sigma_1^{-1}\sigma_2^{-1}.
\end{aligned}
\]
Replace $\sigma_2^{-1}\sigma_1^{-1}\sigma_2^{-1}$ by
$\sigma_1^{-1}\sigma_2^{-1}\sigma_1^{-1}$, commute
$\sigma_1$ with $\sigma_3$, and use
$\sigma_3\sigma_2^{-1}\sigma_3^{-1}
=\sigma_2^{-1}\sigma_3^{-1}\sigma_2$.
Move $\sigma_3^{-1}$ to the end by cyclic conjugation and
apply a Markov destabilization. The resulting braid and the
braid of \eqref{eq:general-signed-JM}, respectively, are
\[
 \sigma_2\sigma_1^{-1}\sigma_2^{-1}\sigma_1
          \sigma_2^{-2}\sigma_1^{-1}\sigma_2^{-1},\ \
 \sigma_2^{-1}\sigma_1^{-2}\sigma_2^{-1}\sigma_1\sigma_2^{-1}.
\]
They are conjugate by $\sigma_1\sigma_2\sigma_1$:
under the homomorphism $B_3\to SL_2(\mathbb Z)$ used in
Section~\ref{sec:signed-tunnel-two}, their matrices are
$\left(\begin{smallmatrix}-1&1\\3&-4\end{smallmatrix}\right)$
and $\left(\begin{smallmatrix}-4&-3\\-1&-1\end{smallmatrix}\right)$,
and both have writhe $-4$. As there, the matrices and writhe
suffice to establish the conjugacy.

This proves the required isotopy. For $\pi$ we used the
elliptic path, for $\pi'$ the signed Coxeter formula. The
elliptic path for $\pi'$ also gives $5_2$, as explained in
Section~\ref{sec:isotopic-invariance}.
For the two examples treated in
\cite[Eqs.~(3.53)--(3.56)]{Hi24}, specialization of
Theorem~\ref{thm:comm} and of $\Hh_{\pi'}$ above gives
\[
 \begin{aligned}
 q^{-2}\Hh_{4_1}(q,t=q,a=-q^2)&=q^2-q+1-q^{-1}+q^{-2},\\
 \Hh_{(1,1,-1,2)}(q,t=q,a=-q^2)&=1-q+2q^2-q^3+q^4-q^5.
 \end{aligned}
\]
These agree with the Jones polynomials in \cite{Hi24}
up to the choice of mirror and framing. It remains
to compare the two constructions before specialization.

\subsection{Legendrian knots and Lagrangian projections}
\label{sec:isotopic-invariance}
The two words for $5_2$ give the same smooth knot and different
DAHA superpolynomials. Could the two words determine different
Legendrian representatives of the knot? We give further examples
and compare them with what is known about Legendrian isotopy.
We have no general construction of a Legendrian knot from a
signed word.

\smallskip\noindent{\bf Amphicheiral knots.}\
A knot is {\sf\em amphicheiral} if it is isotopic to its mirror,
allowing reversal of orientation. For such knots there is a
simple way to look for pairs of words with different DAHA
superpolynomials. For $\pi^\ast$ in \eqref{eq:mirror-word},
substitute $(q^{-1},t^{-1},a^{-1})$ in $\Hh_\pi$ and apply
the normalization of Theorem~\ref{thm:general-duality}(ii).
By \eqref{eq:mirror-inversion} the result is $\Hh_{\pi^\ast}$.
We must still check that the two elliptic paths give mirror
knots. The general validity of this last step is open.
For example, consider $4_1$ with $\pi=(1,1,-1,-1)$
(Section~\ref{sec:AS}). The two normalized polynomials are
\begin{equation}\label{eq:figure-eight-mirror-H}
\begin{aligned}
 YXY^{-1}X^{-1}:\ \
 &\Hh_{\pi}=1+a(q+t^{-1}-qt^{-1})+qa^2/t,\\
 YX^{-1}Y^{-1}X^2:\ \
 &\Hh_{\pi^\ast}=1+a(q+t^{-1}-1)+qa^2/t.
\end{aligned}
\end{equation}
Indeed,
\begin{equation}\label{eq:figure-eight-mirror-inversion}
 \Hh_{\pi^\ast}(q,t,a)=\frac{qa^2}{t}
                    \Hh_\pi(q^{-1},t^{-1},a^{-1}).
\end{equation}
Their difference is $a(1-q/t)$. The planar diagrams obtained
from the two elliptic paths reduce to the closures of
$\sigma_1^{-1}\sigma_2\sigma_1^{-1}\sigma_2$
and its mirror. Conjugation by $\sigma_1\sigma_2\sigma_1$
interchanges the generators, and cyclic conjugation gives
the mirror braid.

For each pair in Table~\ref{tab:amphicheiral} we reduced the
planar diagrams of Section~\ref{sec:path-to-knot} by planar
isotopy and Reidemeister moves. The results are mirror diagrams
up to a cyclic relabeling of the crossings. They are alternating,
reduced and prime, so that the knots are prime \cite{Men}.
For $4_1$, $6_3$, $8_3$, $8_9$ and $10_{17}$ we can read off
the knot from the Dowker--Thistlethwaite code. For $8_{12}$,
$10_{33}$, $10_{37}$ and $10_{45}$ the Jones polynomial
determines the knot among the prime knots up to the indicated
crossing number in \cite{KA}. For $10_{43}$ we use the Alexander
polynomial in the same way.

The last column gives $\Hh_\pi-\Hh_{\pi^\ast}$ at
$(q,t,a)=(2,3,1)$, using the Pieri formulas of
Section~\ref{sec:rankfree-pieri} followed by the normalization
in Theorem~\ref{thm:general-duality}(ii). Each difference
is nonzero. With this normalization no two distinct polynomials
can be proportional by a signed Laurent monomial. The HOMFLY-PT
polynomials of the two knots coincide by amphicheirality.
\begin{table}[ht]
\centering
\small
\begin{tabular}{@{}clc@{}}
\toprule
Knot & $\widetilde{W}_\pi$ & \shortstack{Difference
at\\$(2,3,1)$}\\
\midrule
$4_1$ & $YXY^{-1}X^{-1}$ & $1/3$\\
$6_3$ & $Y^{-2}X^{-1}YX^{-1}Y^{-1}X^2$ & $4$\\
$8_3$ & $YXY^{-1}X^{-1}YXY^{-1}X^{-2}$ & $-5/9$\\
$8_9$ & $YX^{-2}Y^{-1}XYX^2$ & $-30$\\
$8_{12}$ & $Y^{-1}XY^{-1}X^{-1}YXY^{-2}X^{-1}YX^2$ & $7/9$\\
$10_{17}$ & $YX^{-2}Y^{-1}X^{-1}YX^3$ & $-196$\\
$10_{33}$ & $Y^{-2}X^{-1}YXY^{-1}X^{-1}YX^{-1}Y^{-1}XYX^2$ & $-6$\\
$10_{37}$ & $YX^{-1}Y^{-1}X^{-2}YXY^{-1}X^{-1}YX^2$ & $2/3$\\
$10_{43}$ & $YX^{-1}Y^{-1}X^{-1}YXY^{-1}X^{-2}YX^2$ &
 $-26/3$\\
$10_{45}$ & $YXY^{-1}X^{-1}YX^{-1}Y^{-1}XYXY^{-1}X^{-1}$ & $10/3$\\
\bottomrule
\end{tabular}
\caption{Amphicheiral knots with distinct DAHA superpolynomials
for two words giving mirror diagrams.}\label{tab:amphicheiral}
\end{table}

\smallskip\noindent{\bf Legendrian isotopy.}\
A Legendrian knot in $\mathbb R^3$ is everywhere tangent to
$\ker(dz-y\,dx)$, and its projection to the $(x,y)$-plane is
its Lagrangian projection. Legendrian isotopy requires
tangency to the contact planes throughout the isotopy.
The classical invariants are the Thurston--Bennequin number
$tb$ (the contact framing relative to the Seifert framing)
and the rotation number $r$ (the winding of the tangent in
the contact plane field). A smooth oriented knot type is
{\sf\em Legendrian simple} if $tb,r$ determine the
Legendrian isotopy class within this type; see \cite{EH,Ng}.

Among the amphicheiral knots with at most eight crossings
(\cite{KA}), $6_3$, $8_3$ and $8_{12}$ are Legendrian nonsimple.
There are distinct representatives with $(tb,r)=(-4,1)$ for
$6_3$ (\cite[Sec.~4.3]{Ng}) and with $(-5,0)$ for $8_3$
and $8_{12}$, distinguished by linearized contact homology
(\cite{LSU}, the corresponding atlas entries).
Legendrian nonsimplicity for $8_9$ and $8_{18}$ is conjectural
in \cite{PS}.
Since $4_1$ is Legendrian simple
(\cite[Theorem~5.1]{EH}), any Legendrian interpretation of the
distinction in \eqref{eq:figure-eight-mirror-H} must distinguish
representatives with different $tb$ or $r$.

\smallskip\noindent{\bf Chiral knots.}\
Here we need two presentations of the same chirality.
Recall from \eqref{eq:distinct-words} the words
\[
 \widetilde{W}_\pi=YXY^{-1}X^{-1}YX^2,\ \
 \widetilde{W}_{\pi'}=YXY^{-1}X^2.
\]
Here $\Hh_\pi-\Hh_{\pi'}=(q-t)(a+t)(1+aq)/t$.
The planar diagrams of the two elliptic paths have $48$ and
$25$ crossings, respectively. Both
reduce to the same oriented five-crossing diagram, also
obtained from the signed Coxeter braid
$(L_2L_1^{-1}\sigma_1\sigma_2)^\dag$.
This is $5_2$ with
$P_{5_2}=-\mathbbm{a}^6+(\mathbbm{a}^4+\mathbbm{a}^2)(\mathbbm{z}^2+1)$;
its mirror is Chekanov's
first example of a Legendrian nonsimple knot \cite{Chek,ENV}.
In the Legendrian nonsimple chiralities of the twist knots
we have distinct normalized DAHA polynomials for the words
below. Use the notation of \cite[Theorem~1.1]{ENV} for
the twist knot $K_m$, including its chirality:
$K_{-2k-2}$ and $K_{-2k-1}$ have $2k+3$ and $2k+2$
crossings, respectively. In particular, $K_{-4}$ is the
Legendrian nonsimple chirality of $5_2$.
\begin{equation}\label{eq:legendrian-twist-pairs}
\begin{array}{ccl}
 \text{knot} & \widetilde{W}_\pi & \widetilde{W}_{\pi'}\\[1pt]
 K_{-2k-2} & Y^kXYX^{-1} & (YX^{-1}Y^{-1}X)^kYX^{-1}
    \ \ (1\le k\le4),\\
 K_{-2k-1} & YXY^{-1}X^{-k} & (YX^{-1}Y^{-1}X)^kX
    \ \ (2\le k\le4).
\end{array}
\end{equation}
For each of these seven pairs the two planar diagrams
reduce to the same oriented twist knot, and the normalized
DAHA polynomials are distinct by the Pieri formulas.
By \cite[Theorem~1.1]{ENV}, the numbers of Legendrian isotopy
classes with maximal $tb$ in the first family are $2,5,8,13$,
and in the second $2,3,4$. We do not identify which of these
classes, if any, the words represent. The two words
in the first family at $k=1$ give a difference $-a(q-t)(aqt+a+t)/t^2$.
The mirror chiralities of these twist knots are Legendrian
simple; the DAHA distinction can occur there too, as we just
saw for $5_2$.
For $6_2$ (in the chirality of the reduced HOMFLY-PT polynomial
$\mathbbm{a}^4(\mathbbm{z}^2+1)
-\mathbbm{a}^2(\mathbbm{z}^4+3\mathbbm{z}^2+2)+\mathbbm{z}^2+2$),
the words
$YXYX^{-1}Y^{-1}X^2$ and $Y^{-2}X^{-2}YX^2$ give isotopic
knots and the difference $a(q-t)(aq+qt+1)/t$.
In this chirality Legendrian nonsimplicity is established
in \cite[Sec.~4.1]{Ng}.

\smallskip\noindent{\bf Positive braids.}\
Do positive words giving the same smooth knot lead to
Legendrian isotopic knots? The four Young diagrams
for $K12n242$ in \cite[Sec.~3.4]{Ch} give equivalent positive
braids under cyclic conjugation, braid relations and positive
Markov moves (Section~\ref{sec:positive-isotopy}). Before applying
the mirror convention of this paper, their Legendrian
closures obtained by joining the ends of a positive braid
by nested cusp arcs are therefore Legendrian isotopic
(\cite[Sec.~3.2.2, Fig.~22]{ABL}).
The diagram $(3,1,1)$ gives $K12n725$ in \cite{Ch}.
For its positive braid chirality, denoted $m12n725$ in
\cite{PS}, the representative with $(tb,r)=(9,0)$ of
\cite[p.~44, $G_{1630}$]{PS} is Legendrian isotopic to its
orientation reversal and to its Legendrian mirror. The latter
is the symmetry of \cite[Sec.~2.4]{PS}, a rotation of the grid
by $180^\circ$, not the smooth mirror discussed above.
Knots represented by positive braids are conjectured to be
Legendrian simple (\cite[Conjecture~1.1]{Kal}).
The examples here do not give distinct Legendrian classes
with the same $tb,r$ for positive words.

There is a relation between Legendrian geometry and KhR
homology for positive braids, which motivates seeking such
an interpretation of our DAHA superpolynomials. In
\cite[Theorem~1.6]{STZ}, the colored triply graded KhR homology
of their cylindrical closures is obtained at the
$E_2$ page of the weight-filtration spectral sequence in the
hypercohomology of the pushforward of the constant sheaf
on the moduli stack of constructible sheaves associated with
the Legendrian closure.
The sheaf categories also distinguish the Chekanov pair
(\cite[Proposition~1.12, Sec.~7.2.2]{STZ}).
We note that \cite[Sec.~3.4, Lemma~3.9]{CGGS}
constructs Legendrian representatives by means of Lagrangian
projections for braids of the form $\Delta_n^2\beta(w)^{-1}\gamma$,
where $\Delta_n$ is the half-twist on $n$ strands, $\beta(w)$
is the positive permutation braid of $w\in S_n$, and
$\gamma$ is a positive braid.
An extension to the elliptic paths of signed words would be
of interest. We have proved smooth isotopy for the examples
above. It is open whether one can associate Legendrian knots
with these words so that $\Hh_\pi$ is invariant under
Legendrian isotopy.

\subsection{Coxeter knots for  two columns}
\label{sec:positive-isotopy}
The counterexamples to isotopy invariance above all involve
negative exponents. We now consider positive words given by
the boundaries of Young diagrams. For diagrams with two
columns we prove that isotopy of the Coxeter knots is
equivalent to equality of the uncolored superpolynomials.
The proof uses the positivity of the Coxeter braids before
mirroring \cite[Sec.~7.3]{GL}. First we give some consequences
of positivity for arbitrary Young diagrams.
In the convention for Young diagrams of Section~\ref{sec:intro},
for a nonempty Young diagram $\lambda$, let
$g=|\lambda|=\mu(\pi)-\nu(\pi)>0$,
where $\widetilde{W}_\pi$ is the corresponding word.
The braid in \eqref{eq:general-signed-JM}, on
$n=\deg_X(\pi)$ strands, has writhe $-(n-1+2g)$,
because $L_d$ has $2d$ positive crossings before
mirroring. The Seifert surface of this positive braid
has $n$ disks and $n-1+2g$ bands. It is a fiber surface by
\cite[Theorem~2]{Sta}, so the Seifert genus is $g$.

The Morton--Franks--Williams inequalities
\cite{MFW1,MFW2} put the $\mathbbm{a}$-degrees of the reduced
HOMFLY-PT polynomial in $[2g,2g+2n-2]$, for the skein
convention $\mathbbm{a}P_+-\mathbbm{a}^{-1}P_-=\mathbbm{z}P_0$.
The mirror polynomial
has its $\mathbbm{a}$-degrees in the negative interval.
Thus every nontrivial Coxeter knot is chiral. A word with negative
exponents may nevertheless give a positive braid before mirroring: for
instance,
$YXY^{-1}X$ has $L_0^{-1}=1$ in \eqref{eq:general-signed-JM}
and gives $\sigma_1^3$, just as the positive word $YX^2$.
The planar diagram of its elliptic path reduces to the trefoil
diagram, and both DAHA polynomials equal $1+qt+aq$.

\smallskip\noindent{\bf Degrees and the specialization $t=1$.}\
For a positive word ending in $Y^{b_s}X$, we can replace
this last block by $X$ at the cost of a factor $q^{-b_s}$
in the Pieri normalization, since
$\widetilde{Y}_1(\widetilde{X}_1)=q^{-1}\widetilde{X}_1$.
This leaves the normalization in
Theorem~\ref{thm:general-duality}(ii) unchanged. Thus it suffices
to consider the empty diagram, giving $1$, and the positive
words with $c_s\ge2$.
Let $\lambda=(\lambda_1\ge\cdots\ge\lambda_\ell>0)$ be a
Young diagram. In the word $\widetilde{W}_\pi$ for its boundary,
including the closing $X$, the number of $X$-letters to
the right of the $j$th $Y$-letter (from left to right)
is $\lambda_j+1$. Let $g=|\lambda|$ and
$\Hh_\lambda=\Hh_\pi$. Then $\nu(\pi)=\ell$, $\mu(\pi)=g+\ell$
(Section~\ref{sec:signed-stabilization}), and
\begin{equation}\label{eq:positive-normalization}
 \Hh_\lambda=q^{\mu(\pi)}\widetilde{\mathfrak{H}}_\pi.
\end{equation}
Indeed, recall the scaled polynomial generators
$\widetilde{\mathbb X}_j=t^{(N-1)/2}\mathbb X_j$ from
\eqref{eq:normalized-power-sums}. Then
\(
 \widetilde{Y}_1=\varpi(vT_{N-1})\cdots(vT_1).
\)
The positive words, acting on $1$ from right to left,
give polynomials in the $\widetilde{\mathbb X}_j$, divisible
by $\widetilde{X}_1$ after the first $\widetilde{X}_1$ acts.
For a monomial with positive exponent at the $j$th variable,
the exponent at the $(j+1)$st variable in each term of the
action of $vT_j$ is positive, by \eqref{eq:gl-hecke}.
Thus on homogeneous polynomials of degree $d$ divisible
by $\widetilde{X}_1$, each application of $\widetilde{Y}_1$
contributes only powers $q^{-d},\ldots,q^{-1}$.
Starting with $\widetilde{X}_1^d$, the coefficient of
$q^{-d}$ is precisely $\widetilde{X}_1^d$: the whole exponent
$d$ has to pass through the Hecke operators to the last
variable before the application of $\varpi$.
At every stage the coefficient of the lowest possible
$q$-power therefore consists of a single monomial in
$\widetilde{X}_1$, with coefficient $1$: a larger $q$-power
at any stage cannot contribute to the lowest possible one
at subsequent stages, by the bound $q^{-d}$ just proved.
Thus, the smallest $q$-degree of
$\widetilde{\mathfrak{H}}_\pi$ is $-\mu(\pi)$,
and its coefficient after evaluation is $1$.

 The largest
$q$-degree is at most $-\nu(\pi)$.
The positive-exponent formula in \eqref{eq:dual-compensated},
followed by the substitution $\mathbf P\mapsto
\mathbf P+\Delta\mathbf P$ and division by $t$,
introduces no negative powers of $t$. See Lemma \ref{lem:F-identities}.
It uses only $P_j$ with $j>0$, whose evaluations are
$1-(-a)^j$. This proves \eqref{eq:positive-normalization} and
$\Hh_\lambda\in\mathbb Z[q,t,a]$.
The superduality \eqref{eq:normalized-superduality} becomes
\[
 \Hh_\lambda(q,t,a)=(qt)^g\Hh_\lambda(t^{-1},q^{-1},a).
\]
Since the coefficient of $q^0$ is $1$, the only term
of $t$-degree $g$ is $q^gt^g$ and
$\deg_q\Hh_\lambda=\deg_t\Hh_\lambda=g$.
By Theorem~\ref{thm:jm-homfly}, the reduced HOMFLY-PT
polynomial of the Coxeter knot is
$q^{-g}(-a)^g\Hh_\lambda(q,q,a)$ at $q=Q^2$, $a=-\mathbbm{a}^2$.

At $t=1$ we obtain a sum over the Young diagrams contained
in $\lambda$.
\begin{equation}\label{eq:positive-subdiagram}
 \Hh_\lambda(q,1,a)=
 \sum_{\lambda'\subseteq\lambda}q^{|\lambda'|}(1+a)^{c(\lambda')},
\end{equation}
where $c(\lambda')$ is the number of distinct positive row lengths
of the Young diagram $\lambda'$ and $c(\emptyset)=0$.
Indeed, at $t=1$ the substitution $\Delta\mathbf P$ is zero,
and after evaluation $\mathcal F_j^+=1+a$ for $j>0$
by \eqref{eq:F-addition}, since $P_j=1-(-a)^j$.
Read the word from right to left. When the $k$th $Y$
acts, let $d_k$ count the $X$'s already encountered.
In a term of \eqref{eq:dual-compensated} let $e_k$ be the
exponent of $\widetilde{X}_1$ after that $Y$ acts.
With $e_0=d_0=0$ one has
$1\le e_k\le e_{k-1}+d_k-d_{k-1}$.
Thus $d_k-e_k$ is nondecreasing and is at most
$d_k-1=\lambda_{\ell+1-k}$.
In reverse order these integers are exactly the row
lengths of a subdiagram $\lambda'$ of $\lambda$.
A strict increase in $d_k-e_k$ contributes $1+a$,
and the $q$-power after \eqref{eq:positive-normalization} is
$q^{\sum_k(d_k-e_k)}$. This proves
\eqref{eq:positive-subdiagram}.

In particular, if $\lambda_{\ell+1}=0$, then
\[
 \deg_a\Hh_\lambda=\min_{0\le j\le\ell}(j+\lambda_{j+1}).
\]
The right-hand side is the largest $d$ for which
$(d,d-1,\ldots,1)\subseteq\lambda$.
Indeed, containment means $\lambda_{j+1}\ge d-j$ for
$0\le j<d$. The staircase itself contributes
$q^{d(d+1)/2}(1+a)^d$ to \eqref{eq:positive-subdiagram},
where all coefficients are nonnegative. This proves the
lower bound.
For the reverse inequality, give $P_j$ degree $j$.
Using \eqref{eq:dual-compensated} and the addition formula
\eqref{eq:F-addition}, every term after the $k$th $Y$ acts
can be written as a scalar in $\mathbb Q(q,t)$ times
$\widetilde{X}_1^e\prod_{h=1}^p\mathcal F^+_{j_h}(\mathbf P)$
with $e>0$, $j_h>0$ and $e+\sum_h j_h=d_k$:
a substitution of $\mathbf P+\Delta\mathbf P$ into a factor
$\mathcal F^+_{j_h}$ produces a sum of such factors with
decreased indices and the corresponding increased power
of $\widetilde{X}_1$.
Each $Y$ adds at most one factor of positive index.
It follows that $p\le d_k-1$ at this stage and
that the final number of factors is at most
$d_k-1+\ell-k$, for every $k\ge1$, and at most $\ell$.
Evaluation replaces each factor by $1+a$.
This proves the upper bound. \sq

\smallskip\noindent{\bf Diagrams with two columns.}\
Consider the two-column diagrams
\[
 \lambda=(2^r,1^b),\ \ r\ge1,\ b\ge0,\ \
 \widetilde{W}_\pi=Y^rXY^bX^2,\ \ g=2r+b.
\]
The notation $(2^r,1^b)$ means $r$ rows of length $2$
and $b$ rows of length $1$.
Use $\pi=(r,1,b,2)$ for $b>0$ and $\pi=(r,3)$ for $b=0$; put
$u=qt$, $[j]_u=(1-u^j)/(1-u)$
also for negative integers $j$. The polynomial is
\begin{equation}\label{eq:positive-two-column}
\begin{aligned}
 \Hh_\pi={}&\sum_{j=0}^{r-1}(q^2t)^j[g+1-3j]_u
             +(q^2t)^r[b-r+1]_u\\
 &+aq[g]_u+aq^2(1+u+aq)
            \sum_{j=0}^{r-1}(q^2t)^j[g-2-3j]_u .
\end{aligned}
\end{equation}
Consequently, $\Hh_\pi$ is positive (all its
$q,t,a$-coefficients are nonnegative) if and only if
$b\ge r-1$.

\smallskip
\noindent
To prove the formula, we use only the actions on polynomials
of degrees $2$ and $3$ in the
$\widetilde{\mathbb X}_j$, in particular
\eqref{eq:dual-compensated} and the substitution following it.
Put
\[
 f_1=\frac{(1-q)\widetilde{X}_1^2+
                  q\widetilde{X}_1P_1}{1-u},\ \
 f_2=\frac{(u-q)\widetilde{X}_1^2+
                  q\widetilde{X}_1P_1}{u-1}.
\]
Here $P_j$ are the normalized power sums
\eqref{eq:normalized-power-sums}.
We have $f_1+f_2=\widetilde{X}_1^2$,
$(q^2\widetilde{Y}_1)(f_1)=f_1$ and
$(q^2\widetilde{Y}_1)(f_2)=uf_2$.
Here the braces denote the evaluation $\widetilde{X}_1=1$,
$P_j=1-(-a)^j$, as in Section~\ref{sec:laurent-duality}.
Since $\mu(\pi)=3r+2b$, formula \eqref{eq:positive-normalization} gives
\[
 \Hh_\pi=\coin{(q^3\widetilde{Y}_1)^r
             (\widetilde{X}_1f_1+u^b\widetilde{X}_1f_2)}.
\]
In degree $3$, the same action formulas, using
$\mathcal F_1^+=P_1$ and
$\mathcal F_2^+=(P_1^2+P_2)/2$, give
\[
\begin{aligned}
 &(q^3\widetilde{Y}_1-1)(q^3\widetilde{Y}_1-q^2t)
                         (\widetilde{X}_1 f_1)=0,\\
 &(q^3\widetilde{Y}_1-q)(q^3\widetilde{Y}_1-u^2)
                         (\widetilde{X}_1 f_2)=0 .
\end{aligned}
\]
In fact, the actions from \eqref{eq:dual-compensated}
needed for these two identities are
\[
\begin{aligned}
 (q^3\widetilde{Y}_1)(\widetilde{X}_1^3)
   &=t^2\widetilde{X}_1^3+qt\widetilde{X}_1^2(P_1+\Delta P_1)\\
   &\ \ +\tfrac{q^2}{2}\widetilde{X}_1
       \bigl((P_1+\Delta P_1)^2+P_2+\Delta P_2\bigr),\\
 (q^3\widetilde{Y}_1)(\widetilde{X}_1^2P_1)
   &=qt\widetilde{X}_1^2(P_1+\Delta P_1)
       +q^2\widetilde{X}_1(P_1+\Delta P_1)^2,\\
 (q^3\widetilde{Y}_1)(\widetilde{X}_1P_1^2)
   &=q^2\widetilde{X}_1(P_1+\Delta P_1)^2,\\
 (q^3\widetilde{Y}_1)(\widetilde{X}_1P_2)
   &=q^2\widetilde{X}_1(P_2+\Delta P_2).
\end{aligned}
\]
Here $\Delta P_j=(1-t^j)(q^{-j}-1)\widetilde{X}_1^j$
as in the substitution following \eqref{eq:dual-forward}.
Substitution of the displayed $f_1,f_2$ verifies the
two identities.
The initial values of the two scalar recurrences are
\[
\begin{aligned}
 \coin{\widetilde{X}_1 f_1}
   &=\frac{1+aq}{1-u},&
 \coin{q^3\widetilde{Y}_1(\widetilde{X}_1f_1)}
   &=\frac{(1+aq)(1+q^2(a+t))}{1-u},\\
 \coin{\widetilde{X}_1 f_2}
   &=-\frac{q(a+t)}{1-u},&
 \coin{q^3\widetilde{Y}_1(\widetilde{X}_1f_2)}
   &=-\frac{q^2(a+t)(1+q(a+t^2))}{1-u}.
\end{aligned}
\]
Solving them yields
\begin{equation}\label{eq:positive-two-column-rational}
\begin{aligned}
 \Hh_\pi={}&
  \frac{(1+aq)(1+aq^2)-q^2(a+t)(1+aq)(q^2t)^r}
       {(1-u)(1-q^2t)}\\
 &+\frac{-q(a+t)(1+aq)q^ru^b
              +q^2(a+t)(a+t^2)u^g}
        {(1-u)(1-qt^2)} .
\end{aligned}
\end{equation}
To compare with \eqref{eq:positive-two-column}, combine the
terms there with indices $j=1,\dots,r$ at $a^0$ with the
sum in the second line. This gives
\[
 [g+1]_u+aq[g]_u+
 q^2(a+t)(1+aq)\sum_{j=0}^{r-1}(q^2t)^j[g-2-3j]_u.
\]
Replacing $[g-2-3j]_u$ by $(1-u^{g-2-3j})/(1-u)$ leaves
two geometric sums with ratios $q^2t$ and $(qt^2)^{-1}$.
Summing gives \eqref{eq:positive-two-column-rational}.
If $b\ge r-1$, every index of $[\ ]_u$
in \eqref{eq:positive-two-column} is nonnegative.
If $b<r-1$, the term
$(q^2t)^r[b-r+1]_u$ has negative coefficients at $a^0$;
they cannot cancel, because the difference of the
$q$- and $t$-degrees of its monomials is $r$,
whereas $j<r$ in other $a^0$-terms.
\sq

\smallskip\noindent{\bf Equality of the polynomials.}\
We first compare the specializations and then the polynomials
in all three variables. For the word with exponents $r'\ge1$, $b'\ge0$
(sequence $\pi'$), with $g=2r+b=2r'+b'$, the classical
specializations $q=t$ coincide if and only if
\begin{equation}\label{eq:positive-two-column-collision}
 r=r'\ \ \text{or}\ \ 3(r+r')=2g-1.
\end{equation}
Indeed, at $q=t$ the difference in
\eqref{eq:positive-two-column-rational} comes from the
two powers $(q^2t)^r$ and $q^ru^b$ only, and equality
reduces to
\[
 q^{3r+1}+q^{2g-3r}=q^{3r'+1}+q^{2g-3r'} .
\]
The reduced HOMFLY-PT polynomials of the Coxeter knots,
given by \eqref{eq:jm-homfly}, cannot coincide for diagrams
with different $g$: the smallest $\mathbbm{a}$-degree is
$2g$, since the coefficient of $a^0$ in $\Hh_\pi(q,q,a)$
has constant term $1$.

Suppose $r'>r$ in \eqref{eq:positive-two-column-collision}.
Then $r'-r=2k+1$ with $k\ge0$ and
$b=r+3k+2$, $b'=r-k\ge0$.
Subtracting \eqref{eq:positive-two-column-rational}
for the two diagrams, and using $2r+b=2r'+b'$, gives
\begin{equation}\label{eq:positive-two-column-difference}
\begin{aligned}
 \Hh_\pi-\Hh_{\pi'}={}&
 \frac{q^2(a+t)(1+aq)(q^2t)^r}{u-1}\\
 &\times\biggl(\sum_{j=0}^{2k}(q^2t)^j
      -(q/t)^k\sum_{j=0}^{2k}(qt^2)^j\biggr).
\end{aligned}
\end{equation}
This difference vanishes for $k=0$.
For $k>0$ the second sum with its prefactor has a term
of $t$-degree $-k$, absent from the first, so the difference
does not vanish. Thus among the distinct diagrams of this
family satisfying \eqref{eq:positive-two-column-collision},
the only coincidences of DAHA superpolynomials are
\[
 (r,b)=(r,r+2),\ \ (r',b')=(r+1,r).
\]
Equivalently, their transposes are the two-row diagrams
$(2r+2,r)$ and $(2r+1,r+1)$.
For $r=1$ this is the equality for $(4,1)$ and $(3,2)$
giving $K12n242$ in \cite[Sec.~3.4]{Ch}.

We now relate these polynomial equalities to isotopy of the
Coxeter knots, using Theorem~\ref{thm:jm-homfly} and braid
relations, independently of Theorem~\ref{thm:homfly}.

\begin{theorem}\label{thm:positive-isotopy}
For nonempty diagrams with exactly two columns,
the uncolored DAHA superpolynomials coincide if and only
if the corresponding Coxeter knots are isotopic.
Apart from equal diagrams, the only such pairs are
$(2^r,1^{r+2})$ and $(2^{r+1},1^r)$, $r\ge1$.
\end{theorem}
\proof
The smallest $\mathbbm{a}$-degree of the reduced HOMFLY-PT
polynomial is $2g$, as shown above. Thus isotopy implies
equality of $g$. Equality of the DAHA polynomials also implies equality of
$g$, by the formula for $\deg_q\Hh_\lambda$ following
\eqref{eq:positive-normalization}.
At fixed $g$, \eqref{eq:jm-homfly} and
\eqref{eq:positive-normalization} give the same factor
$q^{-g}(-a)^g$ for both specializations at $q=t$. Hence
isotopy implies \eqref{eq:positive-two-column-collision}.
We shall distinguish the remaining cases by braid conjugacy
and the knot signature.
For $\lambda=(2^r,1^b)$, put
$\Delta=\sigma_1\sigma_2\sigma_1$ in the three-strand braid
group. Before applying the mirror in \eqref{eq:general-signed-JM},
the braid is
\begin{equation}\label{eq:positive-b3}
 L_2^r L_1^b\sigma_1\sigma_2
   =\Delta^{2r}\sigma_1^{m}\sigma_2,\ \
 m=2(b-r)+1=2g-6r+1 ,
\end{equation}
since $L_2L_1=\Delta^2$ is central.

Let $r'>r$ in the nontrivial case,
so $r'=r+2k+1$, $b=r+3k+2$, $b'=r-k$, as above.
The exponents in \eqref{eq:positive-b3} are
$m=6k+5$ and $m'=-6k-1$.
For $m\ge5$ one has the braid conjugacy
\[
 \sigma_1^{-2}(\sigma_1^m\sigma_2)\sigma_1^2
  =\Delta^2\sigma_1^{m-4}\sigma_2^{-1},
\]
which follows from $\Delta^2=\sigma_1^2\sigma_2\sigma_1^2\sigma_2$.
For $k=0$, conjugating by $\Delta$ and cyclically permuting
the factors gives exactly the braid for $r'=r+1$,
so the knots are isotopic.

For $k>0$ the signatures of the two knots differ.
By \cite[Theorem~2.6(iv)]{Erle}, the signature of the closure of
$\Delta^{2h}\sigma_1^{-p}\sigma_2^s$ for $p,s>0$ is $p-s-4h$.
The first braid is conjugate to
$\Delta^{2(r+1)}\sigma_1^{-1}\sigma_2^{6k+1}$,
and the second is
$\Delta^{2(r+2k+1)}\sigma_1^{-6k-1}\sigma_2$.
Their signatures are respectively $-4r-6k-4$ and
$-4r-2k-4$ (both signs change upon mirroring).
They are not isotopic. Together with
\eqref{eq:positive-two-column-difference} and the
degree formula following \eqref{eq:positive-normalization},
this proves the theorem.
\sq

\smallskip\noindent{\bf Examples.}\
For $K12n242$, the four diagrams $(3,2)$, $(2,2,1)$,
$(4,1)$ and $(2,1,1,1)$ are known to give isotopic
Coxeter knots (\cite[Secs.~3.4, 6.4]{Ch}).
The corresponding words are, respectively,
$YXYX^3$, $Y^2XYX^2$, $YX^3YX^2$, $YXY^3X^2$.
The four uncolored normalized polynomials coincide,
by the transposition theorem of \cite[Sec.~3.5]{Ch}
and Theorem~\ref{thm:positive-isotopy}.
Before mirroring, the four positive braids reduce by
braid relations, cyclic conjugations and positive Markov
destabilizations to $\sigma_1^7\sigma_2\sigma_1^3\sigma_2$.
The numbers of destabilizations, in the order above, are
$1,0,2,0$.
For each of the four elliptic paths the planar diagram
reduces by Reidemeister moves to a diagram of the
closure of $(\sigma_1^7\sigma_2\sigma_1^3\sigma_2)^\dag$,
the Coxeter knot in our convention.
The pairs of winding numbers of the elliptic paths,
including the final $Y$, are $(4,3),(3,4),(5,3),(3,5)$, so isotopy
of the corresponding knots does not require even
the same winding numbers up to transposition.

For comparison, take $(4,4)$ and $(7,1)$
(the transposes of $(2^4)$ and $(2,1^6)$).
The words for the two-column diagrams are $Y^4X^3$
and $YXY^6X^2$. Their classical specializations
agree by \eqref{eq:positive-two-column-collision}, but
the difference of their DAHA superpolynomials in
this order is
\[
 q^4(a+t)(t-q)(1+aq)(1+qt+q^2t^2).
\]
The signatures before mirroring are
$-10$ and $-14$ by the proof of
Theorem~\ref{thm:positive-isotopy}, so they are
not isotopic. In particular their DAHA polynomials
distinguish these knots with the same HOMFLY-PT polynomial.
The polynomial for $(2^4)$ has negative coefficients,
whereas that for $(2,1^6)$ is positive by
\eqref{eq:positive-two-column}.

\smallskip\noindent{\bf Beyond two columns.}\
Consider the words
\[
 YX^3Y^3XYX^2,\ \ YX^2Y^2XY^4X^2.
\]
They give the diagrams $(5,2,2,2,1)$ and $(4,2,2,1^4)$,
respectively, each with $12$ boxes. Applying the action formulas
of Section~\ref{sec:action-formulas} at each letter of these two
words and evaluating gives the following exact difference of
the normalized DAHA superpolynomials:
\[
\begin{aligned}
 &-q^5t(q-t)(a+t)(1+aq)\bigl(aq^2(1+qt+q^2t^2)\\
 &\hspace{33mm} +1+qt+q^2t^2+q^3t^3+q^4t^4\bigr).
\end{aligned}
\]
Thus the HOMFLY-PT polynomials of the Coxeter knots coincide
by \eqref{eq:jm-homfly}, but their DAHA superpolynomials differ.
The knots are nonisotopic, as follows by counting
representations of their knot groups.

For the closure of a braid on $n$ strands the
homomorphisms of its knot group into a finite group $G$
are given by the $n$-tuples $(h_1,\ldots,h_n)\in G^n$ of images of
meridians fixed by the Artin action of the braid.
Here $\sigma_j$ acts on the pair $(h_j,h_{j+1})$ by
$(h_jh_{j+1}h_j^{-1},h_j)$, and $\sigma_j^{-1}$ sends the pair to
$(h_{j+1},h_{j+1}^{-1}h_jh_{j+1})$.
For the two words the Coxeter braids
before mirroring in \eqref{eq:general-signed-JM} are
\[
 L_5L_2^3L_1\sigma_1\cdots\sigma_5,\  L_4L_2^2L_1^4\sigma_1\cdots\sigma_4 ,
\]
on six and five strands, respectively.
Take $G=\mathrm{PSL}_2(\mathbb F_7)$.
It has two conjugacy classes of elements of order $7$,
each of size $24$, represented by the images of
$\left(\begin{smallmatrix}0&1\\6&2\end{smallmatrix}\right)$ and
$\left(\begin{smallmatrix}0&1\\6&5\end{smallmatrix}\right)$.
For either class, applying the above pair substitutions
to all tuples in that class, the numbers of fixed tuples are
$192$ and $24$, respectively. More explicitly, fixing
the first entry to a representative of the class
leaves eight and one fixed tuples, respectively;
conjugation accounts for the factor $24$.
Isotopy of oriented knots preserves the conjugacy class
of a meridian, up to inversion if the orientation is reversed.
The union of the two classes in $G$ is invariant under
inversion. Thus, these different counts ($384$ and $48$)
distinguish the knots with or without orientation.
\smallskip

\noindent{\bf Conclusion.}
The dramatic extension in this paper
of the class of knots  where
DAHA construction can work results in various questions. 
One of the main is the connection of $\mathfrak{H}_\pi$
to Khovanov-Rozansky reduced polynomials. Generally, the
positivity is required, which was systematically addressed in
for positive Coxeter knots in \cite{Ch}. The isotopic invariance
of  $\mathfrak{H}_\pi$ is an important part of it. This does not
hold for non-positive DAHA superpolynomials. Moreover, we have some
evidence that it can be rather connected with the Legendrian isotopy.
Let us collect here what we know by now. 
\smallskip

We found $26$ distinct pairs of different uncolored DAHA
superpolynomials corresponding to isotopic knots. Both
superpolynomials in every pair have negative coefficients,
in agreement with our conjecture concerning positivity
and coincidence with reduced KhR. These examples go beyond
pretzels. For instance, $8_{12}$ is the first non-pretzel
knot in the knot tables \cite[Sec.~5]{DM}.

For at least $11$ of these $26$ pairs, the corresponding
knots are {\sf\em Legendrian nonsimple}, i.e., admit
nonisotopic Legendrian representatives with the same
Thurston--Bennequin and rotation numbers
\cite{Chek,ENV,Ng,LSU}. They include $m(5_2)$, the mirror
of $5_2$, Chekanov's first example. Six are Legendrian
simple, including $4_1$ and $5_2$ itself \cite{EH,ENV}.
For two of the remaining nine, $8_7$ (in the corresponding
chirality) and $8_9$, the results of \cite{PS} suggest
Legendrian nonsimplicity. The precise connection with
Legendrian isotopy remains unclear.

We however conjecture that two words giving isotopic knots have
the same uncolored DAHA superpolynomial if both
superpolynomials are positive. Indeed, by our conjecture
on positivity, both would give the reduced KhR polynomial
of the same knot after the change of variables
\eqref{eq:khr-variables} and normalization. The normalization
in Theorem~\ref{thm:general-duality}(ii) then gives
$\Hh_\pi=\Hh_{\pi'}$.
\smallskip

There is nothing new about negativity of the colored 
DAHA superpolynomials. The first example was 
for trefoil colored by $(2,1)$ in \cite{CJ}. In this paper
DAHA superpolynomials were defined for torus knots and any
colors (Young diagrams). The DAHA-Jones polynomials were defined
there for any weights in any reduced root systems. This particular
paper and \cite{Ch} are devoted only to minuscule weights. 
DAHA superpolynomials for links are generally non-positive too;
see \cite{ChD2}. Switching to the non-reduced Khovanov-Rozansky
theory, the positivity of the corresponding DAHA series becomes
much more common. However, this paper is an indication that 
the topological invariance of the DAHA-superpolynomials and
related ones can be subtle. 

\appendix
\section{Proof of Theorem~\ref{thm:homfly}}
\label{sec:homfly-proof}
For a signed word
$\tW_\pi=Y^{b_1}X^{c_1}\cdots Y^{b_s}X^{c_s}$, we prove
\eqref{eq:general-signed-HOMFLY} for any choice of
the perturbation and cuts of Section~\ref{sec:path-to-knot}.
Throughout this proof we put
\[
 q=t=Q^2,\ \ a=-\mathbbm{a}^2,\ \ \mathbbm{z}=Q-Q^{-1}
\]
and use the reduced HOMFLY-PT polynomial $P_K$ of
Section~\ref{sec:homfly-conjecture}.

First we identify the actions of $\widetilde{X}_1$ and
$t\widetilde{Y}_1$ of Section~\ref{sec:action-formulas},
up to explicit factors, with adding a longitude and a meridian
to an arc in a solid torus. The relative skein of the annulus
allows us to compute the HOMFLY-PT polynomial of its closure.
We then identify the resulting knot with $K(\pi)$ by an isotopy.
It is here that we use the last two steps $XY$ in the elliptic
path for $\pi$.

\smallskip\noindent{\bf The annular skein.}\
We work over $\mathbb Q(Q,\mathbbm{a})$ in Morton's relative
HOMFLY-PT skein of the thickened annulus
\cite[Sec.~4]{MortonMurphy}, with one input on the inner
boundary and one output on the outer one. Its elements
are linear combinations of oriented framed tangle diagrams
modulo planar isotopy, Reidemeister moves of types II, III
and the framed skein relations. Closed components are allowed.
To multiply two diagrams, put them in successive concentric
annuli and join the output of the first to the input of the
second. The skein relation is
$L_+-L_-=\mathbbm{z}L_0$, where the subscripts denote a positive
crossing, a negative crossing and the oriented smoothing.
A positive or negative curl contributes $\mathbbm{a}$ or
$\mathbbm{a}^{-1}$, respectively, and a disjoint trivial
circle contributes $(\mathbbm{a}-\mathbbm{a}^{-1})/\mathbbm{z}$.
In Morton's notation $s=Q$, $v=\mathbbm{a}^{-1}$.
As in Section~\ref{sec:path-to-knot}, a crossing is
positive if the determinant of the tangent
vectors of the underpassing and overpassing arcs, in
that order, is positive. Thus we reflect Morton's planar
diagrams, and positive longitudinal winding is clockwise.

Write $1$ for the radial arc and $X$ for the relative arc
with one clockwise turn. Its inverse has one
counterclockwise turn.
These diagrams have their framing in the plane of the annulus.
Multiplication by $X$ will correspond to prepending the
letter $X$ of $\tW_\pi$. The closed skein is defined
by the same relations, without the two marked points.
For an element $c$ of the closed skein let $\ell(c),r(c)$
be its placements below and above $1$, respectively.
They define homomorphisms from the closed skein to
the relative skein. Multiplication by $\ell(c)$ or $r(c)$
places $c$ below or above an arbitrary relative tangle.
The relative skein is commutative and spanned by
$\ell(c)X^d$ ($d\in\mathbb Z$) by
\cite[Thm.~4.1]{MortonMurphy}.
For $m>0$, let $C_m^\pm$ be the annular closures of
$\sigma_1^{\pm1}\cdots\sigma_{m-1}^{\pm1}$ on $m$ strands
winding clockwise, and $C_{-m}^\pm$ the closures with the
orientations of all strands reversed. Here $\sigma_j$ are
the Artin braid generators.
The annular power sums $p_m$ ($m\ne0$) are
characterized by the series identity \cite[Thm.~2]{MortonPowerSums}
\begin{equation}\label{eq:relative-power-sums}
 \exp\left(\sum_{m>0}(Q^m-Q^{-m})p_{\pm m} w^m/m\right)
   =1+\mathbbm{z}\sum_{m>0}C_{\pm m}^+ w^m
\end{equation}
in both orientations, with $w$ a formal variable.
Its inverse is $1-\mathbbm{z}\sum_{m>0}C_{\pm m}^-w^m$
(\cite[Cor.~5]{MortonPowerSums}).

To interpret the substitution for $P_m$ in
\eqref{eq:universal-operators}, we need Morton's identity
\cite[Thm.~4.2]{MortonMurphy}
\begin{equation}\label{eq:relative-shift}
 \ell(p_m)-r(p_m)=(Q^m-Q^{-m})X^m .
\end{equation}
For $m<0$ apply the orientation-preserving symmetry
$(r,\theta,z)\mapsto(r,-\theta,-z)$ in cylindrical coordinates
of the thickened annulus (with the endpoints adjusted in
a narrow sector). It exchanges $\ell,r$ and reverses
the winding, giving the negative-index formula.

\smallskip\noindent{\bf DAHA formulas at 
\mathversion{bold}{$q=t$}.}\
Use the power sums
$P_m=(1-t^m)\sum_{j=1}^N\widetilde{\mathbb X}_j^m$ of
\eqref{eq:normalized-power-sums}, where
$\widetilde{\mathbb X}_j=t^{(N-1)/2}\mathbb X_j$ and
$\widetilde{X}_1=\widetilde{\mathbb X}_1$. As in
Section~\ref{sec:action-formulas}, treat $P_m$ ($m\ne0$)
and $\widetilde{X}_1$ as independent symbols
and put $\mathbf P=(P_m)_{m\ne0}$. Recall the polynomials
$\mathcal F_j^\pm$ of \eqref{eq:F-definition}, with generating
series
\[
 \sum_{j\ge0}\mathcal F_j^\pm(\mathbf P)w^j
 =\exp\left(\sum_{m>0}P_{\pm m}w^m/m\right).
\]
At $q=t$, the formulas \eqref{eq:dual-compensated} and
\eqref{eq:universal-operators} give
\begin{equation}\label{eq:specialized-relative-action}
\begin{aligned}
 (t\widetilde{Y}_1)(\widetilde{X}_1^d)
 &=\sum_{j=1}^d\widetilde{X}_1^j
   \mathcal F^+_{d-j}(\mathbf P+\Delta\mathbf P)&& (d>0),\\
 (t\widetilde{Y}_1)(\widetilde{X}_1^{-d})
 &=\mathbbm{a}^2\sum_{j=0}^d\widetilde{X}_1^{-j}
   \mathcal F^-_{d-j}(\mathbf P+\Delta\mathbf P)&& (d\ge0),\\
 (t\widetilde{Y}_1)(f(\mathbf P)\widetilde{X}_1^d)
 &=f(\mathbf P+\Delta\mathbf P)
   (t\widetilde{Y}_1)(\widetilde{X}_1^d)&& (d\in\mathbb Z).
\end{aligned}
\end{equation}
Here $f$ is any polynomial in the formal power sums and
$\Delta\mathbf P=((Q^m-Q^{-m})^2\widetilde{X}_1^m)_{m\ne0}$.
Define an algebra homomorphism from the polynomial
algebra in the symbols $P_m$ and the Laurent variable
$\widetilde{X}_1$ over $\mathbb Q(Q,\mathbbm{a})$
to the relative skein by
\begin{equation}\label{eq:relative-map}
 \widetilde{X}_1\mapsto \mathbbm{a}X,\ \
 P_m\mapsto -(Q^m-Q^{-m})\mathbbm{a}^m\ell(p_m).
\end{equation}
This is well defined since the relative skein is commutative
and $X$ is invertible. By \eqref{eq:relative-shift},
\[
 P_m+(Q^m-Q^{-m})^2\widetilde{X}_1^m
   \longmapsto -(Q^m-Q^{-m})\mathbbm{a}^mr(p_m).
\]
Thus replacing $\mathbf P$ by $\mathbf P+\Delta\mathbf P$
moves the closed components from below the arc to above it.
By \eqref{eq:relative-power-sums} and its inverse,
\[
 \mathcal F_m^+(\mathbf P)\mapsto -\mathbbm{z}\mathbbm{a}^m\ell(C_m^-),
 \ \
 \mathcal F_m^-(\mathbf P)\mapsto \mathbbm{z}\mathbbm{a}^{-m}\ell(C_{-m}^+)
 \ \  (m>0).
\]
These formulas hold with $r$ instead of $\ell$ if
$\mathbf P$ is replaced by $\mathbf P+\Delta\mathbf P$.
We will identify $\mathbbm{a}^{-2}t\widetilde{Y}_1$ with
the action of prepending the positive meridian.

\smallskip\noindent{\bf The meridian.}\
Regard the thickened annulus as an unknotted solid torus.
The input $p$ and output $p'$ have counterclockwise
longitudes $0,\delta$, with $\delta>0$ small. We measure
the winding of an open arc relative to the short arc from
$0$ to $\delta$, with clockwise winding positive. Thus
$X$ has winding $1$.
An action of a boundary loop based at $p$ is obtained by
compressing the tangle into a smaller solid torus
in the interior, tracing the loop in the collar from $p$
to the compressed input, and joining the compressed output
to $p'$ by a normal segment. Along the loop, decrease the
outward normal coordinate strictly. We first consider
the underlying unframed tangles. We check the framing below
by calculating the change of self-writhe for the meridian
and its inverse. A homotopy of based loops in the boundary with $p'$
deleted lifts to an isotopy of the arcs so obtained. Distinct
times give distinct normal coordinates, and avoidance of $p'$
keeps the output segment disjoint. Reparametrizing the collar
shows that successive actions correspond to concatenation.
The longitude is traced in a narrow inner annular band,
so prepending it is multiplication by $X$ (radial nesting).

The positive meridian goes radially out below the old
tangle and returns radially in above it. Write $Y$ for this
action, with blackboard framing on the added arcs.
Choose outgoing and returning branches at longitudes
$0,\epsilon$, the compressed input at $2\epsilon$,
where $0<2\epsilon<\delta$. The loop stays on the same
side of $p'$ as the unperturbed meridian. On $X^d$ draw
all spiral turns in an inner band and extend its final
portion radially to $p'$ outside this band, with angle
between $2\epsilon$ and $\delta$. Thus only the spiral
turns meet the meridional branches.

For $d\in\mathbb Z$ and $c$ in the closed skein the framed
skein relation gives
\begin{equation}\label{eq:relative-meridian}
\begin{aligned}
 Y(X^d)&=\mathbbm{a}^{-2}\left(X^d-\mathbbm{z}\sum_{j=1}^{d-1}X^j
              r(C_{d-j}^-)\right)&& (d>0),\\
 Y(X^{-d})&=X^{-d}+\mathbbm{z}\sum_{j=0}^{d-1}X^{-j}
              r(C_{-(d-j)}^+) && (d\ge0),\\
 Y(\ell(c)X^d)&=r(c)Y(X^d)&& (d\in\mathbb Z).
\end{aligned}
\end{equation}

\begin{figure}[ht]
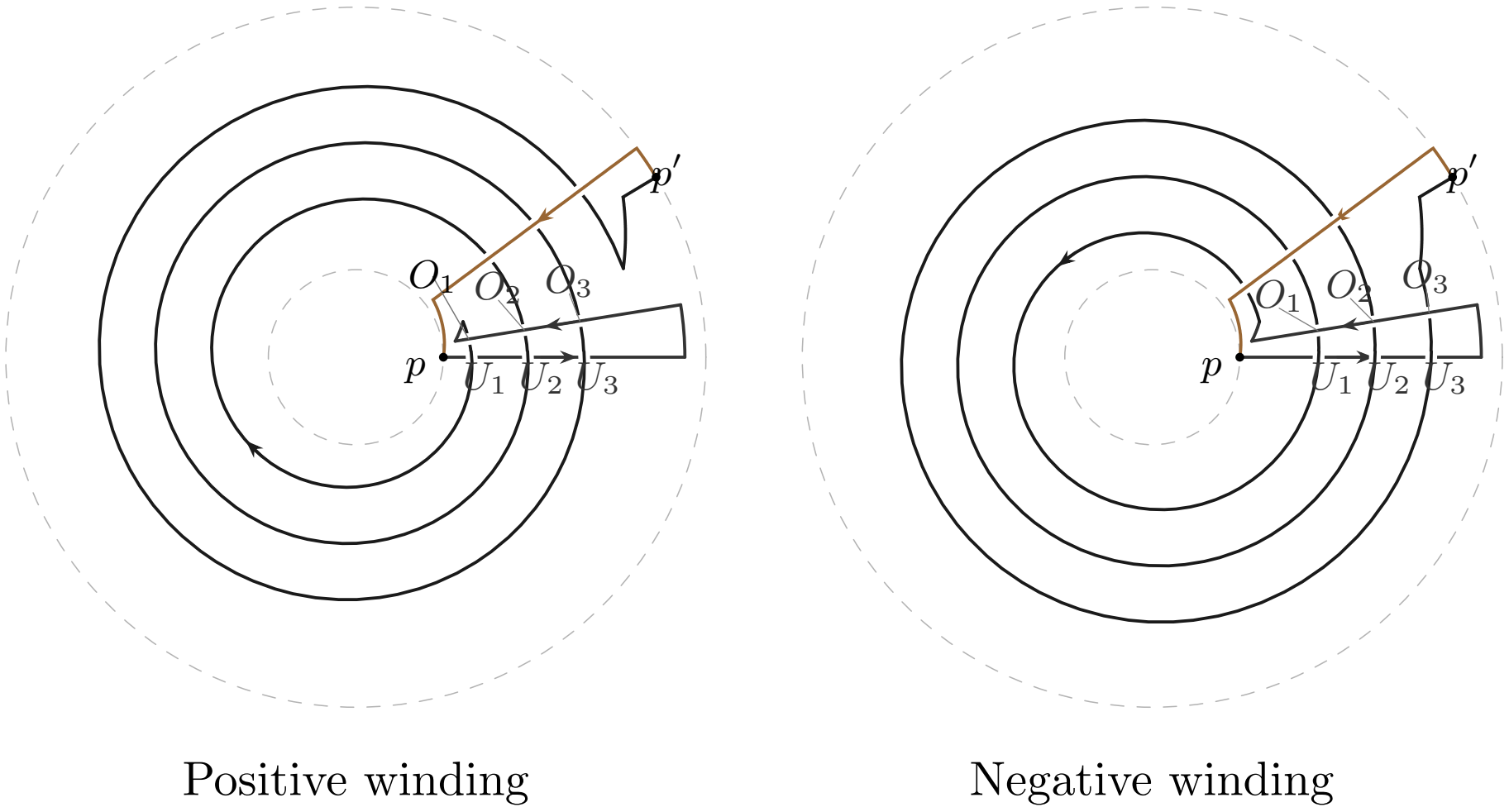

\centering

\caption{The meridian followed by $X^3$ and $X^{-3}$.
The brown arc is the cap above the relative tangle.}
\label{fig:meridian}
\end{figure}

\begin{figure}[ht]
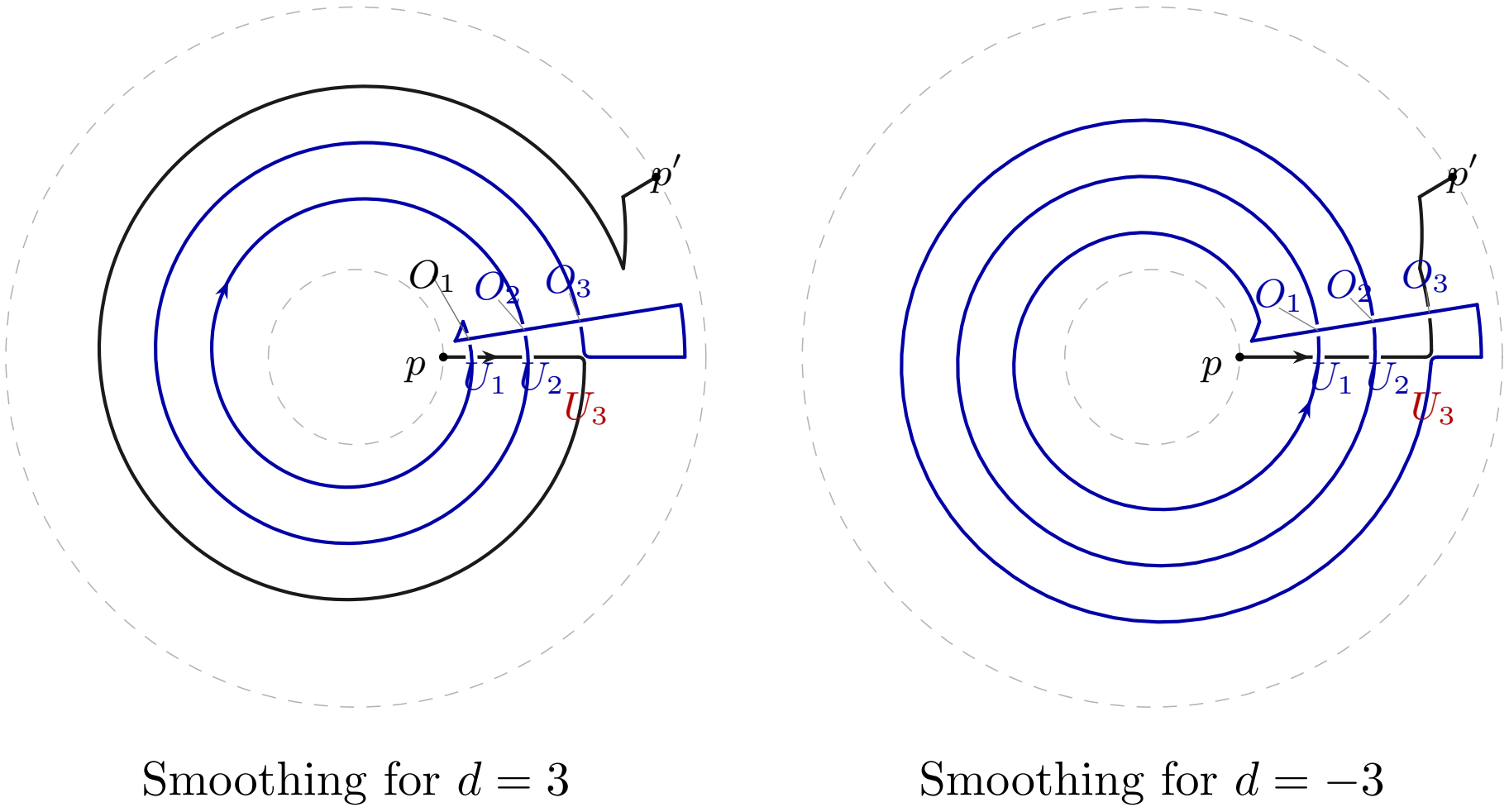

\centering
%
\caption{The oriented smoothing at $U_3$ in the two diagrams.
The blue closed component is above the black open arc.}
\label{fig:smoothing}
\end{figure}

We prove \eqref{eq:relative-meridian} using
Figure~\ref{fig:meridian} (drawn for $d=3$). For $d\ge2$ label
the crossings on the outward branch
$U_1,\ldots,U_d$ from the inner to the outer rim.
On the return branch they are $O_d,\ldots,O_1$.
Along the positive spiral the order is
$O_1U_1\cdots O_dU_d$, with the first pair near the start
of the first turn. All $2d$ crossings are negative.
Switch $U_d$, using the framed skein relation. The switched
$U_d,O_d$ cancel by Reidemeister II, leaving $Y(X^{d-1})X$.
The smoothing at $U_d$ (Figure~\ref{fig:smoothing}) has
open winding $1$ and closed winding $d-1$, with the
closed component passing over the open arc at
each $U_i$ ($i<d$). Its self-crossings are $O_1,\ldots,O_d$.
The first and last ($O_1,O_d$) bound empty
contractible negative curls, near the input and outer
turn respectively. Removing them gives $\mathbbm{a}^{-2}$ and
leaves the braid closure $C_{d-1}^-$. Indeed, cut the annulus
outside the narrow crossing sector and straighten the
returning strand that crosses the others successively
at $O_2,\ldots,O_{d-1}$. The smoothing is therefore
$\mathbbm{a}^{-2}Xr(C_{d-1}^-)$. Thus
\[
 Y(X^d)=XY(X^{d-1})
        -\mathbbm{z}\mathbbm{a}^{-2}Xr(C_{d-1}^-)
 \ \ (d\ge2).
\]
For $d=1$ the two original crossings are empty negative
curls on the open arc, so $Y(X)=\mathbbm{a}^{-2}X$.
The recursion proves the first identity by induction.

For the spiral $X^{-d}$, $d\ge1$, label the crossings on each
branch in the same way. Their order along the spiral is
$U_1O_1\cdots U_dO_d$, the first pair near the end of
the first turn. All crossings are positive. Switch $U_d$
and cancel its pair with $O_d$, leaving
$Y(X^{-(d-1)})X^{-1}$. The smoothing has open winding zero
and closed winding $-d$, the latter over the former at
$U_i$ ($i<d$) and $O_d$. Its self-crossings
$O_1,\ldots,O_{d-1}$ give the positive cycle on $d$
strands of the reversed orientation, without curls.
The smoothing is $r(C_{-d}^+)$. Consequently
\[
 Y(X^{-d})=X^{-1}Y(X^{1-d})+\mathbbm{z}r(C_{-d}^+)
 \ \ (d\ge1).
\]
There are no crossings for $d=0$, so $Y(1)=1$.
This proves the second identity.


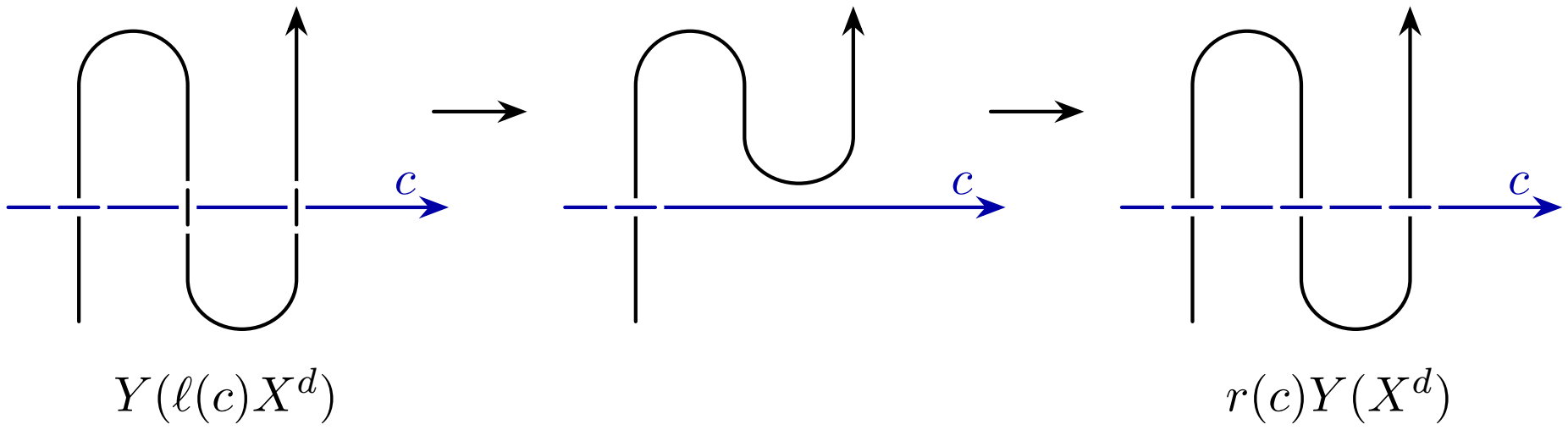
\begin{figure}[ht]
\centering
\begin{tikzpicture}[x=.85cm,y=.85cm,line cap=round,
  >=Stealth,thick]
\foreach \j in {0,1,2}{
 \begin{scope}[xshift={4.35*\j cm}]
 \path[use as bounding box] (-.45,-1.95) rectangle (4.15,2.0);
 \draw[blue!65!black,->] (-.35,0)--(3.70,0);
 \ifnum\j=1
  \draw[->] (.30,-1.05)--(.30,1.12)
   to[out=90,in=180] (.80,1.62)
   to[out=0,in=90] (1.30,1.12)--(1.30,.65)
   to[out=-90,in=-180] (1.80,.22)
   to[out=0,in=-90] (2.30,.65)--(2.30,1.85);
 \else
  \draw[->] (.30,-1.05)--(.30,1.12)
   to[out=90,in=180] (.80,1.62)
   to[out=0,in=90] (1.30,1.12)--(1.30,-.66)
   to[out=-90,in=-180] (1.80,-1.12)
   to[out=0,in=-90] (2.30,-.66)--(2.30,1.85);
 \fi
 \draw[white,line width=4pt] (.12,0)--(.48,0);
 \draw[blue!65!black] (.12,0)--(.48,0);
 \ifnum\j=0
  \foreach \x in {1.30,2.30}{
   \draw[white,line width=4pt] (\x,-.16)--(\x,.16);
   \draw (\x,-.16)--(\x,.16);
  }
 \fi
 \ifnum\j=2
  \foreach \x in {1.30,2.30}{
   \draw[white,line width=4pt] (\x-.18,0)--(\x+.18,0);
   \draw[blue!65!black] (\x-.18,0)--(\x+.18,0);
  }
 \fi
 \node[blue!65!black,font=\small,anchor=west] at (3.02,.22) {$c$};
 \ifnum\j=0
  \node[font=\small,anchor=north] at (1.65,-1.30)
       {$Y(\ell(c)X^d)$};
 \fi
 \ifnum\j=2
  \node[font=\small,anchor=north] at (1.65,-1.30)
       {$r(c)Y(X^d)$};
 \fi
 \end{scope}
}
\draw[->] (3.56,.88)--(4.42,.88);
\draw[->] (8.68,.88)--(9.54,.88);
\end{tikzpicture}
\caption{Sliding the common turn past a strand of the closed
diagram $c$. The two overcrossings cancel and are restored
as undercrossings.}
\label{fig:coefficient-slide}
\end{figure}

For the last identity in \eqref{eq:relative-meridian},
place $c$ in a narrow annular band between the input and
the spiral turns. Choose the
meridional branches away from the crossings of $c$ and
straighten its strands there. The inward meridional
branch and the original radial arc cross the strands of
$c$ in opposite directions, both
above $c$. Move their common turn past those strands,
by successive Reidemeister II moves. The only remaining
crossings between $c$ and the open arc are at the outward
branch, with $c$ above. Lift $c$ above the open tangle and
restore the turn below $c$, giving $r(c)Y(X^d)$.
Figure~\ref{fig:coefficient-slide} shows the two
Reidemeister moves for a single strand of $c$. Apply them
successively to all its strands in the sector.
Closed braid diagrams in the two orientations and their
products suffice for the power sums in
\eqref{eq:relative-map}.

For the inverse action, keep the compressed input at angle
$2\epsilon$ and the output at $\delta$, beyond the meridional
branches at $0,\epsilon$ as above. These endpoint placements
are obtained by an angular shear in the collar, keeping the
final radial connector outside the old spiral band.
Reversing the boundary loop gives the inverse on
unframed relative tangles. To check the framing, let $d$ be
the winding of the open arc. Each branch of a positive
meridian contributes $-d$
to its self-writhe, by counting the signed passages across
the longitude of the branch.
For the reverse meridian the two branches exchange their
over- and underpasses, so the self-writhe added is $2d$.
The branches themselves have no self-crossings. Close the arc
with a fixed external cap to measure its framing by the
self-linking number. The changes cancel, since the winding
and hence the crossing sum with the cap are unchanged.
The closed components keep their framings. Thus reversing
the loop gives the inverse action in the framed skein too.

Substitute \eqref{eq:relative-map} and the formulas
following it in \eqref{eq:specialized-relative-action}.
For $d>0$ the first DAHA formula maps to
\[
 \mathbbm{a}^d\left(X^d-\mathbbm{z}\sum_{j=1}^{d-1}
      X^jr(C_{d-j}^-)\right)=\mathbbm{a}^{d+2}Y(X^d).
\]
For $d\ge0$ the second maps to
\[
 \mathbbm{a}^{2-d}\left(X^{-d}+\mathbbm{z}\sum_{j=0}^{d-1}
      X^{-j}r(C_{-(d-j)}^+)\right)=\mathbbm{a}^{2-d}Y(X^{-d}).
\]
Dividing by $\mathbbm{a}^{2}$ gives in each case $Y$
applied to the image of $\widetilde{X}_1^d$ or
$\widetilde{X}_1^{-d}$. The third identity in
\eqref{eq:relative-meridian} accounts for the substitution
in the coefficients $f(\mathbf P)$. Thus
\eqref{eq:relative-map} intertwines
$\mathbbm{a}^{-2}t\widetilde{Y}_1$ with $Y$.
Both actions are invertible, so it intertwines their
inverses as well, without requiring injectivity.
This proves the correspondence for both signs of the
powers of $X,Y$ in $\tW_\pi$.

\smallskip\noindent{\bf Evaluation and normalization.}\
Close the relative arc with a cap above the entire annular
diagram, going from the outer to the inner rim. Divide
the framed evaluation by the unknot value
$(\mathbbm{a}-\mathbbm{a}^{-1})/\mathbbm{z}$.
The closure of $X^d$ ($d\in\mathbb Z$) is an unknot, since
starting at the cap we first meet each crossing on its upper
arc.
Its writhe is $-d$, since a clockwise spiral crosses
an inward radial cap with negative sign, and the opposite
winding reverses these signs. Thus the normalized framed
value is $\mathbbm{a}^{-d}$. A closed element placed below
the relative arc splits from the closure of the latter.
The closure of $C_{\pm m}^+$ ($m>0$) is an unknot
(by successive braid destabilizations), with writhe
$m-1$ in both orientations. Its framed value is
\[
 (\mathbbm{a}-\mathbbm{a}^{-1})\mathbbm{a}^{m-1}/\mathbbm{z}.
\]
Evaluating the right-hand side of
\eqref{eq:relative-power-sums} gives
$(1-\mathbbm{a}^{-1}w)/(1-\mathbbm{a}w)$.
For closed elements the framed evaluation is multiplicative
under radial nesting, since diagrams in disjoint annular
bands split by a vertical displacement in $S^3$.
Taking logarithms shows that $p_m$ has framed value
\[
 \frac{\mathbbm{a}^{|m|}-\mathbbm{a}^{-|m|}}
      {Q^{|m|}-Q^{-|m|}}\ \ (m\ne0).
\]
Consequently, under \eqref{eq:relative-map},
the normalized framed closure evaluates every
$\widetilde{X}_1^d$ to $1$ and every $P_m$ to
$1-\mathbbm{a}^{2m}$, for either sign of $m$.
By linearity and the splitting of the closed diagrams,
it coincides with the DAHA evaluation at
$\widetilde{X}_1=1$, $P_m=1-\mathbbm{a}^{2m}$.

We now compute the writhe of the annular diagram obtained
from $\tW_\pi$. Recall from Section~\ref{sec:signed-stabilization}
that
\[
 \nu(\pi)=\sum_{r=1}^s b_r,\ \
 \deg_X(\pi)=\sum_{r=1}^s c_r,\ \
 \mu(\pi)=\sum_{r=1}^s b_r\sum_{h=r}^s c_h .
\]
The letters act from right to left. Prepending $X^{\pm1}$
adds no crossing. Just before prepending $Y^{b_r}$ the
winding of the open arc is $\sum_{h=r}^s c_h$.
Each positive meridian contributes minus this number on
each of its two branches. Indeed, the compressed endpoints
lie on the same side of each branch in the small angular
sector, so the signed number of passages across either
longitude is the winding. The crossings of a clockwise
turn with the outward lower branch and the inward upper
branch are both negative. A negative meridian reverses
both signs. Summing gives writhe $-2\mu(\pi)$ before closure.

Draw the cap above the arc as an inward radial graph with
angle in a small sector containing the two endpoint angles.
Near both endpoints let it approach the open arc from the
same angular side. The signed number of interior crossings
with the cap is $-\deg_X(\pi)$. Indeed, subtract the angle
of the cap at the same radius from a continuous lift of the
angle along the arc. The difference changes by
$-2\pi\deg_X(\pi)$, and each increasing passage through
a multiple of $2\pi$ is a positive crossing. The convention
at the endpoints excludes any extra crossing there.
Thus the total writhe of the closed diagram is
\[
 w=-2\mu(\pi)-\deg_X(\pi).
\]

Write $\operatorname{ev}$ for evaluation at
$\widetilde{X}_1=1$, $P_m=1-\mathbbm{a}^{2m}$.
By \eqref{eq:all-rank-stabilization} and the action formulas
in Section~\ref{sec:action-formulas},
\[
\begin{aligned}
 &\operatorname{ev}\Bigl(
 (\mathbbm{a}^{-2}t\widetilde{Y}_1)^{b_1}\widetilde{X}_1^{c_1}\cdots
 (\mathbbm{a}^{-2}t\widetilde{Y}_1)^{b_s}\widetilde{X}_1^{c_s}(1)\Bigr)\\
 &\ \ =Q^{2\nu(\pi)}\mathbbm{a}^{-2\nu(\pi)}
 \widetilde{\mathfrak{H}}_\pi(Q^2,Q^2,-\mathbbm{a}^2).
\end{aligned}
\]
By \eqref{eq:relative-map}, each $\widetilde{X}_1$ contributes
the factor $\mathbbm{a}$ in addition to the winding $X$.
Thus the left-hand side is $\mathbbm{a}^{\deg_X(\pi)}$
times the framed evaluation divided by the unknot value.
Multiplying it by
$\mathbbm{a}^{-\deg_X(\pi)-w}=\mathbbm{a}^{2\mu(\pi)}$
gives the reduced HOMFLY-PT polynomial of the annular closure,
namely
\begin{equation}\label{eq:relative-closure-homfly}
 Q^{2\nu(\pi)}\mathbbm{a}^{2(\mu(\pi)-\nu(\pi))}
 \widetilde{\mathfrak{H}}_\pi(q=Q^2,t=Q^2,a=-\mathbbm{a}^2).
\end{equation}
It remains to identify the knot.

\smallskip\noindent{\bf From the elliptic path to the annulus.}\
We first realize the planar diagram of
Section~\ref{sec:path-to-knot} on a collar of an unknotted
torus. We then use the appended $Y$ to separate the relative
arc from its cap. Recall the elliptic path
\[
 Y^{b_1}X^{c_1}\cdots Y^{b_s}X^{c_s-1}XY
\]
in the covering coordinates $(x,y)$, with $X$ horizontal
and $Y$ vertical. Read the unit steps from left to right.
Displace the intermediate vertices by small positive
offsets in both coordinates, strictly increasing in the
order of traversal. Only the penultimate vertex is moved
to the left and up. On the torus the endpoints coincide.
At each crossing the later arc passes above the earlier one.

Take the offsets smaller than $1/20$. Choose the vertical and
horizontal cuts outside the strips of width $1/20$ on either
side of $x=0$ and $y=0$, respectively, modulo one.
Take the cuts away from vertices and double points, with their
intersection off the elliptic path. This is possible since the
path has finitely many segments. For sufficiently small generic
offsets one can use the translation of
Section~\ref{sec:path-to-knot}. In the square join the points
on opposite sides, putting the horizontal segments below the
square and the vertical ones above it.

\smallskip\noindent{\bf The unknotted torus.}\
We describe the torus realizing these crossing conventions.
In the plane of the horizontal coordinate and the height,
take a simple closed curve consisting of the segment
$0\le x\le1$ at height zero, a return segment at height
$-h$ ($h>0$), and rounded turns outside $[0,1]$.
Take a thin exterior collar of this curve, of width
$\epsilon<h/2$, with coordinate $u\in[0,\epsilon]$ across
the collar, and its product with $[0,1]$ in the other
horizontal coordinate. Round the corners outwards.
The cross-section in the $(u,y)$-plane is a disk with
straight sides $u=0,\epsilon$ for $0\le y\le1$ and rounded
turns beyond $y=0,1$. This is an unknotted solid torus,
with longitude along the planar closed curve and meridian
around the cross-section. The original square is the
face at $u=0$ on the height-zero segment. Its outward normal points down.

Parametrize the boundary by the two circle parameters
of this product. Map the complement of thin neighborhoods
of the cutting circles onto the original square by affine
rescaling in the two parameters. The $x$-seam returns along
the lower segment at height $-h$. The $y$-seam traverses the
meridional return at height $\epsilon$ over the square.
The path does not meet the intersection of the seam
neighborhoods if they are sufficiently narrow, since the
cutting circles meet at a point off the path.

For each transversal passage through a seam, the transverse
coordinate changes by an amount tending to zero with the
seam width. On the straight return segment the other
coordinate is rescaled by the inverse seam width. Thus
the projection of the return segment, with monotone
parametrization along its length, converges with its first
derivative to the straight connector (the transverse
derivative is of the order of the seam width). The passages
have distinct transverse coordinates at the cut. The
transverse coordinate of a passage is strictly monotone
on its unit-step segment, including on the returning band,
so the transitions do not produce self-crossings. At the
ends of the returning band these transitions lie outside
the square or in arbitrarily small neighborhoods of the
endpoints, containing no other strands. They are disjoint
within each family. All transverse crossings of the finite
generic diagram therefore persist, with no additional
crossings. The $x$-connectors lie below the square and
the $y$-connectors above it, so the latter pass over the
former. In a sufficiently thin normal collar of the torus
give the path strictly decreasing outward normal height
along its traversal. On the square the normal points
down, so the later arc lies above the earlier one. Join the
endpoints by the normal segment over the basepoint. It is
disjoint from the rest of the curve since the interiors of
all perturbed steps avoid the basepoint. This gives the same
oriented knot as the planar diagram of
Section~\ref{sec:path-to-knot}.

In cylindrical coordinates for a standard unknotted torus
with major radius $R$ and minor radius $\epsilon<R$, we can
take
\[
 \theta=-2\pi x,\ \
 r=R-\epsilon\cos(2\pi y),\ \
 z=-\epsilon\sin(2\pi y).
\]
The planar longitude has linking number zero with the
core. The correspondence preserves the preferred longitude,
the meridian and the orientation of the torus. It extends
over both solid tori of the standard genus-one splitting
of $S^3$, since it preserves the meridian of each.
The positive $X$ is now the clockwise longitude, and the
positive $Y$ goes out below the annular diagram and
returns above it, precisely as in the meridian calculation above.

\smallskip\noindent{\bf The relative arc and its closure.}\
Let $p$ be the basepoint $(0,0)$, on the inner equator of
this torus, and let $p'$ be the point at $y=1/2$ on the last
appended $Y$. In the covering coordinates $p'$ has strictly
negative $x$ close to zero. Every earlier horizontal
segment stays near $y=0$ modulo one, including the last
separately written $X$. The interior of each earlier
vertical segment has positive $x$ close to zero.
The upper half of the appended $Y$, from $p'$ to $p$,
has $x<0$ and $1/2\le y<1$ modulo one on its interior.
Its interior is disjoint from the preceding path in the
torus projection. Move it to a fixed small exterior
normal distance, adding short normal segments at $p,p'$.
Disjointness in projection permits this movement
without meeting the truncated arc. On the upper half,
$r=R-\epsilon\cos(2\pi y)$ decreases strictly as $y$
increases between $1/2$ and $1$. The boundary projection
of the arc is therefore radially monotone and is on the
counterclockwise side of the earlier vertical segments.
At intersections of its annular projection with earlier
horizontal arcs it passes above them, since they lie
in the lower hemisphere. We may raise its interior
above the diagram, then straighten its projection to
a radial cap in this angular sector, fixing the two
endpoints. This gives the closing cap used in the
relative skein evaluation, without moving the truncated arc.

The remaining arc of the elliptic path is homotopic in the
torus with $p'$ deleted (except at its terminal endpoint)
to the word $\tW_\pi$ followed by the lower
meridional half-arc from $p$ to $p'$.
Indeed, linearly shrink the offsets of the earlier
vertices to zero, keeping $p'$ fixed. All earlier
horizontal segments remain in the strip $0\le y<1/20$
modulo one and the earlier vertical segments remain on
the side $x\ge0$ near $x=0$. None passes through
$p'$, which has $x<0$, $y=1/2$. The lower half-arc
has strictly increasing $y$ up to $1/2$ and meets $p'$
only at its endpoint. This also applies to negative
letters. In particular, $X^{c_s-1}X$ is homotopic to
$X^{c_s}$ in the horizontal strip.

To lift the homotopy to an isotopy, use the outward
normal as the positive normal coordinate in a collar
of the torus. If the truncated projected arc is
$\gamma(s)$, $0\le s\le1$, use the lift
$(\gamma(s),-h_0 s)$ for small $h_0>0$ (the collar
depth), with the output normal segment at $p'$
from $-h_0$ to $0$. Distinct parameters give distinct
normal heights.
The output segment is disjoint from the interior of
the arc because $\gamma(s)\ne p'$ for $s<1$. Keep the
closing cap outside the collar, with the short normal
segments at $p,p'$. An interior point projecting to
$p$ is strictly below its input level, so these segments
remain disjoint throughout the homotopy. The embedded
arcs and fixed cap give an isotopy, which extends to
an ambient isotopy of the knots.

Choose the normal coordinate constant on the final
meridional half-arc at the innermost level. This is allowed
since that half-arc has no self-intersection and all earlier
interior points have greater normal coordinate. Straighten
it across a meridional disk in this inner solid torus to
the radial relative arc $1$ defined above. For the small
angular displacement of its outer endpoint, use a disk
obtained by a shear of the meridional disk in the narrow
sector. Thus the isotopy fixes both endpoints.

Prepending the letters of the word, from right to left,
now has the meaning used for the relative skein. Divide
the inward collar into successive layers, one for each
letter, by reparametrizing the normal coordinate. In each
layer the new portion is traced while the old tangle
is compressed into the interior. The longitude
is multiplication by $X$, the meridian is the action
in \eqref{eq:relative-meridian}, and inverse letters
give their inverses. The closing arc is above the tangle.
Thus the annular diagram represents $K(\pi)$ with
the required chirality, for admissible choices of the cuts
away from the two strips as specified above. Its reduced
HOMFLY-PT polynomial is
\eqref{eq:relative-closure-homfly}, which proves
\eqref{eq:general-signed-HOMFLY}.
\sq

Let us provide an important addition to our theorem.
\begin{proposition}\label{prop:path-independence}, 
For any $\pi$, the isotopy class of $K(\pi)$ is independent
of the admissible perturbation and cuts.
\end{proposition}
{\it Sketch of the proof.}
Using the realization on the unknotted torus above,
changing the cuts amounts
to reparametrizing its two circle factors. Interpolating
linearly between the perturbations, the elliptic path
avoids the basepoint except at its endpoints. The strictly
decreasing normal height lifts this homotopy to an isotopy
of the knots. \sq

\end{document}